\documentclass[11pt]{article}
\usepackage{epsfig}
\usepackage{amssymb,amsmath,amsthm,amscd}
\usepackage{latexsym}
\usepackage[colorlinks=true,linkcolor=blue]{hyperref}
\usepackage{xcolor}
\newtheorem{thm}{Theorem}[section]

\newtheorem{lem}[thm]{Lemma}

\theoremstyle{definition}
\newtheorem{defn}[thm]{Definition}
\newtheorem{rem}[thm]{Remark}

\newcounter{labelflag} 

\newcommand{\Label}[1]{
                       \ifnum\thelabelflag=1
                          \ifmmode
                             \makebox[0in][l]{\qquad\fbox{\rm#1}}
                          \else
                             \marginpar{\vspace{0.7\baselineskip}
                                        \hspace{-1.1\textwidth}
                                        \fbox{\rm#1}}
                          \fi
                       \fi
                       \label{#1} }

\newcommand{\be}{\begin{equation}}
\newcommand{\ee}{\end{equation}}

\newcommand{\R}{\mathbb{R}}
\newcommand{\N}{\mathbb{N}}
\newcommand{\E}{\mathbb{E}}

\def \calo {{  {\mathcal{O}}  }}

\begin{document}
\baselineskip=1.2\baselineskip
\pagestyle{plain}
\title{ Existence and Limiting Behavior of  Pullback Measure Attractors of Non-autonomous Stochastic Fractional Reaction-Diffusion Equations with Memory and Nonlinear Noise
 \footnote{The research has  been partially supported by NSFC (11971394,  12371178, 12531017, 12301234, 12471165, 12501226) and Natural Science Foundation of Sichuan Province
Grant (2025ZNSFSC0068), Doctoral Innovation Fund Program of Southwest Jiaotong University (CX2025YB30,CX2026YB29), China Scholarship Council (202507000029) and Spanish Ministerio de Ciencia, Innovaci\'on y Universidades (MCIU), Agencia Estatal de Investigaci\'on (AEI) and FEDER (PID2024-156228NB-I00), and Generalitat Valenciana, Conselleria de Educaci\'on, Cultura, Universidades y Empleo (Grant No. CIAICO/2024/251).} }
\author{{Ran Li$^\text{1,2}$ ~~Jiaohui Xu$^\text{3}$\footnote{Corresponding author:
jxu@us.es (J. Xu)}~~Dingshi Li$^\text{1}$~~ Tom\'{a}s Caraballo $^\text{2,4}$~~  }\\
{\small\textsl{$^\text{1}$ School of Mathematics, Southwest Jiaotong University, Chengdu, 610031, P.R. China.}}\\
{\small\textsl{$^\text{2}$ Dpto. Ecuaciones Diferenciales y An\'{a}lisis Num\'{e}rico, Facultad}}\\
{\small\textsl{de Matem\'{a}ticas, Universidad de Sevilla, c/ Tarfia s/n, 41012-Sevilla, Spain.}}\\
{\small\textsl{$^\text{3}$ Center for Nonlinear Studies, School of Mathematics, Northwest University, Xi'an, 710127,
P. R. China.}}\\
{\small\textsl{$^\text{4}$ Department of Mathematics, Wenzhou University, Wenzhou, Zhejiang Province, 325035,
P. R. China.}}
}
\date{}\maketitle
	{\noindent{\bf Abstract}} This paper investigates the existence and limiting behavior of pullback measure attractors for non-autonomous nonlocal fractional stochastic reaction-diffusion equations with memory and nonlinear multiplicative noise. The main results are as follows. First, by employing a suitable control method, we establish the existence of a pullback measure attractor in the probability measures space (Theorem~\ref{thm1}). This approach overcomes the difficulty arising from the lack of additional smoothing in the history variable equation obtained through the Dafermos transformation, which prevents the direct establishment of asymptotic compactness. As a byproduct of the control method, we also establish the higher order regularity of the pullback measure attractor by showing that its probability measures are supported on a more regular phase space. Third, we prove the asymptotic autonomy of the pullback measure attractor by establishing its upper semi-continuity to the measure attractor of the corresponding limiting autonomous system (Theorem~\ref{thm_aa}).  Finally, we study the upper semi-continuity of pullback measure attractors as the noise intensity $\varepsilon$ vanishes (Theorem~\ref{thm3}) and the upper semi-continuity as the memory relaxation parameter $\varepsilon_1$ tends to zero (Theorem~\ref{thm4}) capturing the short-memory limit.


\section{Introduction}
\setcounter{equation}{0}
In this paper,  we investigate
  the dynamical behavior
  of the non-autonomous   nonlocal fractional stochastic reaction-diffusion
   equations with memory and nonlinear multiplicative noise.
Given $\tau\in \R$, consider the   non-autonomous
stochastic  equation
defined  on the  open bounded   domain $\calo \subseteq \R^n$ with smooth boundary $\partial \calo$:
\begin{equation}\label{eu1}
\left\{ \begin{array}{l}
\displaystyle\mathrm{d}u(t)+\kappa(-\Delta)^{\alpha} u(t)\mathrm{d}t+(1-\kappa)\int_{0}^{\infty}K(s)(-\Delta)^{\alpha}u(t-s)\mathrm{d}s\mathrm{d}t+\lambda u(t)\mathrm{d}t
+ f\left( {x,u(t)}\right)\mathrm{d}t\\[1.5ex]
= g\left( {t,x} \right)\mathrm{d}t+\varepsilon\sigma(u(t))\mathrm{d}W(t),\quad t>\tau,
\quad x\in \mathcal{O},\\[1.5ex]
u(\tau,x)=:\xi_{1}(x),\\
u(t,x)=\psi(t-\tau,x), \quad t<\tau,x\in\mathcal{O},
 \end{array} \right.
\end{equation}
$\psi$ will be introduced later. The operator $(-\Delta)^{\alpha}$, with $\alpha\in(0,1)$, denotes the fractional Laplacian
associated with homogeneous Dirichlet boundary conditions on $\mathcal{O}$ and describes
 nonlocal diffusion effects.
The parameter $\kappa\in(0,1)$ determines the relative contribution of  the memory term.
The kernel $K:\mathbb{R}^{+}\to\mathbb{R}^{+}$ represents the memory effect and is assumed
to be smooth and of exponential decay type.  $\lambda$ is a sufficiently large positive constant.  $f$ is a nonlinear function defined on $\mathcal{O}\times \mathbb{R}$.  $g$ is a function defined on $\mathbb{R}\times \mathcal{O}$ and $g\in L_{\mathrm{loc}}^{2}\left(\mathbb{R}; L^{\infty}(\mathcal{O})\right)$. The system is perturbed by a nonlinear multiplicative noise term
$\varepsilon\sigma(u(t))\mathrm{d}W(t)$.
$W=(W(t))_{t\in \mathbb{R}}$ is a $U$-valued cylindrical Wiener process defined on $(\Omega,\mathcal F,\{\mathcal F_t\}_{t\in\mathbb{R}},\mathbb P)$.
Note
that the stochastic term in \eqref{eu1} is understood in the sense of Ito's integral.

When $\alpha=1$, then $(-\Delta)^{\alpha}$ becomes the
standard Laplace operator. The long-time dynamical behavior for stochastic
 equations related to the standard Laplacian with additive or multiplicative noise was investigated in the literature, see, e.g., \cite{li1,li2,li3,new3,li5,l1,l2,l3,l4} and the references therein. Moreover, the existence of attractors for  nonlocal  fractional deterministic differential equations has  been examined  in \cite{li6,li7}, whereas for the stochastic case, the existence of attractors has been investigated in \cite{li8,li9,li10}.  Furthermore, the existence of invariant measures and large deviations for  nonlocal  fractional differential equations have been discussed in \cite{l5} and \cite{l6}, respectively. Meanwhile, stochastic evolution equations with memory have been extensively investigated from various perspectives.
For example, the pullback attractors to integro-differential equation with exponential-type memory have been established in \cite{l7}.
The  global attractors to stochastic evolution equations with memory have been investigated,
see, e.g., \cite{1,l8,l9} and \cite{l10,l11} for deterministic and stochastic problems, respectively. These works mainly concern the pathwise long-time dynamics of systems with memory, whereas their statistical asymptotic behavior at the level of probability measures is much less understood.

The first goal of this article is to show the existence of pullback measure attractors to system \eqref{eu1}. It is worth mentioning that Schmalfuss \cite{r1} first introduced the concept  of measure attractor for autonomous stochastic differential equations and proved the existence and upper semi-continuity of such attractors for the autonomous Navier-Stokes equations driven by additive noise. The reader can refer to \cite{r2,r3,r4} for further details on this matter.
In the aforementioned studies, the stochastic equations are autonomous, so their
solutions are the time homogeneous Markov processes and generate autonomous
dynamical systems. In contrast, equation \eqref{eu1} is non-autonomous and involves memory effects, so its solution process is generally non-Markovian. Fortunately, Li and Wang \cite{new} proposed the concept of pullback measure attractors.
The existence of pullback measure attractors for the
stochastic equations has been studied by Mi, Li and Li \cite{r6}. However, there appears to be no work investigating the existence of pullback measure attractors for fractional stochastic reaction-diffusion equations with memory  driven by nonlinear noise.
The main reason  is that the process $u(t)$ governed by \eqref{eu1} is
not Markovian due to the presence of memory effects introduced by the convolution term
involving the kernel $K$.  To overcome this difficulty,  we augment the original system by introducing a suitable
``history variable'' that records the past states of the solution. This idea goes back to \cite{2} and has subsequently  been adopted  in \cite{1} for the study of singular limits in systems with memory. Later, the authors in \cite{r10} investigated the existence and regularity of invariant measures for the stochastic Coleman-Gurtin equation with additive noise. The authors in \cite{r11} studied the short memory limit for long-time statistics in a stochastic
Coleman--Gurtin model of heat conduction. To be precise, we introduce the integrated past history of $u(t)$ defined by
\begin{align}\label{zi}
    \eta(t,s):= \int_{0}^{s} u(t-r)\mathrm{d}r=\int_{t-s}^{t} u(r)\mathrm{d}r,
    \qquad  s\geq0,~t\geq\tau.
\end{align}
One easily checks that $\eta$ satisfies the inhomogeneous transport type equation,
\begin{align*}
    \partial_{t}\eta(t,s)=-\partial_{s}\eta(t,s)+u(t).
\end{align*}
To reveal the role of $\eta$ in  memory the term in \eqref{eu1}, we define
\begin{align}\label{new10}
K(s)=\int_{s}^{\infty}\mu(r)\mathrm{d}r,\qquad s>0.
\end{align}
It means $\mu(s):=-K'(s)\geq0$ and $K(\infty)=0$. Integrating by parts with respect to $s$ and using \eqref{zi}, we obtain
\[\int_{0}^{\infty} K(s)(-\Delta)^{\alpha}u(t-s)\mathrm{d}s
    =-\int_{0}^{\infty}K'(s)(-\Delta)^{\alpha}\eta(t,s)\mathrm{d}s.\]

This shows that the original non-Markovian equation \eqref{eu1} can be
rewritten as an extended system coupling the variables $(u(t),\eta(t,s))$, whose
dynamics are Markovian in an enlarged phase space.
Thus, problem \eqref{eu1} is equivalent to the following extended system,
\begin{equation}\label{1.2}
\left\{
\begin{aligned}
&\mathrm{d}u(t)=
-\kappa(-\Delta)^{\alpha}u(t)\mathrm{d}t
-(1-\kappa)\int_{0}^{\infty}\mu(s)(-\Delta)^{\alpha}\eta(t,s)\mathrm{d}s\mathrm{d}t
-f(x,u(t))\mathrm{d}t-\lambda u(t)\mathrm{d}t \\[0.8ex]
&+g(t,x)\mathrm{d}t+\varepsilon\sigma(u(t))\mathrm{d}W(t),\qquad x\in \mathcal{O},~t>\tau,\\[0.8ex]
&\partial_t\eta(t,s)=-\partial_s\eta(t,s)+u(t),\qquad (s,x)\in\mathbb{R}^{+}\times \mathcal{O},~t>\tau,\\[0.8ex]
&u(t,x)=0,~\eta(t;s,x)=0,~ x\in\partial\mathcal{O},~s\in \mathbb{R}^{+},~t>\tau;~ \eta(t;0,x)=0,~ x\in \partial\mathcal{O},~t>\tau,\\[0.8ex]
&u(\tau,x):=\xi_{1}(x),\qquad\eta(\tau;s,x)=\int_{-s}^{0}\psi(r)\mathrm{d}r:=\xi_{2}(s,x),\quad x\in \mathcal{O},~s\in\mathbb{R}^{+}.
\end{aligned}
\right.
\end{equation}
To our knowledge, system \eqref{1.2} is only partially dissipative. This partial
dissipativity creates a major obstacle to establishing the asymptotic
compactness of the associated dynamical system on the space of probability
measures. To overcome this difficulty, we employ a control technique to
improve the regularity of the system. The same approach also shows that the pullback measure attractor is supported on a more regular phase space and satisfies a uniform higher order moment estimate. This technique has previously been used
to study the regularity of invariant measures (See \cite{r10,r11}).
However, to the best of our knowledge, this is the first time that such a
method has been employed to establish the existence of pullback measure
attractors.

The present paper is closely related to the companion work \cite{pao1} by the same authors, which establishes the well-posedness and regularity of invariant measures for the \emph{autonomous} version of system \eqref{eu1}. The key differences are as follows. First, \cite{pao1} works in the autonomous setting and focuses on invariant measures, whereas the present paper treats non-autonomous systems and pullback measure attractors. Second, here we additionally study three distinct limiting behaviors: asymptotic autonomy ($\tau\to+\infty$), small-noise limit ($\varepsilon\to0$), and short-memory limit ($\varepsilon_1\to0$). Third, the control method is used differently in the two papers: in \cite{pao1} it establishes the existence and uniqueness of invariant measures, while here it is the core tool for proving the asymptotic compactness of the cocycle in the space of probability measures. We rely on the well-posedness result of \cite{pao1} (see Lemmas 3.1--3.2 of that paper) to handle the existence and uniqueness of solutions to the extended system \eqref{lu}; all estimates needed for the pullback attractor analysis are, however, carried out independently in the present paper.

The second objective of this paper is to establish the asymptotic autonomy of the pullback measure attractor associated with system~\eqref{1.2}. The theory of asymptotic autonomy for measure attractors was first introduced in~\cite{lii}.  Assume that, as $t\to+\infty$, the external force $g(t,\cdot)$ converges to a time-independent function $g_\infty$. It is then natural to investigate whether the pullback measure attractor of the non-autonomous system converges to the measure attractor of the corresponding limiting autonomous system. The latter is governed by the following autonomous fractional stochastic equation:
\begin{equation}\label{yue1}
\left\{
\begin{aligned}
&\mathrm{d}v(t)
=-\kappa(-\Delta)^\alpha v(t)\mathrm{d}t
-(1-\kappa)\int_0^\infty \mu(s)(-\Delta)^\alpha\hat{\eta}(t,s)\mathrm{d}s\mathrm{d}t\\[0.8ex]
&-f(x,v(t))\mathrm{d}t-\lambda v(t)\,\mathrm{d}t
+g_\infty(x)\mathrm{d}t
+\varepsilon\sigma(v(t))\mathrm{d}W(t),~~~(t,x)\in\mathbb R^+\times\mathcal O,\\[0.8ex]
&\partial_t\hat{\eta}(t,s)
=-\partial_s\hat{\eta}(t,s)+v(t),\qquad (t,s,x)\in\mathbb R^+\times\mathbb R^+\times\mathcal O,\\[0.8ex]
&v(t,x)\big|_{\partial\mathcal O}=0,\qquad\eta(t;s,x)\big|_{\partial\mathcal O}=0,~ (t,s)\in\mathbb R^+\times\mathbb R^+,\\[0.8ex]
&v(0,x)=\xi_{1}(x),~\hat{\eta}(0;s,x)=\int_{-s}\hat{\psi}(r,x)\mathrm{d}r:=\xi_{2}(s,x),
~ (s,x)\in\mathbb R^+\times\mathcal O,
\end{aligned}
\right.
\end{equation}
where $\hat{\psi}$ denotes the past-history function for the limiting autonomous system \eqref{yue1} and defined similarly to $\psi$ in \eqref{eu1}. We prove that, as $\tau\to+\infty$, the pullback measure attractor associated with system~\eqref{1.2} converges to the one of the limiting autonomous system~\eqref{yue1} with respect to the Hausdorff semidistance.

The third objective of this paper is to investigate the limiting behavior of the pullback measure attractors associated with system~\eqref{1.2} with respect to both the noise intensity and the memory effect. The small-noise limit of pullback measure attractors was first studied for stochastic lattice systems in~\cite{new1}. In this paper, we establish the corresponding limiting result for a fractional stochastic reaction--diffusion equation with nonlinear multiplicative noise and memory.  We also study the limiting behavior of the pullback measure attractors as the memory effect degenerates. More importantly, to the best of our knowledge, the limiting behavior of pullback measure attractors with respect to the memory effect has not previously been studied for such kind of stochastic partial differential equations, and this paper provides the first result in this direction. The short-memory analysis is in the spirit of the works by Pata \cite{pata1}, Pata--Zucchi \cite{5}, and Giorgi--Pata--Marzocchi \cite{gpm}, who studied the singular perturbation of memory kernels in deterministic heat-conduction models with the Coleman--Gurtin constitutive relation. In those references the memory kernel is rescaled as $K_{\varepsilon_1}(s)=\frac{1}{\varepsilon_1}K\bigl(\frac{s}{\varepsilon_1}\bigr)$ so that it concentrates at $s=0$ as $\varepsilon_1\to0$, and the limiting system is a standard parabolic equation. A related investigation in the stochastic framework was carried out in \cite{r11}, where the asymptotic statistical properties of a Coleman-Gurtin heat-conduction model were examined in the short-memory limit. In contrast to these previous studies, we provide the first result on the limiting behavior of pullback measure attractors in the short-memory limit for stochastic partial differential equations of this type.

The paper is organized as follows. In Section 2, we present the functional framework, state the assumptions on the drift term, the diffusion coefficient, the memory kernel and reformulate the original problem as a Markovian evolution equation in an extended phase space. Section 3 is devoted to the well-posedness of the solution. In Section 4, we establish the uniform moment estimates of solutions. Section 5 is devoted to the existence and uniqueness of pullback measure attractors to problem  \eqref{1.2}. In Section~6, we establish the asymptotic autonomy of the pullback measure attractors associated with system \eqref{1.2}. In Section~7, we investigate the upper semicontinuity of these pullback measure attractors as the noise intensity parameter $\varepsilon$ tends to zero . In Section~8, we study the upper semicontinuity of the pullback measure attractors as the memory relaxation parameter $\varepsilon_1$ tends to zero , and we establish the higher order regularity of the attractors uniformly in $\varepsilon_1$. Throughout this paper, the letters $c$ and $C$  may denote different constants from line to line even in the same line.

\section{Preliminaries}
\setcounter{equation}{0}
In this section, we introduce some notation and preliminary results that will be used throughout the paper.
\subsection{Fractional Laplacian}
Let $\mathcal{S}$ denote the Schwartz space of smooth and rapidly decaying functions on
$\mathbb{R}^{n}$.
For $0<\alpha<1$, the fractional Laplacian $(-\Delta)^{\alpha}$ of a function
$u\in\mathcal{S}$ is defined by the singular integral
\begin{align*}
(-\Delta)^{\alpha}u(x)
   =-\frac{1}{2}C(n,\alpha)
     \int_{\mathbb{R}^{n}}
     \frac{u(x+y)+u(x-y)-2u(x)}{|y|^{n+2\alpha}}\mathrm{d}y,
     \qquad x\in\mathbb{R}^{n},
\end{align*}
where the constant $C(n,\alpha)$ is positive and given by
\begin{align*}
    C(n,\alpha)
    = \frac{\alpha4^{\alpha}
      \Gamma\left(\tfrac{n+2\alpha}{2}\right)}
      {\pi^{\frac{n}{2}}\Gamma(1-\alpha)}.
\end{align*}
According to \cite{1}, we find that for any $u\in\mathcal{S}$,
\begin{align*}
(-\Delta)^{\alpha}u
   =\mathcal{F}^{-1}\left(|\xi|^{2\alpha}\mathcal{F}u\right),
   \qquad\xi\in\mathbb{R}^{n},
\end{align*}
where $\mathcal{F}$ and $\mathcal{F}^{-1}$ denote the Fourier and inverse Fourier
transforms, respectively.

Let $H^{\alpha}(\mathbb{R}^{n})$ be the fractional Sobolev space defined by
\[
H^{\alpha}(\mathbb{R}^{n})
  = \left\{u\in L^{2}(\mathbb{R}^{n}):
      \iint_{\mathbb{R}^{n}\times\mathbb{R}^{n}}
      \frac{|u(x)-u(y)|^{2}}{|x-y|^{n+2\alpha}}\mathrm{d}x\mathrm{d}y <\infty
\right\},
\]
which is equipped with the norm
\[
\|u\|_{H^{\alpha}(\mathbb{R}^{n})}
   = \left(
       \int_{\mathbb{R}^{n}} |u(x)|^{2}\mathrm{d}x +\iint_{\mathbb{R}^{n}\times\mathbb{R}^{n}}
       \frac{|u(x)-u(y)|^{2}}{|x-y|^{n+2\alpha}}\mathrm{d}x\mathrm{d}y
     \right)^{1/2}.
\]
We also write the Gagliardo semi-norm of $H^{\alpha}(\mathbb{R}^{n})$ as
$\|\cdot\|_{\dot H^{\alpha}(\mathbb{R}^{n})}$, i.e.,
\begin{align}\label{liang}
\|u\|^{2}_{\dot H^{\alpha}(\mathbb{R}^{n})}
   = \int\int_{\mathbb{R}^{n}\times\mathbb{R}^{n}}
     \frac{|u(x)-u(y)|^{2}}{|x-y|^{\,n+2\alpha}}\mathrm{d}x\mathrm{d}y,
     \qquad u\in H^{\alpha}(\mathbb{R}^{n}).
\end{align}
Then for all $u\in H^{\alpha}(\mathbb{R}^{n})$, we have
\[
\|u\|^{2}_{H^{\alpha}(\mathbb{R}^{n})}
   =\|u\|^{2}+\|u\|^{2}_{\dot H^{\alpha}(\mathbb{R}^{n})}.
\]
Note that $H^{\alpha}(\mathbb{R}^{n})$ is a Hilbert space with inner product
\[
(u,v)_{H^{\alpha}(\mathbb{R}^{n})}
=\int_{\mathbb{R}^{n}} u(x)v(x)\mathrm{d}x
+\iint_{\mathbb{R}^{n}\times\mathbb{R}^{n}}
\frac{(u(x)-u(y))(v(x)-v(y))}{|x-y|^{n+2\alpha}}\mathrm{d}x\mathrm{d}y,
\qquad u,v\in H^{\alpha}(\mathbb{R}^{n}).
\]
By \cite{1}, we know the norm $\|u\|_{H^{\alpha}(\mathbb{R}^{n})}$ is equivalent to
\[
\|u\|^{2}_{H^{\alpha}(\mathbb{R}^{n})}
=\|u\|^{2}_{L^{2}(\mathbb{R}^{n})}
+\frac{2}{C(n,\alpha)}\|(-\Delta)^{\alpha/2}u\|^{2}_{L^{2}(\mathbb{R}^{n})},
\qquad \text{for all } u\in H^{\alpha}(\mathbb{R}^{n}),
\]
and hence
$\Big(\|u\|^{2}_{L^{2}(\mathbb{R}^{n})}+\|(-\Delta)^{\alpha/2}u\|^{2}_{L^{2}(\mathbb{R}^{n})}
\Big)^{1/2}$ is an equivalent norm on $H^{\alpha}(\mathbb{R}^{n})$.

Since the fractional Laplacian $(-\Delta)^{\alpha}$ is a
nonlocal operator, the homogeneous Dirichlet boundary condition \eqref{1.2}
is naturally interpreted as $u =0$ in $\mathbb{R}^{n}\setminus\mathcal{O},$
rather than prescribing $u=0$ only on $\partial\mathcal{O}$. Under this interpretation, we consider the space
$V=\{u\in H^{\alpha}(\mathbb{R}^{n}):u=0~\text{a.e.\ in }
\mathbb{R}^{n}\setminus\mathcal{O}\}.$ We denote the inner product and the norm in $V$ by $\langle\cdot,\cdot\rangle_{V}$ and $\|\cdot\|_{V}$, respectively. For convenience, we write $H=\{u\in L^{2}(\mathbb{R}^{n}):u=0~\text{a.e.\ in }
\mathbb{R}^{n}\setminus\mathcal{O}\}$. We denote the inner product and the norm in $H$ by $\langle\cdot,\cdot\rangle_{H}$ and $\|\cdot\|_{H}$, respectively.
For $p>1$, we denote by $L^p(\mathcal{O})$ the usual $L^p$-space over $\mathcal{O}$
with the standard norm $\|\cdot\|_{L^{p}}$. Then we have the embeddings $V\hookrightarrow H\equiv H^{*}\hookrightarrow V^{*},$
where $H^{*}$ and $V^{*}$ denote the dual spaces of $H$ and $V$, respectively,
and $H^{*}$ is identified with $H$ by Riesz's representation theorem. We also use $\mathcal{L}_{2}(U,H)$ to denote the space of Hilbert-Schmidt
operators from a separable Hilbert space $U$ to $H$, endowed with the norm $\|\cdot\|_{\mathcal{L}_{2}(U,H)}$.
Throughout this paper, we assume that
$(\Omega,\mathcal{F},\{\mathcal{F}_{t}\}_{t\in\mathbb R},P)$
is a complete filtered probability space satisfying the usual condition.

Following the framework of Wang \cite{pao}, let $a_{\alpha}:V\times V\to\mathbb{R}$ be the bilinear form given by,
for $u,v\in V$,
\[a_{\alpha}(u,v)=\frac{C(n,\alpha)}{2}\int_{\mathbb{R}^{n}}\int_{\mathbb{R}^{n}}\frac{(u(x)-u(y))(v(x)-v(y))}{|x-y|^{n+2\alpha}}\mathrm{d}x\mathrm{d}y,\]
where $C(n,\alpha)$ is the constant appearing in the definition of the fractional Laplacian. For convenience, we associate an operator
$A_{\alpha}:V\to V^{*}$ with $a_{\alpha}$ such that
\[\langle A_{\alpha}u,v\rangle_{V^{*},V}=a_{\alpha}(u,v),~u,v\in V,\]
where $\langle\cdot,\cdot\rangle_{V^{*},V}$ denotes the duality pairing of $V^{*}$ and $V$.
 It is evident that the operator $A_{\alpha}$ is injective. On the other hand, by the Riesz representation theorem, $A_{\alpha}$ is also surjective and
thus the inverse $A_{\alpha}^{-1}:V^{*}\to V$ is well defined. Since $H=H^{*}$ can be considered as a subspace of
$V^{*}$ and the embedding $V\hookrightarrow H$ is compact, we find that $A_{\alpha}^{-1}:H\to V\subset H$ is a symmetric compact operator.
 It then follows from the Hilbert--Schmidt theorem that $A_{\alpha}$
has a family of eigenfunctions $\{e_j\}_{j=1}^{\infty}$ such that
$\{e_j\}_{j=1}^{\infty}$ forms an orthonormal basis of $H$. Moreover,
if $l_j$ is the eigenvalue corresponding to $e_j$, i.e.,
\[A_{\alpha}e_j=l_j e_j,\qquad j=1,2,\ldots,\]
then
\[0<l_1\leq l_2\leq\cdots\leq l_j\to\infty\qquad\text{as }j\to\infty.\]

Moreover,  the operator $A_\alpha:V\to V^*$ introduced above can also be regarded as an operator on $H$,
with domain
\[D(A_\alpha)=\{u\in V:\ \exists f\in H,a_\alpha(u,v)=(f,v)_H,\forall v\in V\}.\]
For every $u\in D(A_\alpha)$, we define $A_\alpha u=f$.
In particular, $D(A_\alpha)\subset V\subset H.$
Given $u\in H$, we have
\[u=\sum_{j=1}^{\infty}a_j e_j,\qquad a_j=\int_{\mathbb{R}^n}u(x)e_j(x)\mathrm{d}x.\]
Then for $r>0$, define
\[A_{\alpha}^r u=\sum_{j=1}^{\infty}a_j l_j^r e_j,\]
provided the series is convergent for $u\in H$. The domain of $A^r$ is denoted by $D(A_{\alpha}^r)$,
which is equipped with the norm$\|u\|_{D(A_{\alpha}^r)}=\|A_{\alpha}^r u\|_{H}$ for $u\in D(A^r)$.
For $k=1,\ldots,m,~m\in \mathbb{N}$, we set
\[\mathbb{H}^{k\alpha}:=D\!\left(A_\alpha^{k/2}\right),\langle u,v\rangle_{\mathbb{H}^{k\alpha}}
:=\langle A_\alpha^{k/2}u,A_\alpha^{k/2}v\rangle_H,~\|u\|_{\mathbb{H}^{k\alpha}}=\left\|A_\alpha^{k/2}u\right\|_H,\]
with the convention $\mathbb{H}^{0}:=H$.  Recall that the nonnegative self-adjoint realization of $A_\alpha$ in $H$ is associated with the bilinear form $a_\alpha$. According to  second representation theorem in (\cite{wu}, Theorem 2.23), we have
\begin{align}\label{wu1}
D(A_\alpha^{1/2})=V, ~\text{and}~a_\alpha(u,v)=(A_\alpha^{1/2}u,A_\alpha^{1/2}v)_H,\qquad u,v\in V.
\end{align}

We will study the nonlocal fractional stochastic equation \eqref{1.2} when the boundary condition is replaced by $u = 0$ on $\mathbb{R}^{n}\setminus\mathcal{O}$. More precisely, for $\alpha\in(0,1)$, we consider the following equation,
\begin{equation}\label{liran1}
\left\{
\begin{aligned}
&\mathrm{d}u(t)=
-\kappa(-\Delta)^{\alpha}u(t)\mathrm{d}t
-(1-\kappa)\int_{0}^{\infty}\mu(s)(-\Delta)^{\alpha}\eta(t,s)\mathrm{d}s\mathrm{d}t
-f(x,u(t))\mathrm{d}t-\lambda u(t)\mathrm{d}t\\
&+g(t,x)\mathrm{d}t+\varepsilon\sigma(u(t))\mathrm{d}W(t),\qquad  t>\tau, x\in\mathcal{O},\\[1.0ex]
&\partial_t\eta(t,s)=-\partial_s\eta(t,s)+u(t),\qquad t>\tau, s\in \mathbb{R}^{+}, x\in\mathcal{O},\\[1.0ex]
&u(t,x)=0,\qquad\eta(t,s,x)=0,~~~ t>\tau, s\in \mathbb{R}^{+}, x\in\mathbb{R}^{n} \setminus \mathcal{O},\\[1.0ex]
&u(\tau,x):=\xi_{1}(x),~~
\eta(\tau,s,x)=\int_{-s}^0 \psi(r)\mathrm{d}r=:\xi_{2}(s,x),
~~s\in\mathbb{R}^+,\ x\in\mathcal{O}.
\end{aligned}
\right.
\end{equation}

\subsection{Time-dependent memory spaces}
We introduce the concept of extended phase spaces that were developed in
\cite{1,l8}. Let a memory kernel $\mu\in C^{1}\big([0,\infty)\big)$ be a positive function such that
\begin{equation}\label{lii2}
\mu'+\delta\mu\leq0,
\quad\text{for some }\delta>0.
\end{equation}
We define the weighted Hilbert spaces
\[M_{\mu}^{0}:=L_{\mu}^{2}([0,\infty);V),\quad M_{\mu}^{k\alpha}:=L_{\mu}^{2}\left([0,\infty);D(A_{\alpha}^{(k+1)/2})\right),\quad k=1,2,\ldots,m,\]
equipped, respectively, with the inner products
\[\langle \eta_1,\eta_2\rangle_{M_{\mu}^{0}}=\int_0^\infty \mu(s)a_{\alpha}(\eta_1(s),\eta_2(s))\mathrm{d}s,\]
and
\[\langle \eta_1,\eta_2\rangle_{M_{\mu}^{k\alpha}}=\int_0^\infty \mu(s)\langle A_{\alpha}^{(k+1)/2}\eta_1(s),
A_{\alpha}^{(k+1)/2}\eta_2(s)\rangle_H\mathrm{d}s,\quad k=1,2,\ldots,m.\]

Following the approach of Xu et al. \cite{you}, we introduce the weighted past-history space
$$L_\gamma^2((-\infty,0);V)=\left\{\psi:(-\infty,0)\to V:\int_{-\infty}^0 e^{\gamma r}\|\psi(r)\|_V^2\mathrm{d}r<\infty\right\},$$
where $0<\gamma<\delta$.
Define the operator $J:L_\gamma^2((-\infty,0);V)\longrightarrow M_\mu^0$, satisfying
$$J\psi(s)=\int_{-s}^0\psi(r)\mathrm{d}r,\qquad s\geq0.$$
\begin{lem}\label{you}
Assume that the memory kernel $\mu$ satisfies \eqref{lii2}. Then the operator
$$J:L_\gamma^2((-\infty,0);V)\longrightarrow M_\mu^0$$
is a bounded linear operator.
\end{lem}
\begin{proof}
The linearity of $J$ follows from the linearity of integration. Thus, it remains to establish the boundedness of $J$. Let $\psi\in L_\gamma^2((-\infty,0);V)$ be arbitrary. For any $s>0$, applying the Cauchy-Schwarz inequality, we have
\begin{align*}
\|J\psi(s)\|_V^2=\left\|\int_{-s}^0\psi(r)\mathrm{d}r\right\|_V^2\leq
\left(\int_{-s}^0e^{-\gamma r}\mathrm{d}r\right)\left(\int_{-s}^0e^{\gamma r}\|\psi(r)\|_V^2\mathrm{d}r\right)\leq\frac{e^{\gamma s}-1}{\gamma}\|\psi\|_{L_\gamma^2((-\infty,0);V)}^2.
\end{align*}
Consequently,
\begin{align*}
\|J\psi\|_{M_\mu^0}^2=\int_{0}^{\infty}\mu(s)a_{\alpha}\left(J\psi(s),J\psi(s)\right)\mathrm{d}s\leq\frac{C(n,\alpha)}{2}\int_0^\infty\mu(s)\|J\psi(s)\|_V^2\mathrm{d}s\\
\leq\frac{C(n,\alpha)}{2\gamma}\left(\int_0^\infty\mu(s)(e^{\gamma s}-1)\mathrm{d}s\right)\|\psi\|_{L_\gamma^2((-\infty,0);V)}^2.
\end{align*}
Since \eqref{lii2} implies $\mu(s)\leq\mu(0)e^{-\delta s}$ and $0<\gamma<\delta$, we know
$$\|J\psi\|_{M_\mu^0}^2\leq\frac{\mu(0)C(n,\alpha)}{2\delta(\delta-\gamma)}\|\psi\|_{L_\gamma^2((-\infty,0);V)}^2.$$
Hence $J$ is a bounded linear operator.
\end{proof}

In particular, for every $\psi\in L_\gamma^2((-\infty,0);V)$, the initial memory variable $\eta(s)=\int_{-s}^0\psi(r)\mathrm{d}r$ belongs to $M_\mu^0$. The embedding
$M_{\mu}^{k_1\alpha}\hookrightarrow M_{\mu}^{k_2\alpha}$ is merely continuous whenever $k_1>k_2$, with $k_1,k_2=0,1,\ldots,m$.
Therefore, it is necessary to introduce additional functional spaces constructed below to establish the existence of invariant measures  by the classical Krylov-Bogoliubov approach.

Next, let $\mathcal{T}_{\mu}$ be the operator on $M^{0}_{\mu}$ defined by
\begin{align*}
\mathcal{T}_{\mu}\eta:=-\partial_{s}\eta,
\qquad \mathrm{Dom}(\mathcal{T}_{\mu}) =\{\eta\in M^{0}_{\mu}:\partial_{s}\eta\in M^{0}_{\mu},~\eta|_{s=0}=0\},
\end{align*}
where $\partial_{s}$ is the derivative in the distribution sense.
In fact, $\mathcal{T}_{\mu}$ is the infinitesimal generator of the right-translation semigroup
acting on $M^{0}_{\mu}$~\cite[Theorem~3.1]{4}. Furthermore, we can obtain the following lemma.
\begin{lem}\label{mon}
If $u \in L^{1}_{\mathrm{loc}}\big([\tau,\infty);V\big)$, then the following functional formulation
of the Cauchy initial-value problem
\begin{align}\label{nan}
\begin{cases}
\dfrac{\mathrm{d}}{\mathrm{d}t}\eta(t)=\mathcal{T}_{\mu}\eta(t)+u(t),\\[1.2ex]
\eta(\tau)=\eta_{\tau}\in M^{0}_{\mu},
\end{cases}
\end{align}
has a unique solution
$\eta\in C\big([\tau,\infty);M^{0}_{\mu}\big),$
and this solution can be expressed  as:(see \cite{1,4})
\begin{align}\label{x}
\eta(t,s;\eta_{\tau}) =
\begin{cases}
\displaystyle \int_{0}^{s}u(t-r)\mathrm{d}r,
&0<s\leq t-\tau, \\
\displaystyle \eta_{\tau}(s-(t-\tau))+\int_{0}^{t-\tau}u(t-r)\mathrm{d}r,
&s>t-\tau.
\end{cases}
\end{align}
\end{lem}
In addition, the operator \(\mathcal{T}_{\mu}\) has the
following estimate (see \cite[Theorem~3.1]{4}).
For any \(\eta \in \mathrm{Dom}(\mathcal{T}_{\mu})\), using integral by parts, we obtain
\begin{equation}\label{lii1}
\begin{aligned}
\langle\mathcal{T}_{\mu}\eta,\eta\rangle_{M^{0}_{\mu}}
&=-\frac12\int_{0}^{\infty}\mu(s)\partial_{s}a_{\alpha}(\eta(s),\eta(s))\mathrm{d}s\\[0.8ex]
&=\frac12\int_{0}^{\infty}\mu'(s)a_{\alpha}(\eta(s),\eta(s))\mathrm{d}s\\[0.8ex]
&\leq-\frac12\delta\|\eta\|^{2}_{M^{0}_{\mu}}.
\end{aligned}
\end{equation}
In particular, by the definition of $\mathcal{T}_{\mu}$, it follows that $\mathcal{T}_{\mu}$ is a linear operator on $M^{0}_{\mu}$.
In a similar manner, one obtains the estimate in $M_{\mu}^{k\alpha}$, for any $k=1,2,\cdots,m$,
\begin{equation}\label{2.8}
\langle\mathcal{T}_{\mu}\eta,\eta\rangle_{M_{\mu}^{k\alpha}}
\leq-\frac{1}{2}\delta\|\eta\|^{2}_{M_{\mu}^{k\alpha}} .
\end{equation}
Given $\eta \in M_{\mu}^{0}$, we next introduce the \emph{tail function}
\begin{equation}\label{2.9}
\mathbb{T}_{\eta}^{\mu}(r)=\int_{(0,\frac{1}{r})\cup(r,\infty)}\mu(s)
a_{\alpha}(\eta(s),\eta(s))\mathrm{d}s,\qquad r\geq1.
\end{equation}
\begin{rem}
The domain of integration $(0,\tfrac{1}{r})\cup(r,\infty)$ captures two complementary tail contributions of the history variable $\eta$: the short-time tail $(0,\tfrac{1}{r})$, corresponding to the most recent past (small $s$), and the long-time tail $(r,\infty)$, corresponding to the distant past (large $s$). The intermediate range $[\tfrac{1}{r},r]$ is excluded because, for each fixed $r\geq1$, the contribution $\int_{1/r}^{r}\mu(s)a_\alpha(\eta(s),\eta(s))\mathrm{d}s$ can be controlled by compactness arguments in the standard way and does not require special treatment.
\end{rem}
For $k=0,1,2,\cdots,m$, we define the Banach space
\begin{align*}\label{lii5}
E_{\mu}^{k\alpha}
=\left\{\eta\in M_{\mu}^{k\alpha}:\eta\in\mathrm{Dom}(\mathcal{T}_{\mu}), ~\sup_{r\geq1}r \mathbb{T}_{\eta}^{\mu}(r)<\infty\right\}.
\end{align*}
The associated norm is given by
\begin{equation}\label{2.11}
\|\eta\|_{E_{\mu}^{k\alpha}}^{2}=\|\eta\|_{M_{\mu}^{k\alpha}}^{2}+\|\mathcal{T}_{\mu}\eta\|_{M_{\mu}^{0}}^{2}
+\sup_{r\geq1}r\mathbb{T}_{\eta}^{\mu}(r).
\end{equation}
Having established the memory spaces, we next define the Banach spaces associated with any
$k=0,1,\cdots,m,$
\[\mathcal{H}_{\mu}^{0}=H\times M_{\mu}^{0},
\qquad\mathcal{H}_{\mu}^{\alpha}=\mathbb{H}^{\alpha}\times M_{\mu}^{\alpha},
\qquad\mathcal{Z}_{\mu}^{k\alpha}=\mathbb{H}^{k\alpha}\times E_{\mu}^{k\alpha}.\]
For $k=1,\cdots,m,$ $E_{\mu}^{k\alpha}$ is compactly embedded into $M_{\mu}^{0}$ \cite[Lemma~5.5]{5},
so that any bounded set in $\mathcal{Z}_{\mu}^{k\alpha}$ is precompact in $\mathcal{H}_{\mu}^{0}$. Moreover, for $(u,\eta) \in \mathcal{Z}_{\mu}^{k\alpha}$ (or $\mathcal{H}_{\mu}^{0}$), we denote by $\pi_{i}$, $i = 1,2$, the projections onto the marginal spaces, namely
\[\pi_{1}(u,\eta)=u,
\qquad\pi_{2}(u,\eta)=\eta.\]
Then, we can now rewrite \eqref{liran1} in the following form,
\begin{equation}\label{lu}
\left\{
\begin{aligned}
&\mathrm{d}u(t)=
-\kappa A_{\alpha}u(t)\mathrm{d}t
-(1-\kappa)\int_{0}^{\infty}\mu(s)A_{\alpha}\eta(t,s)\mathrm{d}s\mathrm{d}t
-f(x,u(t))\mathrm{d}t-\lambda u(t)\mathrm{d}t\\[1.0ex]
&+g(t,x)\mathrm{d}t+\varepsilon\sigma(u(t))\mathrm{d}W(t),\qquad  t>\tau, x\in\mathcal{O},\\[1.0ex]
&\frac{\mathrm{d}}{\mathrm{d}t}\eta(t)=\mathcal{T}_{\mu}\eta(t)+u(t),\qquad t>\tau,  x\in\mathcal{O},\\[1.0ex]
&u(t,x)=0,\qquad\eta(t,s,x)=0,~~~ t>\tau, s\in \mathbb{R}^{+}, x\in\mathbb{R}^{n}\setminus\mathcal{O},\\[1.0ex]
&u(\tau,x):=\xi_{1}(x),~~
\eta(\tau,s,x)=\int_{-s}^0 \psi(r)\mathrm{d}r=:\xi_{2}(s,x),
~~s\in\mathbb{R}^+,\ x\in\mathcal{O}.
\end{aligned}
\right.
\end{equation}

Finally, we denote by $\mathcal{L}^\mu$ the generator corresponding to system \eqref{lu}.
For any function $\hat{g} \in C^{2}(\mathcal{H}^0_\mu)$ of the form $\hat{g}=\hat{g}(U)$ with $U\left( {t,\tau ,\xi }\right) = \left( {u\left( {t,\tau ,\xi_{1}} \right),
\eta\left( {t,\tau ,\xi_{2} } \right)} \right),\xi= \left( {\xi_{1},\xi_{2}} \right)$,
the operator $\mathcal{L}^\mu$ is defined by
\begin{equation}\label{lili}
\begin{aligned}
\mathcal{L}^\mu \hat{g}(u,\eta):=&-\kappa\langle A_{\alpha}u,D_u \hat{g}\rangle_H
-(1-\kappa)\int_{0}^{\infty}\mu(s)\langle A_{\alpha}\eta(s), D_u \hat{g}\rangle_H \mathrm{d}s-\langle\lambda u,D_u \hat{g}\rangle_H
\\
&-\langle f(x,u), D_u \hat{g}\rangle_H+\langle g(t,x), D_u \hat{g}\rangle_H+\langle \mathcal{T}_\mu\eta, D_\eta \hat{g}\rangle_{M_\mu^0}
+\langle u,D_\eta \hat{g}\rangle_{M_\mu^0}\\
&+\frac{\varepsilon^{2}}{2}\operatorname{Tr}\left(D_{uu} \hat{g} \sigma\sigma^{*}\right),
\end{aligned}
\end{equation}
where all the terms above are well defined.
\subsection{Pullback Measure Attractors}
In this subsection, we recall the theory of pullback measure attractors for non-autonomous dynamical systems on spaces of probability measures over a Banach space. These systems are induced by the transition operators of inhomogeneous Markov processes. Since weak convergence is metrizable, the existence and uniqueness of pullback measure attractors follow from the general theory of pullback attractors in metric spaces \cite{new,new1}.

Let $X$ be a separable Banach space with norm $\|\cdot\|_{X}$. Define $C_{b}(X)$
as the space of bounded continuous functions $\varphi:X\rightarrow\mathbb{R}$ endowed with the norm
\begin{equation*}
\|\varphi\|_{\infty}=\sup_{x\in X}|\varphi(x)|.
\end{equation*}
Let $L_{b}(X)$ denote the space of bounded Lipschitz functions on $X$ equipped with the norm
\begin{equation*}
\|\varphi\|_{L}=\|\varphi\|_{\infty}+\mbox{Lip}(\varphi),
\end{equation*}
where
\begin{equation*}
\mbox{Lip}(\varphi):= \mathop{\sup}\limits_{\scriptstyle x_{1},x_{2}\in X \hfill \atop
\scriptstyle x_{1}\neq x_{2}
\hfill} \frac{|\varphi(x_{1})-\varphi(x_{2})|}{\|x_{1}-x_{2}\|_{X}}<\infty.
\end{equation*}
Let $\mathcal{P}(X)$ be the set of probability measure on $(X,\mathcal{B}(X))$, where $\mathcal{B}(X)$ is the Borel $\sigma$-algebra of $X$. Given  $\varphi\in C_{b}(X)$ and $\mu\in\mathcal{P}(X)$, we write
\begin{equation*}
(\varphi,\mu)=\int_{X}\varphi(x)\mu(\mathrm{d}x).
\end{equation*}

Recall that a sequence $\{\mu_{n}\}_{n=1}^{\infty}\subseteq\mathcal{P}(X)$ is weakly convergent to $\mu\in\mathcal{P}(X)$ if for every $\varphi\in C_{b}(X)$,
\begin{equation*}
\lim\limits_{n\rightarrow\infty}(\varphi,\mu_{n})=(\varphi,\mu).
\end{equation*}
Define a metric on $\mathcal{P}(X)$ by
\begin{equation*}
d_{\mathcal{P}(X)}(\mu_{1},\mu_{2})
= \mathop {\sup }\limits_{\scriptstyle \varphi \in L_b \left( X \right) \hfill \atop
                                           \scriptstyle \left\| \varphi \right\|_L  \le
                                            1 \hfill}|(\varphi,\mu_{1})-(\varphi,\mu_{2})|,
                                            ~~~\forall \mu_{1},\mu_{2}\in\mathcal{P}(X).
\end{equation*}
Then $(\mathcal{P}(X),d_{\mathcal{P}(X)})$ is a Polish space \cite{new2}. Moreover, a sequence $\{\mu_{n}\}_{n=1}^{\infty}\subseteq\mathcal{P}(X)$
  converges to a measure $\mu$ in $(\mathcal{P}(X), d_{\mathcal{P}(X)})$ if and only if for any $\{\mu_{n}\}_{n=1}^{\infty}$
converges to $\mu$ weakly.

Given $p>0$, let $\mathcal{P}_{p}(X)$ be the subset of $\mathcal{P}(X)$  defined by
\begin{equation*}
\mathcal{P}_{p}(X)=\left\{\mu\in\mathcal{P}(X):\int_{X}\|x\|^{p}_{X}\mu(\mathrm{d}x)<\infty\right\},
\end{equation*}
then $(\mathcal{P}_{p}(X),d_{\mathcal{P}(X)})$ is also a metric space. Given $r>0$, denote by
\begin{equation*}
B_{\mathcal{P}_{p}(X)}(r)=\left\{\mu\in\mathcal{P}_{p}(X):\left(\int_{X}\|x\|_{X}^{p}\mu(\mathrm{d}x)\right)^{\frac{1}{p}}\leq r\right\}.
\end{equation*}
Recall that the Hausdorff semi-metric between subsets of $\mathcal{P}_{p}(X)$ is given by
\begin{equation*}
d(Y,Z)=\sup\limits_{y\in Y}\inf\limits_{z\in Z}d(y,z),~~~Y,Z\subseteq\mathcal{P}_{p}(X),~Y,Z\neq\emptyset.
\end{equation*}
If $\epsilon>0$ and $B\subseteq\mathcal{P}_{p}(X)$, then the open $\epsilon$-neighborhood of $B$ in $\mathcal{P}_{p}(X)$ is defined by
\begin{equation*}
\mathcal{N}_{\epsilon}(B)=\{\mu\in\mathcal{P}_{p}(X):d(\mu,B)<\epsilon\}.
\end{equation*}
\begin{defn}\label{defn1}
A family $S=\{S(t,\tau):t\in\mathbb{R}^{+},\tau\in\mathbb{R}\}$ of mappings from $\mathcal{P}_{p}(X)$ to $\mathcal{P}_{p}(X)$ is called a continuous non-autonomous dynamical system on $\mathcal{P}_{p}(X)$, if for all $\tau\in\mathbb{R}$ and $t,s\in\mathbb{R}^{+}$, the following conditions are satisfied:

$(a)$ $S(0,\tau)=I_{\mathcal{P}_{p}(X)}$, where $I_{\mathcal{P}_{p}(X)}$ is the identity operator on $\mathcal{P}_{p}(X)$;

$(b)$ $S(t+s,\tau)=S(t,s+\tau)\circ S(s,\tau)$;

$(c)$ $S(t,\tau):\mathcal{P}_{p}(X)\rightarrow\mathcal{P}_{p}(X)$ is continuous.
\end{defn}
\begin{defn}\label{defn2}
A set $D\subseteq\mathcal{P}_{p}(X)$ is called a bounded subset if there is $r>0$ such that $D\subseteq B_{\mathcal{P}_{p}(X)}(r)$.
\end{defn}

In what follows, let $\mathcal{D}$ denote a class of families of nonempty subsets of $\mathcal{P}_{p}(X)$ indexed by $\tau\in\mathbb{R}$. More precisely,
\begin{equation*}
\mathcal{D}=\left\{D=\{D(\tau)\subseteq\mathcal{P}_{p}(X):D(\tau)\neq\emptyset,\tau\in\mathbb{R}\}:D~\mbox{satisfies~some~conditions}\right\}.
\end{equation*}
The precise conditions imposed on $D$ will be specified later.
\begin{defn}\label{defn3}
A collection $\mathcal{D}$ of some families of nonempty subsets of $\mathcal{P}_{p}(X)$ is said to be neighborhood-closed if for each $D=\{D(\tau):\tau\in\mathbb{R}\}\in\mathcal{D}$, there exists a positive number $\epsilon$ depending on $D$ such that the family
\begin{equation*}
\left\{B(\tau):B(\tau)~\mbox{is~a~nonempty~subset~of}~\mathcal{N}_{\epsilon}(D(\tau)),~\forall\tau\in\mathbb{R}\right\},
\end{equation*}
also belongs to $\mathcal{D}$.
\end{defn}
\begin{defn}\label{defn4}
A family $K=\{K(\tau):\tau\in\mathbb{R}\}\in\mathcal{D}$ is called a $\mathcal{D}$-pullback absorbing set for $S$ if for each $\tau\in\mathbb{R}$ and every $D\in\mathcal{D}$, there exists $T=T(\tau,D)>0$ such that
\begin{equation*}
S(t,\tau-t)D(\tau-t)\subseteq K(\tau),~~~\mbox{for~all}~t\geq T.
\end{equation*}
\end{defn}
\begin{defn}\label{defn5}
The non-autonomous dynamical system $S$ is said to be $\mathcal{D}$-pullback asymptotically compact in $\mathcal{P}_{p}(X)$ if for each $\tau\in\mathbb{R}$, $\left\{S(t_{n},\tau-t_{n})\mu_{n}\right\}_{n=1}^{\infty}$ has a convergent subsequence in $\mathcal{P}_{p}(X)$ whenever $t_{n}\rightarrow+\infty$ and $\mu_{n}\in D(\tau-t_{n})$ with $D\in\mathcal{D}$.
\end{defn}
\begin{defn}\label{defn6}
A family $\mathcal{A}=\{\mathcal{A}(\tau):\tau\in\mathbb{R}\}\in\mathcal{D}$ is called a $\mathcal{D}$-pullback measure attractor for $S$ if the following conditions are satisfied,

$(i)$ $\mathcal{A}(\tau)$ is compact in $\mathcal{P}_{p}(X)$ for each $\tau\in\mathbb{R}$;

$(ii)$ $\mathcal{A}$ is invariant, that is, $S(t,\tau)\mathcal{A}(\tau)=\mathcal{A}(t+\tau)$, for all $\tau\in\mathbb{R}$ and $t\in\mathbb{R}^{+}$;

$(iii)$ $\mathcal{A}$ attracts every set in $\mathcal{D}$, that is, for each $D=\{D(\tau):\tau\in\mathbb{R}\}\in\mathcal{D}$,
\begin{equation*}
\lim\limits_{t\rightarrow\infty}d(S(t,\tau-t)D(\tau-t),\mathcal{A}(\tau))=0.
\end{equation*}
\end{defn}
\begin{defn}\label{defn7}
A mapping $\psi:\mathbb{R}\times\mathbb{R}\rightarrow\mathcal{P}_{p}(X)$ is called a complete orbit of $S$ if for every $s\in\mathbb{R}$, $t\in\mathbb{R}^{+}$ and $\tau\in\mathbb{R}$, the following holds:
\begin{equation}\label{4}
S(t,s+\tau)\psi(s,\tau)=\psi(t+s,\tau).
\end{equation}
In addition, if there exists $D=\{D(\tau):\tau\in\mathbb{R}\}\in\mathcal{D}$ such that $\psi(t,\tau)$ belongs to $D(\tau+t)$ for every $t\in\mathbb{R}$ and $\tau\in\mathbb{R}$, then $\psi$ is called a $\mathcal{D}$-complete orbit of $S$.
\end{defn}
\begin{defn}\label{defn8}
A mapping $\xi:\mathbb{R}\rightarrow\mathcal{P}_{p}(X)$ is called a complete solution of $S$ if for every $t\in\mathbb{R}^{+}$ and $\tau\in\mathbb{R}$, the following holds:
\begin{equation*}
S(t,\tau)\xi(\tau)=\xi(t+\tau).
\end{equation*}
In addition, if there exists $D=\{D(\tau):\tau\in\mathbb{R}\}\in\mathcal{D}$ such that $\xi(\tau)$ belongs to $D(\tau)$ for every $\tau\in\mathbb{R}$, then $\xi$ is called a $\mathcal{D}$-complete solution of $S$.
\end{defn}
\begin{defn}\label{defn9}
For each $D=\{D(\tau):\tau\in\mathbb{R}\}\in\mathcal{D}$ and $\tau\in\mathbb{R}$, the pullback $\omega$-limit set of $D$ at $\tau$ is defined by
\begin{equation*}
\omega(D,\tau):=\bigcap\limits_{s\geq0}\overline{\bigcup\limits_{t\geq s}S(t,\tau-t)D(\tau-t)},
\end{equation*}
that is,
\begin{equation*}
\omega(D,\tau)=\left\{\nu\in\mathcal{P}_{p}(X):\mbox{there~exists}~t_{n}\rightarrow\infty,~\mu_{n}\in D(\tau-t_{n})~\mbox{such~that}~ \nu=\lim\limits_{n\rightarrow\infty}S(t_{n},\tau-t_{n})\mu_{n}\right\}.
\end{equation*}
\end{defn}
Based on the notation introduced above, we now present the following main criterion for the existence and uniqueness of $\mathcal{D}$-pullback measure attractors.

\section{Existence and Uniqueness of Solutions}
\setcounter{equation}{0}
Throughout this paper, we assume that  $f$ is a nonlinear
function satisfying the following
conditions: for all $x\in {\mathcal O}$ and $s\in {\mathbb{R}}$,
\begin{itemize}
    \item[(P0)] \[f\left( x,s \right)s\geq \alpha_1  \left| s \right|^p -\varphi_2(x),\]
    \item[(P1)] \[\left| {f\left(x, s \right)} \right| \le \alpha _2 \left| s \right|^{p - 1} +\psi_3(x),\]
    \item[(P2)]  \[ \frac{{\partial f\left( {x,s} \right)}}{{\partial s}}\geq- \alpha_3, \]
    \item[(P3)]
    \[|f(x,s)-f(y,s)|\leq|\psi_{4}(x)- \psi_{4}(y)|,\]
\end{itemize}
 where $p\geq2$, $\alpha_1$, $\alpha_2$ and $\alpha_3$  are positive constants,   $
\varphi _2  \in L^1(\mathcal O)
$ and $\psi _3\in L^{q}(\mathcal{O}),\psi _4 \in \mathbb{H}^{\alpha}.$

We impose the following assumptions on $\sigma$, where $\sigma:H \to \mathcal{L}_2(U,H)$ is a nonlinear Lipschitz mapping.
\begin{itemize}
\item[(Q0)]
There exists a constant $C_{L}>0$ such that for all $u,v\in H$,
\[\|\sigma(u)-\sigma(v)\|_{\mathcal{L}_2(U,H)}\leq C_{L}\|u-v\|_{H}.\]
\item[(Q1)]
There exists a constant $C_{\sigma}>0$ such that for all $u\in H$,
\[\|\sigma(u)\|_{\mathcal{L}_2(U,H)}\leq C_{\sigma}\bigl(1+\|u\|_{H}\bigr).\]
\end{itemize}
Moreover, we assume that
\begin{equation}\label{hong}
\lambda>\max\{2C_{\sigma}^{2}+\frac{\delta}{2},C_{L}^{2}\}.
\end{equation}
Under conditions $(P0)$-$(P3)$, $(Q0)$-$(Q1)$ and \eqref{hong}, for every $\tau\in \mathbb{R}$ and $\xi\in L_{\mathcal{F}_{\tau}}^{2}(\Omega,\mathcal{H}_{\mu}^{0})$, it follows from \cite{pao1} that system \eqref{lu} has a unique solution $U(\cdot)=(u(\cdot),\eta(\cdot))$ which is a continuous $\mathcal{H}_{\mu}^{0}$-valued $\mathcal{F}_{t}$-adapted stochastic process such that for every $\tau\in\mathbb{R}$ and $T>0$,
\begin{align}\label{pian}
&u\in L^{2}(\Omega;C([\tau,\tau+T];H))\cap L^{2}(\Omega;L^2([\tau,\tau+T];V))
\cap L^{p}(\Omega;L^{p}([\tau,\tau+T];L^{p}(\mathcal{O}))),\nonumber\\
&\eta\in L^{2}(\Omega;C([\tau,\tau+T];M^0_\mu)).
\end{align}
Given a subset $E$ of $\mathcal{P}_{2}(\mathcal{H}_{\mu}^{0})$, define
\begin{equation*}
\|E\|_{\mathcal{P}_{2}(\mathcal{H}_{\mu}^{0})}=\inf\left\{r>0:\sup\limits_{\mu\in E}\left(\int_{\mathcal{H}_{\mu}^{0}}\|z\|^{2}\mu(\mathrm{d}z)\right)^{\frac{1}{2}}\leq r\right\},
\end{equation*}
with the convention that $\inf\emptyset=\infty$. Equivalently, $\|E\|_{\mathcal{P}_2(\mathcal{H}_\mu^0)}$ is the smallest radius $r$ such that the second moment $\bigl(\int\|z\|^2\,\nu(\mathrm{d}z)\bigr)^{1/2}$ does not exceed $r$ for every $\nu\in E$.  If $E$ is a bounded subset of $\mathcal{P}_{2}(\mathcal{H}_{\mu}^{0})$, then $\|E\|_{\mathcal{P}_{2}(\mathcal{H}_{\mu}^{0})}<\infty$. Let $\mathcal{D}$ be the collection of families of bounded nonempty subsets of $\mathcal{P}_{2}(\mathcal{H}_{\mu}^{0})$ given by
\begin{equation*}
\mathcal{D}=\left\{D=\{D(\tau)\subseteq\mathcal{P}_{2}(\mathcal{H}_{\mu}^{0}):\emptyset\neq D(\tau)~\mbox{bounded~in}~\mathcal{P}_{2}(\mathcal{H}_{\mu}^{0}), \tau\in\mathbb{R}\}:
\lim\limits_{\tau\rightarrow-\infty}e^{\frac{\delta}{2}\tau}\|D(\tau)\|^{2}_{\mathcal{P}_{2}(\mathcal{H}_{\mu}^{0})}=0\right\}.
\end{equation*}
We also assume
\begin{equation}\label{19}
\int_{-\infty}^{\tau}e^{\frac{\delta}{2} t}\|g(t,\cdot)\|_{H}^{2}\mathrm{d}t<\infty,~~~\forall\tau\in\mathbb{R}.
\end{equation}
\section{Uniform Estimates of Solutions}
\setcounter{equation}{0}
In this section, we show the uniform estimates of the solutions of problem \eqref{lu} which are
needed to show the existence and uniqueness of pullback measure attractors.
\begin{lem}\label{Le1}
Suppose $(P{0})$-$(P{3})$, $(Q{0})$-$(Q{1})$, \eqref{hong} and \eqref{19} hold.
Then for every $\tau\in \R$ and $D=\{D(t):t\in \R\}\in \mathcal D$, there exists   $T=T(\tau,D)>0$
such that for  all
$t\geq T$ and $\varepsilon\in(0,1]$, the solution $U(t)=(u(t),\eta(t))$ of \eqref{lu} satisfies
\begin{align*}
\begin{split}
&\E {\left\| {U\left( \tau,\tau-t,\xi \right)} \right\|^2_{\mathcal H_{\mu}^{0}} }
\leq M_{1}+M_{1}\int_{-\infty}^{\tau}e^{-\frac{\delta}{2}(\tau-s)}\|g(s,\cdot)\|_{H}^{2}\mathrm{d}s
 \end{split}
 \end{align*}
 and
 \begin{align*}
\begin{split}
&\int_{\tau-t}^{\tau}e^{-\frac{\delta}{2}(\tau-s)}\left(\mathbb{E}\|u(s,\tau-t,\xi_{1})\|_{H}^2+
\mathbb{E}\|u(s,\tau-t,\xi_{1})\|_{\dot{H}^{\alpha}(\mathbb{R}^{n})}^{2}+\mathbb{E}\|u(s,\tau-t,\xi_{1})\|^{p}_{L^{p}(\mathcal{O})}\right)\mathrm{d}s\\
\leq& M_{1}+M_{1}\int_{-\infty}^{\tau}e^{-\frac{\delta}{2}(\tau-s)}\|g(s,\cdot)\|_{H}^{2}\mathrm{d}s,
 \end{split}
 \end{align*}
 where $\xi\in L^2_{\mathcal{F}_{\tau-t}}(\Omega,\mathcal H_{\mu}^{0})$
 with  $\mathcal L(\xi)\in D(\tau-t)$, and $M_1>0$ is a  constant  independent of $\tau$, $\varepsilon$ and $D$.
\end{lem}
\begin{proof}
Applying It\^o's formula to \eqref{lu}, by \eqref{lili}, we get for $t\geq \tau$,
 \begin{align}\label{lu1}
\begin{split}
 &\mathcal L\left( {\frac{1}{2}\left\| {u\left( t \right)} \right\|_H^2  + \frac{1}{2}(1-\kappa)\left\| {\eta\left(t\right)} \right\|_{M_\mu ^0 }^2 } \right)\\
 =& -\frac{\kappa C(n,\alpha)}{2} \left\| u\left( t \right)\right\|_{\dot{H}^{\alpha}(\mathbb{R}^{n})}^{2} - (1-\kappa)\left\langle {\eta\left( t\right),u\left( t \right)}
 \right\rangle _{M_\mu ^0 }  - \langle {f\left( {x,u\left( t \right)} \right),u\left( t \right)} \rangle_{H}
 + \frac{\varepsilon^{2}}{2}\left\| {\sigma \left({u\left( t \right)} \right)} \right\|_{\mathcal{L}_{2}(U,H)}^2  \\
 &+\langle g(t,x),u(t)\rangle_{H}+(1-\kappa) \left\langle {\mathcal T_\mu  \eta(t),\eta(t)} \right\rangle _{M_\mu ^0 }  + (1-\kappa)\left\langle {\eta\left( t\right),
 u\left( t \right)} \right\rangle _{M_\mu ^0 }  -\lambda\langle u(t),u(t)\rangle_{H}\\
 =& -\frac{\kappa C(n,\alpha)}{2} \left\| u\left( t \right)\right\|_{\dot{H}^{\alpha}(\mathbb{R}^{n})}^{2}  - \langle {f\left( {x,u\left( t \right)} \right),u\left( t \right)} \rangle_{H}
 + \frac{\varepsilon^{2}}{2}\left\| {\sigma \left({u\left( t \right)} \right)} \right\|_{\mathcal{L}_{2}(U,H)}^2  \\
 &+\langle g(t,x),u(t)\rangle_{H}+(1-\kappa) \left\langle {\mathcal T_\mu  \eta(t),\eta(t)} \right\rangle _{M_\mu ^0 }   -\lambda\langle u(t),u(t)\rangle_{H}.
 \end{split}
 \end{align}
We now estimate the right-hand side of \eqref{lu1}. For the fifth term,
in light of \eqref{lii1}, we have
\[\left\langle {\mathcal{T}_\mu  \eta\left( t \right),\eta\left( t \right)} \right\rangle _{M_\mu ^0 }\leq
  - \frac{1}{2}\delta \left\| {\eta\left( t \right)} \right\|_{M_\mu ^0 }^2.
\]
For the second term on the right-hand side of \eqref{lu1}, by $(P{0})$, we obtain
\[
\left( {f\left( {x,u\left( t \right)} \right),u\left( t \right)} \right)\geq
\alpha _1 \left\| {u\left( t \right)} \right\|_{L^p \left(\cal O \right)}^p
- \left\| {\varphi _2 } \right\|_{L^1 \left( \cal O \right)}.
\]
For the third term on the right-hand side of \eqref{lu1}, by $(Q{1})$, we obtain
\[\frac{\varepsilon^{2}}{2}\left\| {\sigma \left({u\left( t \right)} \right)} \right\|_{\mathcal{L}_{2}(U,H)}^2 \leq C_{\sigma}\left(1+\|u\|_{H}^{2}\right).\]
For the fourth term on the right-hand side of \eqref{lu1}, by Young's inequality, we have
\[\langle g(t,x),u(t)\rangle_{H}\leq \frac{\lambda}{2}\|u(t)\|_{H}^{2}+\frac{2}{\lambda}\|g(t,\cdot)\|_{H}^{2}.\]
Combining the above estimates, we arrive at
 \begin{align}\label{jiang}
\begin{split}
&\mathcal{L}\left( {\frac{1}{2}\left\| {u\left( t \right)} \right\|_H^2  + \frac{1}{2}(1-\kappa)\left\| {\eta\left( t \right)} \right\|_{M_\mu ^0 }^2 } \right) \\
\leq &-\frac{\kappa C(n,\alpha)}{2} \left\| u\left( t \right)\right\|_{\dot{H}^{\alpha}(\mathbb{R}^{n})}^{2} - \left(\frac{1}{2} \lambda-C_{\sigma}^{2} \right) {\left\| {u\left( t \right)} \right\|_H^2 } - \frac{\delta(1-\kappa)}{2}{\left\| {\eta\left( t \right)} \right\|_{M_\mu ^0 }^2 } \\
 &- \alpha _1 {\left\| {u\left( t \right)} \right\|_{L^p \left( \mathcal{O} \right)}^p }
+ \left\| {\varphi _2 } \right\|_{L^1 \left( \mathcal{O} \right)}+C_{\sigma}^{2}+\frac{2}{\lambda}\|g(t,\cdot)\|_{H}^{2}.
 \end{split}
 \end{align}
Since
$$\frac{\mathrm{d}}{\mathrm{d}t}\mathbb{E}\left({\frac{1}{2}\left\| {u\left( t \right)} \right\|_H^2  + \frac{1}{2}(1-\kappa)\left\| {\eta\left( t \right)} \right\|_{M_\mu ^0 }^2 } \right)=\mathbb{E}\mathcal{L}\left( {\frac{1}{2}\left\| {u\left( t \right)} \right\|_H^2  + \frac{1}{2}(1-\kappa)\left\| {\eta\left( t \right)} \right\|_{M_\mu ^0 }^2 } \right),$$
we infer that
 \begin{align}\label{lu22}
\begin{split}
&\frac{\mathrm{d}}{\mathrm{d}t}\mathbb{E}\left({\frac{1}{2}\left\| {u\left( t \right)} \right\|_H^2  + \frac{1}{2}(1-\kappa)\left\| {\eta\left( t \right)} \right\|_{M_\mu ^0 }^2 } \right)\\
&\leq -\frac{\kappa C(n,\alpha)}{2} \mathbb{E}\left\| u\left( t \right)\right\|_{\dot{H}^{\alpha}(\mathbb{R}^{n})}^{2} - \left(\frac{1}{2} \lambda-C_{\sigma}^{2} \right)\mathbb{E}{\left\| {u\left( t \right)} \right\|_H^2 } - \frac{\delta(1-\kappa)}{2}\mathbb{E}\left\| {\eta\left( t \right)} \right\|_{M_\mu ^0 }^2 \\
 &- \alpha _1 \mathbb{E}{\left\| {u\left( t \right)} \right\|_{L^p \left( \mathcal{O} \right)}^p }
+ \left\| {\varphi _2 } \right\|_{L^1 \left( \mathcal{O} \right)}+C_{\sigma}^{2}+\frac{2}{\lambda}\|g(t,\cdot)\|_{H}^{2}.
 \end{split}
 \end{align}
Multiplying \eqref{lu22} by $e^{\frac{\delta}{2} t}$ and then integrating on $(\tau-t,\tau)$, we have
\begin{align}\label{lu3}
\begin{split}
&\mathbb{E}\left({\frac{1}{2}\left\| {u\left(\tau,\tau-t,\xi_{1}\right)} \right\|_H^2
+ \frac{1}{2}(1-\kappa)\left\| {\eta\left(\tau,\tau-t, \xi_{2} \right)} \right\|_{M_\mu ^0 }^2 } \right)\\
&+\left(\frac{1}{2} \lambda-C_{\sigma}^{2} -\frac{\delta}{4}\right)\int_{\tau-t}^{\tau}e^{-\frac{\delta}{2}(\tau-s)}\mathbb{E}\|u(s,\tau-t,\xi_{1})\|_{H}^{2}\mathrm{d}s\\
&+\frac{\kappa C(n,\alpha)}{2}\int_{\tau-t}^{\tau}e^{-\frac{\delta}{2}(\tau-s)}\mathbb{E}\left\| u\left(s,\tau- t,\xi_{1} \right) \right\|_{\dot{H}^{\alpha}(\mathbb{R}^{n})}^{2}\mathrm{d}s\\
&+\alpha_1 \int_{\tau-t}^{\tau}e^{-\frac{\delta}{2}(\tau-s)}\mathbb{E}  {\left\| {u\left(s,\tau-t,\xi_{1} \right)} \right\|_{L^p \left( \mathcal{O} \right)}^p } \mathrm{d}s\\
&+\frac{\delta(1-\kappa)}{4}\int_{\tau-t}^{\tau}e^{-\frac{\delta}{2}(\tau-s)}\mathbb{E}\left\| {\eta\left(s,\tau-t,\xi_{2} \right)} \right\|_{M_\mu ^0 }^2\mathrm{d}s\\
\leq &\frac{1}{2}e^{-\frac{\delta}{2} t}\mathbb{E}\|\xi\|_{\mathcal{H}_{\mu}^{0}}^{2}+\frac{2}{\delta}\left(\left\| {\varphi _2 } \right\|_{L^1 \left( \mathcal{O} \right)}+C_{\sigma}^{2}\right)+\frac{2}{\lambda}\int_{\tau-t}^{\tau}e^{-\frac{\delta}{2}(\tau-s)}\|g(s,\cdot)\|_{H}^{2}\mathrm{d}s.
 \end{split}
 \end{align}
Since $\mathcal{L}(\xi)\in D(\tau-t)$, it follows from the definition of $D$ that
\begin{equation*}
\frac{1}{2}e^{-\frac{\delta}{2} t}\mathbb{E}\|\xi\|_{\mathcal{H}_{\mu}^{0}}^{2}=\frac{1}{2}e^{-\frac{\delta}{2} \tau}e^{\frac{\delta}{2} (\tau-t)}\mathbb{E}\|\xi\|_{\mathcal{H}_{\mu}^{0}}^{2}\leq \frac{1}{2}e^{-\frac{\delta}{2} \tau}e^{\frac{\delta}{2} (\tau-t)}\|D(\tau-t)\|^{2}_{\mathcal{H}_{\mu}^{0}}\rightarrow 0,~~\mbox{as}~~t\rightarrow\infty.
\end{equation*}
Therefore, there exists $T=T(\tau,D)>0$ such that for all $t\geq T$,
\begin{align*}
\E {\left\| {U\left( \tau,\tau-t,\xi \right)} \right\|^2_{\mathcal {H}_{\mu}^{0}} }
\leq M_{1}+M_{1}\int_{-\infty}^{\tau}e^{-\frac{\delta}{2}(\tau-s)}\|g(s,\cdot)\|_{H}^{2}\mathrm{d}s.
\end{align*}
This completes the proof.
\end{proof}
We note that the history variable $\eta$ satisfies a hyperbolic type equation, and therefore does not generate any additional smoothing effect by itself. When proving the existence of a pullback measure attractor, we assume that the initial distribution of the initial data satisfies $\xi\in \mathcal{H}_{\mu}^{0}.$
Thus, one cannot obtain estimates of the solution in the space $\mathcal{H}_{\mu}^{\alpha}$ by direct computation. To overcome this difficulty, we introduce a suitable control argument, which enables us to obtain the required regularizing property.

First, let us introduce the following controlled system:
 \begin{equation}\label{ecu}
\left\{
\begin{aligned}
&\mathrm{d}\widetilde u(t)
+\kappa A_{\alpha}\widetilde u(t)\mathrm{d}t
+(1-\kappa)\int_0^\infty \mu(s)A_{\alpha} \widetilde \eta(t,s)\mathrm{d}t
+f(x,\widetilde u(t))\mathrm{d}t+\lambda \widetilde u(t)\mathrm{d}t\\
&=g(t,x)\mathrm{d}t
+ \varepsilon\sigma(\widetilde u(t))\mathrm{d}W(t)
-\kappa l_N P_N(\widetilde u(t)-u(t))\mathrm{d}t,~~t>\tau,~x\in\mathcal{O}, \\[0.5em]
&\frac{\mathrm{d}}{\mathrm{d}t}\widetilde \eta(t)
=\mathcal{T}_\mu \widetilde \eta(t)+\widetilde u(t), ~~t>\tau,~x\in\mathcal{O},\\[0.5em]
&\tilde{u}(t,x)=0,~~~\tilde{\eta}(t,s,x)=0,~~~t>\tau,~s\in\mathbb{R}^{+},~x\in\mathbb{R}^{n}\backslash\mathcal{O},\\
&\widetilde u(\tau)=\widetilde \eta(\tau)=0,
\end{aligned}
\right.
\end{equation}
where  \(P_N: H \to H_N\) by
\[P_N u = \sum_{j=1}^{N} (u,e_j)_H e_j, \qquad u \in H,\] and $l_{ N}$ is the $N$-th eigenvalue of the operator $A_{\alpha}$ (for more details, see~\cite{li9}). We choose $N$ sufficiently large such that $a_N$ satisfies
\begin{align}\label{zhuo}
\lambda+\kappa l_{N}\geq \alpha_{3}+\frac{1}{2}C_L^{2}+\frac{\delta}{2}.
\end{align}
\begin{lem}\label{yao}
Suppose that $(P{0})$-$(P{3})$, $(Q{0})$-$(Q{1})$, \eqref{19} and \eqref{zhuo} hold. Then there are positive constants $c$ and $C$ such that the following estimate holds for all $t\geq0$
\[\mathbb{E} {\left\|\widetilde U(\tau,\tau-t,0)-U(\tau,\tau-t,\xi) \right\|_{\mathcal {H}_{\mu}^{0}}^2 }
\leq Ce^{ -\delta t}\mathbb{E}\left\| \xi\right\|_{\mathcal {H}_{\mu}^{0}}^2 ,
\]
\end{lem}
where $\xi  \in
 L^2_{\mathcal{F}_{\tau-t}}(\Omega,   \mathcal {H}_{\mu}^{0})$
 with  $\mathcal L(\xi)\in D(\tau-t)$.
\begin{proof}
Let $z=\widetilde u-u$ and $\zeta=\widetilde \eta-\eta$, then we have
\begin{equation}\label{yao1}
\left\{
\begin{aligned}
&\mathrm{d}z(t)=-\kappa A_{\alpha}z(t)\mathrm{d}t
-(1-\kappa)\int_0^\infty \mu(s)A_{\alpha} \zeta(t,s)\mathrm{d}t
-\left(f(x,\widetilde u(t))-f(x,u(t))\right)\mathrm{d}t\\
&-\lambda z(t)\mathrm{d}t+ \varepsilon\left(\sigma(\widetilde u(t))-\sigma(u(t))\right)\mathrm{d}W(t)
-\kappa l_N P_N(\widetilde u(t)-u(t))\mathrm{d}t, ~t>\tau,~x\in\mathcal{O},~s\in \mathbb{R}^{+},\\[0.5em]
&\frac{\mathrm{d}}{\mathrm{d}t}\zeta(t)
=\mathcal{T}_\mu  \zeta(t)+ z(t), ~~~t>\tau,~x\in\mathcal{O}, \\[0.5em]
&\left(z(\tau),\zeta(\tau)\right)=-\xi\in\mathcal{H}_{\mu}^{0}, ~~~t>\tau.
\end{aligned}
\right.
\end{equation}
Define the basic energy functional $\Psi_0(z,\zeta):=\frac12\|z\|_H^2+\frac{1-\kappa}{2}\|\zeta\|_{M_\mu^0}^2.$
Applying It\^{o}'s formula to $\Psi_0(z(t),\zeta(t))$, it yields
\begin{equation}\label{hui777}
\begin{aligned}
\mathrm{d}\Psi_0(z(t),\zeta(t))
=&\Bigl[-\frac{\kappa C(n,\alpha)}{2}\|z(t)\|_{\dot{H}^{\alpha}(\mathbb{R}^{n})}^2+(1-\kappa)\langle\mathcal{T}_\mu\zeta(t),\zeta(t)\rangle_{M_\mu^0}-\langle f(x,\widetilde u(t))-f(x,u(t)),z(t)\rangle_H\\[0.8ex]
&-\kappa l_{N}\|P_{N}z(t)\|_H^2+\frac{1}{2}\|\sigma(\widetilde u(t))-\sigma(u(t))\|_{\mathcal{L}_{2}(U,H)}^{2}-\lambda\|z(t)\|_{H}^{2}\Bigr]\mathrm{d}t\\[0.8ex]
&+\langle z,\sigma(\widetilde u(t))-\sigma(u(t))\mathrm{d}W(t)\rangle_{H}.
\end{aligned}
\end{equation}
It follows from the dissipativity of $\mathcal{T}_{\mu}$ in \eqref{lii1} that
\[\langle\mathcal{T}_\mu\zeta(t),\zeta(t)\rangle_{M_\mu^0}\leq-\frac{\delta}{2}\|\zeta(t)\|_{M_\mu^0}^2.\]
Moreover, by $(P2)$, we have
\[-\langle f(x,\widetilde u(t))-f(x,u(t)),z(t)\rangle_H\leq \alpha_{3}\|z(t)\|_H^2.\]
For the noise term, by assumption $(Q0)$, we know
\[\|\sigma(\widetilde u(t))-\sigma(u(t))\|_{\mathcal{L}_{2}(U,H)}^2\leq C_L^{2}\|z(t)\|_H^2.\]
Finally, combining the above estimates, we obtain
\begin{equation}\label{hui1}
\begin{aligned}
&-\frac{\kappa C(n,\alpha)}{2}\|z(t)\|_{\dot{H}^{\alpha}(\mathbb{R}^{n})}^2+(1-\kappa)\langle\mathcal{T}_\mu\zeta(t),\zeta(t)\rangle_{M_\mu^0}-\langle f(x,\widetilde u(t))-f(x,u(t)),z(t)\rangle_H\\
&-\kappa l_{N}\|P_{N}z(t)\|_H^2+\frac{1}{2}\|\sigma(t,\widetilde u(t))-\sigma(t,u(t))\|_{\mathcal{L}_{2}(U,H)}^2-\lambda\|z(t)\|_{H}^{2}\\
\leq&-\kappa a_{\alpha}(P_{N}z(t),P_{N}z(t))+(1-\kappa)\langle\mathcal{T}_\mu\zeta(t),\zeta(t)\rangle_{M_\mu^0}
-\kappa a_{\alpha}((I-P_{N})z(t),(I-P_{N})z(t))\\
&-(\lambda+\kappa l_{N}-\alpha_{3}-\frac{1}{2}C_L^{2})\|z(t)\|_H^2+\kappa l_{N}\|(I-P_{N})z(t)\|_{H}^{2}\\
\leq&-(\lambda+\kappa l_{N}-\alpha_3-\frac{1}{2}C_L^{2})\|z(t)\|_H^2-\frac{\delta(1-\kappa)}{2}\|\zeta(t)\|_{M_\mu^0}^2.
\end{aligned}
\end{equation}
Substituting  \eqref{hui1} to \eqref{hui777} and taking  expectation, by  \eqref{zhuo}, we obtain
\begin{align}\label{yao5}
&\frac{\mathrm{d}}{\mathrm{d}t}\mathbb E\Psi_0(z(t),\zeta(t))\leq-\min\left\{2(\lambda+\kappa l_{N}-\alpha_3-\frac{1}{2}C_L^{2}),\delta\right\}\mathbb E\Psi_0(z(t),\zeta(t))\nonumber\\
=:&-\delta\mathbb E\Psi_0(z(t),\zeta(t)).
\end{align}
Multiplying \eqref{yao5} by $e^{\delta t}$ and then integrating on $(\tau-t,\tau)$, we have
\begin{align}\label{yao6}
&\mathbb E\left(\frac{1}{2}\|z(\tau,\tau-t,-\xi_{1})\|_{H}^{2}+\frac{1-\kappa}{2}\|\zeta(\tau,\tau-t,-\xi_{2})\|_{M_{\mu}^{0}}^{2}\right)\nonumber\\
\leq&\frac{1}{2}e^{-\delta t}\mathbb{E}\left(\|\xi\|_{\mathcal{H}_{\mu}^{0}}^{2}\right).
\end{align}
Therefore,
\[\mathbb{E} {\left\|\widetilde U(\tau,\tau-t,0)-U(\tau,\tau-t,\xi)\right\|_{\mathcal {H}_{\mu}^{0}}^2 }
\leq Ce^{ -\delta t}\mathbb{E}\left\| \xi\right\|_{\mathcal {H}_{\mu}^{0}}^2,
\]
as desired.
\end{proof}
\begin{lem}\label{Lec1}
Assume $(P{0})$-$(P{3})$, $(Q{0})$-$(Q{1})$, \eqref{hong} and \eqref{19} hold.
Then for every $\tau\in \R$ and $D=\{D(t):t\in \R\}\in \mathcal D$, there exists   $T=T(\tau,D)>0$ such that for  all
$t\geq T$, the solution $\widetilde U(t)=(\widetilde u(t),\widetilde \eta(t))$ of \eqref{ecu} satisfies
\begin{align*}
\begin{split}
&\E {\left\| {\widetilde U\left( \tau,\tau-t,0 \right)} \right\|^2_{\mathcal {H}_{\mu}^{0}} }
\leq M_3+M_3\int_{-\infty}^\tau e^{ - \frac{\delta}{2}\left( {\tau - s} \right)}
  \|g(s,\cdot)\|_{H}^{2} \mathrm{d}s
 \end{split}
 \end{align*}
 and
\begin{align*}
&\int_{\tau-t}^{\tau} e^{-\frac{\delta}{2}(\tau-s)}
\Big(
\mathbb{E}\|\widetilde u(s,\tau-t,0)\|_{H}^{2}
+\mathbb{E}\|
\widetilde u(s,\tau-t,0)\|_{\dot{H}^{\alpha}(\mathbb{R}^{n})}^{2}\\
&+\|\widetilde u(s,\tau-t,0)\|_{L^{p}(\mathcal{O})}^{p}
+\|\widetilde{\eta}(s,\tau-t,0)\|_{M_{\mu}^{0}}^{2}
\Big)\mathrm{d}s\\
\leq&M_{3}
+M_{3}\int_{-\infty}^{\tau}
e^{-\frac{\delta}{2}(\tau-s)}
\|g(s,\cdot)\|_{H}^{2}\mathrm{d}s,
\end{align*}
 where  $M_3>0$ is a   constant  independent of $\tau$, $\varepsilon$ and $D$.
\end{lem}
\begin{proof}
By \eqref{ecu} and It\^o's formula, we get for $t\geq \tau$,
 \begin{align}\label{kai0}
\begin{split}
 &\mathcal L\left( {\frac{1}{2}\left\| {\widetilde u\left( t \right)} \right\|_H^2  + \frac{1}{2}(1-\kappa)\left\| {\widetilde\eta\left( t\right)} \right\|_{M_\mu ^0 }^2 } \right)\\[0.8ex]
 =&-\frac{\kappa C(n,\alpha)}{2}\left\| \widetilde u\left( t \right) \right\|_{\dot{H}^{\alpha}(\mathbb{R}^{n})}^2  - (1-\kappa)\left\langle {\widetilde\eta\left( t\right),\widetilde u\left( t \right)}
 \right\rangle_{M_\mu ^0}-\langle {f\left( {x,\widetilde u\left( t \right)} \right),\widetilde u\left( t \right)} \rangle_{\langle L^{q}(\mathcal{O}),L^{p}(\mathcal{O})\rangle}\\[0.8ex]
 &+ \frac{1}{2}\left\| {\sigma \left({\widetilde u\left( t \right)} \right)} \right\|_{\mathcal{L}_{2}(U,H)}^2 +(1-\kappa) \left\langle {\mathcal{T}_\mu  \widetilde\eta(t),\widetilde\eta(t)} \right\rangle _{M_\mu ^0} \\[0.8ex]
 & + (1-\kappa)\left\langle {\widetilde\eta\left( t\right),
 \widetilde u\left( t \right)} \right\rangle _{M_\mu ^0 }-
\kappa l_N \left\langle {P_N\left( {\widetilde u\left( t \right) - u\left( t \right)} \right),\widetilde u} \right\rangle_{H}+\langle g(t,x),\widetilde u(t)\rangle_{H}-\lambda\|\widetilde u(t)\|_{H}^{2}\\[0.8ex]
=&-\frac{\kappa C(n,\alpha)}{2}\left\| \widetilde u\left( t \right) \right\|_{\dot{H}^{\alpha}(\mathbb{R}^{n})}^2  -\langle {f\left( {x,\widetilde u\left( t \right)} \right),\widetilde u\left( t \right)} \rangle_{\langle L^{q}(\mathcal{O}),L^{p}(\mathcal{O})\rangle}
 + \frac{1}{2}\left\| {\sigma \left( {\widetilde u\left( t \right)} \right)} \right\|_{\mathcal{L}_{2}(U,H)}^2 \\[0.8ex]
 &+ (1-\kappa)\left\langle {\mathcal{T}_\mu  \widetilde\eta(t),\widetilde\eta(t)} \right\rangle _{M_\mu ^0}  -
\kappa l_N\left\langle {P_N\left( {\widetilde u\left( t \right) - u\left( t \right)} \right),\widetilde u} \right\rangle_{H}+\langle g(t,x),\widetilde u(t)\rangle_{H}-\lambda\|\widetilde u(t)\|_{H}^{2}.
 \end{split}
 \end{align}
We now estimate the right-hand of \eqref{kai0}.
For the second term, by $(P0)$, we obtain
\[
-\langle{f\left( {x,\widetilde u\left( t \right)} \right),\widetilde u\left( t \right)} \rangle_{\langle L^{q}(\mathcal{O}),L^{p}(\mathcal{O})\rangle}\leq -
\alpha _1 \left\| {\widetilde u\left( t \right)} \right\|_{L^p \left(\cal O \right)}^p
 + \left\| {\varphi _2 } \right\|_{L^1 \left( \cal O \right)}.
\]
For the third term, it follows from $(Q1)$ that
\[\frac{1}{2}\left\| {\sigma \left({\widetilde u\left( t \right)} \right)} \right\|_{\mathcal{L}_{2}(U,H)}^2 \leq C_{\sigma}\left(1+\|\widetilde u\|_{H}^{2}\right).\]
For the fourth term, by \eqref{lii1}, we obtain
\begin{align*}
\langle\mathcal{T}_{\mu}\widetilde\eta,\widetilde\eta\rangle_{M^{0}_{\mu}}\leq-\frac12\delta\|\widetilde\eta\|^{2}_{M^{0}_{\mu}}.
\end{align*}
For the fifth term, using Young's inequality, it holds that
 \begin{align*}
  - \kappa l_N\left\langle {P_N\left( {\widetilde u\left( t \right) - u\left( t \right)} \right),
  \widetilde u\left( t \right)} \right\rangle
  =&  - \kappa l_N\left\| {P_N\widetilde u\left( t \right)} \right\|_H^2
  +\kappa l_N \left\langle {P_N u\left( t \right),\widetilde u\left( t \right)} \right\rangle\\
 \leq&\frac{1}{4}\kappa l_N \left\| {P_N u} \right\|_H^2 \le \frac{1}{4}\kappa l_N \left\| {u} \right\|_H^2.
 \end{align*}
For the sixth term, by Young's inequality, we have
\[\langle g(t,x),\widetilde u(t)\rangle_{H}\leq\frac{\lambda}{2}\|\widetilde u(t)\|_{H}^{2}+\frac{2}{\lambda}\|g(t,\cdot)\|_{H}^{2}.\]
Combining the above estimates, we arrive at
 \begin{align}
\begin{split}
&\mathcal{L}\left( {\frac{1}{2}\left\| {\widetilde u\left( t \right)} \right\|_H^2  + \frac{1}{2}(1-\kappa)\left\| {\widetilde\eta\left( t \right)} \right\|_{M_\mu ^0 }^2 } \right) \\
\leq& -\frac{\kappa C(n,\alpha)}{2}\left\| \widetilde u\left( t \right) \right\|_{\dot{H}^{\alpha}(\mathbb{R}^{n})}^2 - \left(\frac{1}{2} \lambda-C_{\sigma}^{2} \right) {\left\| {\widetilde u\left( t \right)} \right\|_H^2 } - \frac{\delta(1-\kappa)}{2}{\left\| {\widetilde\eta\left( t \right)} \right\|_{M_\mu ^0 }^2 } \\
 &- \alpha _1 {\left\| {\widetilde u\left( t \right)} \right\|_{L^p \left( \mathcal{O} \right)}^p }
+ \left\| {\varphi _2 } \right\|_{L^1 \left( \mathcal{O} \right)}+C_{\sigma}^{2}+\frac{2}{\lambda}\|g(t,\cdot)\|_{H}^{2}+\frac{1}{4}\kappa l_N\left\| {u} \right\|_H^2.
 \end{split}
 \end{align}
Since
$$\frac{\mathrm{d}}{\mathrm{d}t}\mathbb{E}\left({\frac{1}{2}\left\| {\widetilde u\left( t \right)} \right\|_H^2  + \frac{1}{2}(1-\kappa)\left\| {\widetilde \eta\left( t \right)} \right\|_{M_\mu ^0 }^2 } \right)=\mathbb{E}\mathcal{L}\left( {\frac{1}{2}\left\| {\widetilde u\left( t \right)} \right\|_H^2  + \frac{1}{2}(1-\kappa)\left\| {\widetilde \eta\left( t \right)} \right\|_{M_\mu ^0 }^2 } \right),$$
we have
 \begin{align}\label{lu2}
\begin{split}
&\frac{\mathrm{d}}{\mathrm{d}t}\mathbb{E}\left({\frac{1}{2}\left\| {\widetilde u\left( t \right)} \right\|_H^2  + \frac{1}{2}(1-\kappa)\left\| {\widetilde \eta\left( t \right)} \right\|_{M_\mu ^0 }^2 } \right)\\
\leq& -\frac{\kappa C(n,\alpha)}{2}\mathbb{E}\left\| \widetilde u\left( t \right) \right\|_{\dot{H}^{\alpha}(\mathbb{R}^{n})}^2  - \left(\frac{1}{2} \lambda-C_{\sigma}^{2} \right)\mathbb{E} {\left\| {\widetilde u\left( t \right)} \right\|_H^2 } - \frac{\delta(1-\kappa)}{2}\mathbb{E}\left\| {\widetilde \eta\left( t \right)} \right\|_{M_\mu ^0 }^2\\
 &- \alpha _1 \mathbb{E}{\left\| {\widetilde u\left( t \right)} \right\|_{L^p \left( \mathcal{O} \right)}^p }
+ \left\| {\varphi _2 } \right\|_{L^1 \left( \mathcal{O} \right)}+C_{\sigma}^{2}+\frac{2}{\lambda}\|g(t,\cdot)\|_{H}^{2}+\frac{1}{4}\kappa l_N \left\| {u} \right\|_H^2.
 \end{split}
 \end{align}
Using Lemma \ref{Le1} and multiplying \eqref{lu2} by $e^{\frac{\delta}{2}t}$ and then integrating on $(\tau-t,\tau)$ with $t>\tau$, we have
\begin{align}\label{lu3}
\begin{split}
&\mathbb{E}\left({\frac{1}{2}\left\| {\widetilde u\left(\tau,\tau-t,0\right)} \right\|_H^2  + \frac{1}{2}(1-\kappa)\left\| {\widetilde \eta\left(\tau,\tau-t, 0 \right)} \right\|_{M_\mu ^0 }^2 } \right)\\
&+\frac{\kappa C(n,\alpha)}{2}\int_{\tau-t}^{\tau}e^{-\frac{\delta}{2}(\tau-s)}\mathbb{E}\left\| {\widetilde u\left(s,\tau- t,0 \right)} \right\|_{\dot{H}^{\alpha}(\mathbb{R}^{n})}^2  \mathrm{d}s\\
&+\alpha_1 \int_{\tau-t}^{\tau}e^{-\frac{\delta}{2}(\tau-s)}\mathbb{E} {\left\| {\widetilde u\left(s,\tau-t,0 \right)} \right\|_{L^p \left( \mathcal{O} \right)}^p } \mathrm{d}s\\
&+\frac{\delta(1-\kappa)}{4}\int_{\tau-t}^{\tau}e^{-\frac{\delta}{2}(\tau-s)}\mathbb{E}\left\| {\widetilde\eta\left(s,\tau-t,0 \right)} \right\|_{M_\mu ^0 }^2\mathrm{d}s\\
&+\left(\frac{1}{2} \lambda-C_{\sigma}^{2}-\frac{\delta}{4} \right)\int_{\tau-t}^{\tau}e^{-\frac{\delta}{2}(\tau-s)}\mathbb{E}\|\widetilde u(s,\tau-t,0)\|_{H}^{2}\mathrm{d}s\\
\leq &\frac{2}{\delta}\left(\left\| {\varphi _2 } \right\|_{L^1 \left( \mathcal{O} \right)}+C_{\sigma}^{2}\right)+\frac{2}{\lambda}\int_{\tau-t}^{\tau}e^{-\frac{\delta}{2}(\tau-s)}\|g(s,\cdot)\|_{H}^{2}\mathrm{d}s\\
&+\frac{1}{4}\kappa l_N \int_{\tau-t}^{\tau}e^{-\frac{\delta}{2}(\tau-s)}\mathbb{E}\left\| {u(\tau,\tau-t,\xi_{1})} \right\|_H^2\mathrm{d}s\\
\leq &\frac{2}{\delta}\left(\left\| {\varphi _2 } \right\|_{L^1 \left( \mathcal{O} \right)}+C_{\sigma}^{2}\right)+\frac{2}{\lambda}\int_{-\infty}^{\tau}e^{-\frac{\delta}{2}(\tau-s)}\|g(s,\cdot)\|_{H}^{2}\mathrm{d}s+\frac{1}{4}\kappa l_N M_{1}\\
&+\frac{1}{4}\kappa l_NM_{1}\int_{-\infty}^{\tau}e^{-\frac{\delta}{2}(\tau-s)}\|g(s,\cdot)\|^{2}\mathrm{d}s.\\
\end{split}
\end{align}
Since $\frac{1-\kappa}{2}\left\| {\widetilde U\left( \tau,\tau-t,0 \right)} \right\|^2_{\mathcal {H}_{\mu}^{0}} \leq \frac{1}{2}\left\| \widetilde u\left(\tau,\tau-t,0\right) \right\|_H^2  + \frac{1}{2}(1-\kappa)\left\| \widetilde \eta\left(\tau,\tau-t, 0 \right)\right\|_{M_\mu ^0 }^2$,  by \eqref{hong}, we have,
$$\E {\left\| {\widetilde U\left( \tau,\tau-t,0 \right)} \right\|^2_{\mathcal {H}_{\mu}^{0}} }
\le M_3+M_3\int_{-\infty}^\tau e^{ - \frac{\delta}{2}\left( {\tau - s} \right)}
  \|g(s,\cdot)\|_{H}^{2} \mathrm{d}s.$$
This completes the proof.
\end{proof}
In what follows, we establish the uniform estimates of the system \eqref{lu} in $\mathcal{H}_{\mu}^{\alpha}$. It is necessary to enumerate the additional conditions below. To derive higher order energy estimates, we can regard $A_{\alpha}$ as the positive self-adjoint operator on $H$ with domain $D(A^{\alpha})$, as introduced in Section 2.1, rather than merely as an operator from $V$ into $V^{*}$.
\begin{itemize}
\item[$(Q2)$]
There exists a constant \(C_r>0\) such that the mapping $\sigma:\mathbb{H}^{\alpha}\to \mathcal{L}_2(U,\mathbb{H}^{\alpha})$ satisfies, for every $u\in \mathbb{H}^{\alpha}$,
\[A_{\alpha}^{1/2}\sigma(u)\in \mathcal{L}_2(U,H),\]
where $\left(A_{\alpha}^{1/2}\sigma(u)\right)v:=A_{\alpha}^{1/2}\bigl(\sigma(u)v\bigr),~ v\in U,$
and
\[\left\|A_{\alpha}^{1/2}\sigma(u)\right\|_{\mathcal{L}_2(U,H)}
\leq C_r\left(1+\left\|A_{\alpha}^{1/2}u\right\|_H\right).\]
\end{itemize}
\begin{lem}\label{Lec2}
Suppose $(P{0})$-$(P{3})$, $(Q{0})$-$(Q{2})$, \eqref{hong} and \eqref{19} hold.
  Then for every $\tau\in \R$ and $D=\{D(t):t\in \R\}\in \mathcal D$, there exists   $T=T(\tau,D)>1$ such that for  all
$t\geq T$, the solution $\widetilde U(t)=(\widetilde u(t),\widetilde \eta(t))$ of \eqref{ecu} satisfies
 \begin{align*}
 \begin{split}
&\E\left\| {\widetilde U\left( {\tau,\tau-t,0} \right)} \right\|_{\mathcal {H}_{\mu}^\alpha}^2
\leq M_5+M_5\int_{-\infty}^\tau e^{ - \frac{\delta}{2} \left( {\tau - s} \right)}
  \|g(s,\cdot)\|_{H}^{2} \mathrm{d}s,
  \end{split}
 \end{align*}
where $M_5>0$ is a   constant  independent of $\tau$,  $D$  and   $\varepsilon$.
\end{lem}
\begin{proof}
We formally derive the uniform estimates of solutions which can be justified by a limiting
process. By \eqref{ecu} and It$\hat{o}$'s formula, we get for $t\geq \tau$,
 \begin{align}\label{shu}
 \begin{split}
 &\mathcal L\left( {\frac{1}{2}\left\| {A_{\alpha}^{1/2}\widetilde u\left( t \right)} \right\|_{H}^2  + \frac{1}{2}(1-\kappa)\left\| {\widetilde \eta\left( t \right)}
 \right\|_{M_\mu ^\alpha}^2 } \right) =  - \kappa\left\| {A_{\alpha} \widetilde{u}\left( t \right)} \right\|_H^2   \\
 &-\langle{f\left( {x,\widetilde u\left( t \right)} \right), A_{\alpha} \widetilde u\left( t \right)}\rangle_{H}+ \langle{g\left( t,x\right), A_{\alpha} \widetilde u\left( t \right)} \rangle_{H}-\lambda\left\| {A_{\alpha}^{1/2}\widetilde u\left( t \right)} \right\|_H^2\\
  &+\frac{1}{2}\left\|A_{\alpha}^{1/2}\sigma \left({\widetilde u\left( t \right)} \right)\right\|_{\mathcal{L}_{2}(U,H)}^2  + (1-\kappa)\left\langle {\mathcal{T}_\mu  \widetilde \eta,\widetilde \eta} \right\rangle _{M_\mu ^\alpha}  +(1-\kappa)
  \left\langle {\widetilde \eta\left( t \right),\widetilde u\left( t \right)} \right\rangle _{M_\mu ^\alpha}\\
  &-\kappa l_N \langle {P_N \left( {\widetilde u\left( t \right) -  u\left( t \right)} \right),
  A_{\alpha}  \widetilde u\left( t \right)}\rangle_{H}-(1-\kappa)
 \left\langle {\widetilde \eta\left( t \right),\widetilde u\left( t \right)} \right\rangle _{M_\mu ^\alpha} \\
  =&   - \kappa\left\| {A_{\alpha} \widetilde{u}\left( t \right)} \right\|_H^2 -\langle{f\left( {x,\widetilde u\left( t \right)} \right), A_{\alpha} \widetilde u\left( t \right)}\rangle_{H}+ \langle{g\left( t,x\right), A_{\alpha} \widetilde u\left( t \right)} \rangle_{H} \\
 &-\lambda\left\| {A_{\alpha}^{1/2}\widetilde u\left( t \right)} \right\|_H^2
  +\frac{1}{2}\left\| A_{\alpha}^{1/2}\sigma \left({\widetilde u\left( t \right)} \right)\right\|_{\mathcal{L}_{2}(U,H)}^2  + (1-\kappa)\left\langle {\mathcal{T}_\mu  \widetilde \eta,\widetilde \eta} \right\rangle _{M_\mu ^\alpha}\\
 & -\kappa l_N\langle {P_N \left( {\widetilde u\left( t \right) -  u\left( t \right)} \right),
  A_{\alpha}  \widetilde u\left( t \right)}\rangle_{H}\\
 \end{split}
 \end{align}
We treat the items in \eqref{shu} one by one. For the second term, by $(P2)$ and $(P3)$, we have
\begin{align*}
-\langle f(x,\widetilde u(t)),A_\alpha\widetilde u(t)\rangle_H=-\langle f(x,\widetilde u(t))-f(x,0),A_\alpha\widetilde u(t)\rangle_H
-\langle f(x,0),A_\alpha\widetilde u(t)\rangle_H.
\end{align*}
For sufficiently regular approximations and the definition of $A_\alpha$ , we have
\begin{align*}
&-\langle f(x,\widetilde u)-f(x,0),A_\alpha\widetilde u\rangle_H\\[1.5ex]
=&-\frac{C(n,\alpha)}{2}\iint_{\mathcal O\times\mathcal O}\frac{[f(x,\widetilde u(x))-f(x,0)-f(y,\widetilde u(y))+f(y,0)][\widetilde u(x)-\widetilde u(y)]
}{|x-y|^{n+2\alpha}}\mathrm{d}x\mathrm{d}y\\
&-C(n,\alpha)\int_{\mathcal O}\int_{\mathbb R^n\setminus\mathcal O}\frac{[f(x,\widetilde u(x))-f(x,0)]\widetilde u(x)}{|x-y|^{n+2\alpha}}\mathrm{d}y\mathrm{d}x\\
=&-\frac{C(n,\alpha)}{2}\iint_{\mathcal O\times\mathcal O}\frac{[f(x,\widetilde u(x))-f(x,\widetilde u(y))][\widetilde u(x)-\widetilde u(y)]}{|x-y|^{n+2\alpha}}\mathrm{d}x\mathrm{d}y\\
&-\frac{C(n,\alpha)}{2}\iint_{\mathcal O\times\mathcal O}\frac{[f(x,\widetilde u(y))-f(y,\widetilde u(y))-f(x,0)+f(y,0)][\widetilde u(x)-\widetilde u(y)]}{|x-y|^{n+2\alpha}}\mathrm{d}x\mathrm{d}y\\
&-C(n,\alpha)\int_{\mathcal O}\int_{\mathbb R^n\setminus\mathcal O}\frac{[f(x,\widetilde u(x))-f(x,0)]\widetilde u(x)}{|x-y|^{n+2\alpha}}\mathrm{d}y\mathrm{d}x.
\end{align*}
By (P2), we obtain
\begin{align*}
-(f(x,\widetilde u(x))-f(x,\widetilde u(y))][\widetilde u(x)-\widetilde u(y))\leq\alpha_3|\widetilde u(x)-\widetilde u(y)|^2
\end{align*}
and
\begin{align*}
-(f(x,\widetilde u(x))-f(x,0))\widetilde u(x)\leq\alpha_3|\widetilde u(x)|^2.
\end{align*}
Moreover, by (P3), we have
\begin{align*}
|f(x,\widetilde u(y))-f(y,\widetilde u(y))-f(x,0)+f(y,0)|\leq2|\psi_4(x)-\psi_4(y)|.
\end{align*}
Combining these inequalities yields
\begin{align*}
&-\langle f(x,\widetilde u)-f(x,0),A_\alpha\widetilde u\rangle_H\\
\leq&\alpha_3\|A_\alpha^{1/2}\widetilde u\|_H^2+C(n,\alpha)\iint_{\mathcal O\times\mathcal O}\frac{|\psi_4(x)-\psi_4(y)||\widetilde u(x)-\widetilde u(y)|}{|x-y|^{n+2\alpha}}\mathrm{d}x\mathrm{d}y\\
\leq&(\alpha_3+\epsilon)\|A_\alpha^{1/2}\widetilde u\|_H^2+\frac{1}{\epsilon}\|A_\alpha^{1/2}\psi_4\|_H^2.
\end{align*}
On the other hand, by (P1), we have
$$|f(x,0)|\leq\psi_3(x).$$
Moreover, it follows from (P3) that
$$|f(x,0)-f(y,0)|\leq|\psi_4(x)-\psi_4(y)|.$$
Consequently, for  every$x\in\mathcal O$, we obtain
\begin{equation*}
\begin{split}
|f(x,0)|&\leq\frac1{|\mathcal O|}\int_{\mathcal O}|f(y,0)|\mathrm{d}y
+\frac1{|\mathcal O|}\int_{\mathcal O}|f(x,0)-f(y,0)|\mathrm{d}y\\[1.0ex]
&\leq|\mathcal O|^{-1/q}\|\psi_3\|_{L^q(\mathcal O)}
+|\psi_4(x)|+|\mathcal O|^{-1/2}\|\psi_4\|_H.
\end{split}
\end{equation*}
Hence,
$$\|f(x,0)\|_H\leq|\mathcal O|^{\frac12-\frac1q}\|\psi_3\|_{L^q(\mathcal O)}+2\|\psi_4\|_H<\infty,$$
this implies that $f(\cdot,0)\in H$. Thus, by Young's inequality, we obtain
$$
-\langle f(x,0),A_\alpha\widetilde u\rangle_H
\leq\|f(x,0)\|_H\|A_\alpha\widetilde u\|_H\leq\frac{\kappa}{4}\|A_\alpha\widetilde u\|_H^2+\frac1\kappa\|f(x,0)\|_H^2
\leq\frac{\kappa}{4}\|A_\alpha\widetilde u\|_H^2+C.$$
Consequently,
\begin{align}\label{4.32}
-\langle f(x,\widetilde u(t)),A_\alpha\widetilde u(t)\rangle_H
\leq(\alpha_3+\epsilon)\|A_\alpha^{1/2}\widetilde u(t)\|_H^2+\frac{\kappa}{4}\|A_\alpha\widetilde u(t)\|_H^2+\frac{1}{\epsilon}\|A_\alpha^{1/2}\psi_4\|_H^2+C.
\end{align}
For the third term, by Young's inequality, we have
 $$\langle g\left( t ,x\right),A_{\alpha} \widetilde u\left( t \right)\rangle_{H}\le
\frac{\kappa}{2}\left\| A_{\alpha} \widetilde u\left( t \right) \right\|_H^2  + \frac{1}{2\kappa}\left\| {g\left( t,\cdot\right)} \right\|_H^2.$$
 For the fifth term, by $(Q2)$, we infer
$$\frac{1}{2}\left\| A_{\alpha}^{1/2}\sigma \left({\widetilde u\left( t \right)} \right)\right\|_{\mathcal{L}_{2}(U,H)}^2\leq C_{r}^{2}\left(1+\| A_{\alpha}^{1/2}\widetilde u(t)\|_{H}^{2}\right).$$
For the sixth term, by \eqref{2.8}, we derive
$$\left\langle {\mathcal{T}_\mu \widetilde \eta, \widetilde \eta} \right\rangle _{M_\mu^\alpha}\leq
- \frac{1}{2}\delta \left\| {\widetilde \eta\left( t \right)} \right\|_{M_\mu^\alpha}^2.$$
For the last term of \eqref{shu}, we obtain
\begin{align}
 \begin{split}
 &-\kappa l_N \langle P_N \left( {\widetilde u\left( t \right) - u\left( t \right)} \right),
A_{\alpha} \widetilde u\left( t \right)\rangle_{H}\\
= & - \kappa l_N \langle A_{\alpha}^{1/2}P_N \left( {\widetilde
  u\left( t \right) - u\left( t \right)} \right),A_{\alpha}^{1/2}\widetilde u\left( t \right)\rangle_{H}  \\
=&- \kappa l_N \left\| A_{\alpha}^{1/2}{P_N \widetilde u\left( t \right)} \right\|_{H}^2  + \kappa l_N
 \langle A_{\alpha}^{1/2}P_N u\left( t \right),A_{\alpha}^{1/2}P_N\widetilde u\left( t \right)\rangle_{H}  \\
\leq&\frac{1}{4}\kappa l_N \left\|A_{\alpha}^{1/2} {P_N u\left( t \right)} \right\|_{H}^2\\
\leq&\frac{1}{4}\kappa l_N \left\|A_{\alpha}^{1/2} {u\left( t \right)} \right\|_{H}^2.
 \end{split}
 \end{align}
Combining the above estimates, we arrive at
\begin{align}\label{shu1}
\begin{split}
&\mathcal L\left( {\frac{1}{2}\left\| {A_{\alpha}^{1/2}\widetilde u\left( t \right)} \right\|_{H}^2  + \frac{1}{2}(1-\kappa)\left\| {\widetilde \eta\left( t \right)}
\right\|_{M_\mu ^\alpha}^2 } \right)\\
&+\frac{\kappa}{4}\left\| {A_{\alpha}\widetilde u\left( t \right)} \right\|_H^2+\frac{\delta(1-\kappa)}{2}\left\| {\widetilde \eta\left( t \right)} \right\|_{M_\mu ^\alpha }^2+\lambda\left\| {A_{\alpha}^{1/2}\widetilde u\left( t \right)} \right\|_H^2\\
 \leq&\left(\alpha_{3}+\epsilon\right)\|A_{\alpha}^{1/2}\widetilde u(t)\|_{H}^{2}
+ \frac{1}{\epsilon}\|A_{\alpha}^{1/2}\psi_{4}\|_{H}^2+ \frac{1}{2\kappa}\left\| {g\left( t,\cdot\right)} \right\|_H^2\\
&+C_{r}^{2}\left(1+\|A_{\alpha}^{1/2}\widetilde u(t)\|_{H}^{2}\right)+\frac{1}{4}\kappa l_N\left\|A_{\alpha}^{1/2}{u\left( t \right)} \right\|_{H}^2+C.
\end{split}
\end{align}
By the definition of the generator \(\mathcal L\), we have
\begin{align}\label{shu72}
&\frac{\mathrm{d}}{\mathrm{d}t}\mathbb E\left( {\frac{1}{2}\left\| {A_{\alpha}^{1/2}\widetilde u\left( t \right)} \right\|_{H}^2  + \frac{1}{2}(1-\kappa)\left\| {\widetilde \eta\left( t \right)}
\right\|_{M_\mu ^\alpha}^2 } \right)\nonumber\\
=&\mathbb E\mathcal L\left( {\frac{1}{2}\left\| {A_{\alpha}^{1/2}\widetilde u\left( t \right)} \right\|_{H}^2  + \frac{1}{2}(1-\kappa)\left\| {\widetilde \eta\left( t \right)}
\right\|_{M_\mu ^\alpha}^2 } \right).
 \end{align}
By Young's inequality, we find
\begin{align}\label{si}
&\left(\alpha_{3}+\epsilon+C_{r}^{2}\right)\left\| {A_{\alpha}^{1/2}\widetilde u\left(t\right)} \right\|_{H}^2 \nonumber\\
=&\left(\alpha_{3}+\epsilon+C_{r}^{2}\right)\langle A_{\alpha}\widetilde u\left(t\right) ,\widetilde u\left(t\right) \rangle_{H}\nonumber\\
\leq&\left(\alpha_{3}+\epsilon+C_{r}^{2}\right)\|A_{\alpha}\widetilde u\left(t\right)\|_{H}\|\widetilde u\left(t\right)\|_{H}\nonumber\\
\leq& \frac{\kappa}{8}\|A_{\alpha}\widetilde u\left(t\right)\|_{H}^{2}+C\|\widetilde u\left(t\right)\|_{H}^{2}.
\end{align}
Then, it follows from \eqref{shu1}-\eqref{si} that
\begin{equation}\label{4.37}
\begin{aligned}
&\quad\frac{\mathrm{d}}{\mathrm{d}t}\mathbb{E}\left(\frac{1}{2}\left\|A_\alpha^{1/2}\widetilde{u}(t)\right\|_H^2+\frac{1}{2}(1-\kappa)
\left\|\widetilde{\eta}(t)\right\|_{M_\mu^\alpha}^2\right)\\
&+\frac{\kappa}{8}\mathbb{E}\left\|A_\alpha\widetilde{u}(t)\right\|_H^2+\frac{\delta(1-\kappa)}{2}
\mathbb{E}\left\|\widetilde{\eta}(t)\right\|_{M_\mu^\alpha}^2+\lambda\mathbb{E}\left\|A_\alpha^{1/2}\widetilde{u}(t)\right\|_H^2\\
&\leq C+C\mathbb{E}\left\|\widetilde{u}(t)\right\|_H^2+\frac{\kappa l_N}{4}\mathbb{E}\left\|A_\alpha^{1/2}u(t)\right\|_H^2+\frac{1}{2\kappa}\|g(t,\cdot)\|_H^2.
\end{aligned}
\end{equation}
Multiplying \eqref{4.37} by $e^{\frac{\delta}{2}r}$ and then integrating on $(\tau-t,\tau)$, we can obtain that
\begin{equation}\label{4.38}
\begin{aligned}
&\mathbb{E}\left(\frac{1}{2}\left\|A_\alpha^{1/2}\widetilde{u}(\tau,\tau-t,0)\right\|_H^2+\frac{1}{2}(1-\kappa)
\left\|\widetilde{\eta}(\tau,\tau-t,0)\right\|_{M_\mu^\alpha}^2\right)\\
&+\frac{\kappa}{8}\int_{\tau-t}^{\tau}e^{-\frac{\delta}{2}(\tau-r)}\mathbb{E}\left\|A_\alpha\widetilde{u}(r,\tau-t,0)\right\|_H^2\mathrm{d}r+\frac{\delta(1-\kappa)}{2}
\int_{\tau-t}^{\tau}e^{-\frac{\delta}{2}(\tau-r)}\mathbb{E}\left\|\widetilde{\eta}(r,\tau-t,0)\right\|_{M_\mu^\alpha}^2\mathrm{d}r\\
&+\lambda\int_{\tau-t}^{\tau}e^{-\frac{\delta}{2}(\tau-r)}\mathbb{E}\left\|A_\alpha^{1/2}\widetilde{u}(r,\tau-t,0)\right\|_H^2\mathrm{d}r\\
\leq& C+C\int_{\tau-t}^{\tau}e^{-\frac{\delta}{2}(\tau-r)}\mathbb{E}\left\|\widetilde{u}(r,\tau-t,0)\right\|_H^2\mathrm{d}r+\frac{\kappa l_N}{4}\int_{\tau-t}^{\tau}e^{-\frac{\delta}{2}(\tau-r)}\mathbb{E}\left\|A_\alpha^{1/2}u(r,\tau-t,\xi_{1})\right\|_H^2\mathrm{d}r\\
&+\frac{1}{2\kappa}\int_{\tau-t}^{\tau}e^{-\frac{\delta}{2}(\tau-r)}\|g(r,\cdot)\|_H^2\mathrm{d}r\\
&+\frac{\delta}{2}\int_{\tau-t}^{\tau}e^{-\frac{\delta}{2}(\tau-r)}\mathbb{E}\left(\frac{1}{2}\left\|A_\alpha^{1/2}\widetilde{u}(r,\tau-t,0)\right\|_H^2+\frac{1}{2}(1-\kappa)
\left\|\widetilde{\eta}(r,\tau-t,0)\right\|_{M_\mu^\alpha}^2\right)\mathrm{d}r.
\end{aligned}
\end{equation}
For the last term on the right-hand side of \eqref{4.38}, we have
\begin{equation}\label{4.39}
\begin{aligned}
\frac{\delta}{4}\left\|A_\alpha^{1/2}\widetilde{u}(r,\tau-t,0)\right\|_H^2\leq&\frac{\delta}{4}\left\|A_\alpha\widetilde{u}(r,\tau-t,0)\right\|_H\left\|\widetilde{u}(r,\tau-t,0)\right\|_H\\
\leq&\frac{\kappa}{8}\left\|A_\alpha\widetilde{u}(r,\tau-t,0)\right\|_H^{2}+C\left\|\widetilde{u}(r,\tau-t,0)\right\|_H^{2}.
\end{aligned}
\end{equation}
Combining \eqref{4.38} with \eqref{4.39}, we have
\begin{equation}\label{4.40}
\begin{aligned}
&\mathbb{E}\left(\frac{1}{2}\left\|A_\alpha^{1/2}\widetilde{u}(\tau,\tau-t,0)\right\|_H^2+\frac{1}{2}(1-\kappa)
\left\|\widetilde{\eta}(\tau,\tau-t,0)\right\|_{M_\mu^\alpha}^2\right)\\
\leq& C+C\int_{\tau-t}^{\tau}e^{-\frac{\delta}{2}(\tau-r)}\mathbb{E}\left\|\widetilde{u}(r,\tau-t,0)\right\|_H^2\mathrm{d}r+\frac{\kappa l_N}{4}\int_{\tau-t}^{\tau}e^{-\frac{\delta}{2}(\tau-r)}\mathbb{E}\left\|A_\alpha^{1/2}u(r,\tau-t,\xi_{1})\right\|_H^2\mathrm{d}r\\
&+\frac{1}{2\kappa}\int_{\tau-t}^{\tau}e^{-\frac{\delta}{2}(\tau-r)}\|g(r,\cdot)\|_H^2\mathrm{d}r.
\end{aligned}
\end{equation}
 By \eqref{4.40}, Lemma \ref{Le1} and Lemma \ref{Lec1}, we find that for every $\tau\in\mathbb{R}$ and $D=\{D(t):t\in\mathbb{R}\}\in\mathcal{D}$, there exists $T=T(\tau,D)>1$, independent of $\varepsilon$ and $\mu$, such that for all $t\geq T$, $\varepsilon\in[0,1]$ and $\xi\in L^{2}_{\mathcal{F}_{\tau-t}}(\Omega,\mathcal{H}_{\mu}^{0})$ with $\mathcal{L}(\xi)\in D(\tau-t)$,
\begin{equation*}
\mathbb{E}\left( {\frac{1}{2}\left\| {A_\alpha^{1/2}\widetilde u\left(\tau,\tau- t ,0\right)} \right\|_{H}^2  + \frac{1}{2}(1-\kappa)\left\| {\widetilde \eta\left( \tau,\tau-t,0 \right)}
\right\|_{M_\mu ^\alpha}^2 } \right)\leq M_{5}+M_{5}\int_{-\infty}^{\tau}e^{-\frac{\delta}{2}(\tau-s)}\|g(s,\cdot)\|_{H}^{2}ds,
\end{equation*}
this combine with  the fact $\frac{1}{2}(1-\kappa)\|\widetilde (u,\widetilde \eta)\|_{\mathcal{H}_{\mu}^{\alpha}}^{2}\leq\frac{1}{2}\|A_\alpha^{1/2}\widetilde u\|_{H}^{2}+\frac{1}{2}(1-\kappa)\|\widetilde \eta\|_{M_{\mu}^{\alpha}}^{2}$, we have
$$\E\left\| {\widetilde U\left( {\tau,\tau-t,0} \right)} \right\|_{\mathcal {H}_{\mu}^\alpha}^2
\le M_5+M_5\int_{-\infty}^\tau e^{ - \frac{\delta}{2} \left( {\tau - s} \right)}
  \|g(s,\cdot)\|_{H}^{2} \mathrm{d}s,$$
which completes the proof.
\end{proof}
In order to derive estimates for the solution of system \eqref{ecu} in the space $E_{\mu}^{\alpha}$, according to the definition of the norm in $E_{\mu}^{\alpha}$, it remains for us to prove the solution of \eqref{ecu} satisfies a stronger bound in $\mathcal{T}_{\mu}$ and $\mathbb{T}^{\mu}$ uniform in time $t$.
\begin{lem}\label{hx2}
Under the hypotheses of $(P0)$-$(P3)$, $(Q0)$-$(Q2)$, \eqref{hong} and \eqref{19}, let $\tilde{U}(t;0)=(\tilde{u}(t;0),\tilde{\eta}(t,\cdot;0))$ be the solution of system \eqref{ecu} with zero initial data.
Then there exists a constant $C$ such that the following bounds hold for all $t \geq0$,
\[\mathbb{E}\|\mathcal{T}_{\mu}\tilde{\eta}(\tau,\tau-t,0)\|^2_{M^0_{\mu}}\leq C,\qquad\text{and}\qquad\mathbb{E}\sup_{r \geq1} r\mathbb{T}^{\mu}_{\tilde{\eta}(\tau,s;\tilde{\eta}_{\tau-t})}(r)\leq C.\]
\end{lem}
\begin{proof}
Since $\tilde{\eta}_{\tau-t}(s)=0$, by \eqref{x}, we find
\[\tilde{\eta}(\tau,s;\tilde{\eta}_{\tau-t})=\chi_{(0,t]}(s)\int_{0}^{s}\tilde{u}(\tau-r,\tau-t,0)\mathrm{d}r+\chi_{(t,\infty)}(s)\int_{0}^{t}\tilde{u}(\tau-r,\tau-t,0)\mathrm{d}r.\]
This implies
\[\mathcal{T}_{\mu}\tilde{\eta}(\tau,s;\tilde{\eta}_{\tau-t})=-\tilde{u}(\tau-s,\tau-t,0)\chi_{(0,t]}(s).\]
Thus, it is obvious that
\begin{align*}
&\mathbb{E}\|\mathcal{T}_{\mu}\tilde{\eta}(\tau,s;\tilde{\eta}_{\tau-t})\|^2_{M^0_{\mu}}\\
=&\mathbb{E}\int_{0}^{t} \mu(s)\|A_{\alpha}^{1/2}\tilde{u}(\tau-s,\tau-t,0)\|^2_{H}\mathrm{d}s
=\mathbb{E}\int_{\tau-t}^{\tau} \mu(\tau-s)\|A_{\alpha}^{1/2}\tilde{u}(s,\tau-t,0)\|^2_{H}\mathrm{d}s.
\end{align*}
By  \eqref{lii2} and the same calculation as in  Lemma \ref{Lec1}, we obtain
\begin{align*}
\mathbb{E}\|\mathcal{T}_{\mu}\tilde{\eta}(\tau,s;\tilde{\eta}_{\tau-t})\|^2_{M^0_{\mu}}\leq&
\mu(0)\int_{\tau-t}^{\tau}e^{-\frac{\delta}{2}(\tau-s)}\mathbb{E}\|A_{\alpha}^{1/2}\tilde{u}(s,\tau-t,0)\|_{H}^{2}\mathrm{d}s\nonumber\\
\leq&M_{6}+M_{6}\int_{-\infty}^{\tau}e^{-\frac{\delta}{2}(\tau-s)}\|g(s,\cdot)\|_{H}^{2}\mathrm{d}s.
\end{align*}
Similarly, for $\sup_{r\ge1} r\mathbb{T}_{\tilde{\eta}(\tau,s;\tilde{\eta}_{\tau-t})}^\mu(r)$, we first recall the representation formula for the history variable $\tilde{\eta}$, namely,
\begin{equation}\label{o}
\begin{aligned}
\tilde{\eta}(\tau,s;\tilde{\eta}_{\tau-t})
=&\chi_{(0,t]}(s)\int_{0}^{s}\tilde{u}(\tau-r,\tau-t,0)\mathrm{d}r+\chi_{(t,\infty)}(s)\int_{0}^{t}\tilde{u}(\tau-r,\tau-t,0)\mathrm{d}r \\
=&\int_0^{s\wedge t}\tilde{u}(\tau-r,\tau-t,0)\mathrm{d}r.
\end{aligned}
\end{equation}
Using the Cauchy--Schwarz inequality, we obtain
\begin{align} \label{o1}
&\|A_{\alpha}^{1/2}\tilde{\eta}(\tau,s;\tilde{\eta}_{\tau-t})\|_H^2 \nonumber\\
=&\left\langle\int_0^{s\wedge t}A_{\alpha}^{1/2}\tilde{u}(\tau-r_1,\tau-t,0)\mathrm{d}r_1,\int_0^{s\wedge t}A_{\alpha}^{1/2}\tilde{u}(\tau-r_2,\tau-t,0)\mathrm{d}r_2\right\rangle_H \nonumber\\
=&\int_0^{s\wedge t}\int_0^{s\wedge t}
\langle A_{\alpha}^{1/2}\tilde{u}(\tau-r_1,\tau-t,0),A_{\alpha}^{1/2}\tilde{u}(\tau-r_2,\tau-t,0)\rangle_H\mathrm{d}r_1\mathrm{d}r_2 \nonumber\\
\leq&(s\wedge t)\int_0^{s\wedge t}A_{\alpha}^{1/2}\tilde{u}(\tau-r',\tau-t,0)\|_H^2\mathrm{d}r' \nonumber\\
\leq& s\int_0^{s\wedge t}\|A_{\alpha}^{1/2}\tilde{u}(\tau-r',\tau-t,0)\|_H^2\mathrm{d}r'.
\end{align}
Thus,
\[
\left\| A_{\alpha}^{1/2}\tilde{\eta}(\tau,s;\tilde{\eta}_{\tau-t}) \right\|_H^2  \leq s \cdot \left\{ \begin{array}{l}
 e^{\frac{\delta}{2} s} \int_{0}^s {e^{ - \frac{\delta}{2} \zeta }
 \left\| {A_{\alpha}^{1/2}\widetilde u\left(\tau-\zeta,\tau-t,0\right)} \right\|_H^2 \mathrm{d}\zeta ,\quad \text{for} ~~s\leq t,}\\
 e^{\frac{\delta}{2} t} \int_0^t {e^{ - \frac{\delta}{2} \zeta}
 \left\| {A_{\alpha}^{1/2}\widetilde u\left(\tau-\zeta,\tau-t,0\right)} \right\|_H^2 \mathrm{d}\zeta,\quad \text{for}~~s > t,}
 \end{array} \right.
\]
Furthermore, we have
\begin{align*}
\left\| A_{\alpha}^{1/2}\tilde{\eta}(\tau,s;\tilde{\eta}_{\tau-t}) \right\|_H^2  \leq &s \cdot e^{\frac{\delta}{2} s}\int_{0}^{t}e^{-\frac{\delta}{2}\zeta}\left\| {A_{\alpha}^{1/2}\widetilde u\left(\tau-\zeta,\tau-t,0\right)}\right \|_{H}^{2}\mathrm{d}\zeta\\
=&s \cdot e^{\frac{\delta}{2} s}\int_{\tau-t}^{\tau}e^{-\frac{\delta}{2}(\tau-\zeta)}\left\| {A_{\alpha}^{1/2}\widetilde u\left(\zeta,\tau-t,0\right)}\right \|_{H}^{2}\mathrm{d}\zeta.
\end{align*}
Consequently,
\begin{align*}
&\mathbb{E}\sup_{r\geq1} r\mathbb{T}_{\tilde{\eta}(\tau,s;\tilde{\eta}_{\tau-t})}^{\mu}(r)\\
=&\mathbb{E}\sup_{r\geq1} r\int_{(0,\frac{1}{r})\cup(r,\infty)}\|A_{\alpha}^{1/2}\tilde{\eta}(\tau,s;\tilde{\eta}_{\tau-t})\|_{H}^{2}\mu(s)\mathrm{d}s\\
=&\mathbb{E}\sup_{r\geq1} r\int_{(0,\frac{1}{r})\cup(r,\infty)}s \cdot e^{\frac{\delta}{2} s}\mu(s)\mathrm{d}s\int_{\tau-t}^{\tau}e^{-\frac{\delta}{2}(\tau-\zeta)}\left\| {A_{\alpha}^{1/2}\widetilde u\left(\zeta,\tau-t,0\right)}\right \|_{H}^{2}\mathrm{d}\zeta\\
\leq&\mathbb{E}\sup_{r\geq1} r\int_{(0,\frac{1}{r})\cup(r,\infty)}\mu(0)s \cdot e^{\frac{\delta}{2} s}e^{-\delta s}\mathrm{d}s\int_{\tau-t}^{\tau}e^{-\frac{\delta}{2}(\tau-\zeta)}\left\| {A_{\alpha}^{1/2}\widetilde u\left(\zeta,\tau-t,0\right)}\right \|_{H}^{2}\mathrm{d}\zeta.
\end{align*}
\end{proof}
For $r\geq 1$, we have
$$r\int_{(0,\frac{1}{r})\cup(r,\infty)}\mu(0)s \cdot e^{\frac{\delta}{2} s}e^{-\delta s}\mathrm{d}s<c(\delta)<\infty.$$
Thus, combining this with Lemma \ref{Lec1}, we have
$$\mathbb{E}\sup_{r\geq1} r\mathbb{T}_{\tilde{\eta}(\tau,s;\tilde{\eta}_{\tau-t})}^{\mu}(r)\leq M_{7}+M_{7}\int_{-\infty}^{\tau}e^{-\frac{\delta}{2}(\tau-s)}\|g(s,\cdot)\|_{H}^{2}\mathrm{d}s.$$
\section{Existence of Pullback Measure Attractors}
\setcounter{equation}{0}
This section is devoted to the existence and uniqueness of $\mathcal{D}$-pullback measure attractors of \eqref{lu} in $\mathcal{P}_{2}(\mathcal{H}_{\mu}^{0})$.

As usual, if $\phi:\mathcal{H}_{\mu}^{0}\rightarrow\mathbb{R}$ is a bounded Borel function, then for $r\leq t$ and $\xi\in \mathcal{H}_{\mu}^{0}$, we set
\begin{equation*}
(p(t,r)\phi)(\xi)=\mathbb{E}(\phi(U(t,r,\xi))),
\end{equation*}
and
\begin{equation*}
p(r,\xi;t,\Gamma)=(p(t,r)1_{\Gamma})(\xi),
\end{equation*}
where $\Gamma\in\mathcal{B}(\mathcal{H}_{\mu}^{0})$ and $1_{\Gamma}$ is the characteristic function of $\Gamma$.

The following properties of $\{p(t,r)\}_{r\leq t}$ are standard results, and we omit their proofs for brevity.
\begin{lem}\label{lem5}
Suppose $(P0)$-$(P3)$, $(Q0)$-$(Q1)$ and \eqref{hong}  hold. Then we have:\\
$(i)$ The family $\{p(t,r)\}_{r\leq t}$ is Feller. That is, for any $r\leq t$, the function $p(t,r)\phi\in C_{b}(\mathcal{H}_{\mu}^{0})$ if $\phi\in C_{b}(\mathcal{H}_{\mu}^{0})$.\\
$(ii)$ For every $r\in\mathbb{R}$ and $\xi\in \mathcal{H}_{\mu}^{0}$, the process $\{U(t,r,\xi)\}_{t\geq r}$ is a $\mathcal{H}_{\mu}^{0}$-valued Markov process.
\end{lem}

Given $t\geq r$ and $\nu\in\mathcal{P}(\mathcal{H}_{\mu}^{0})$, define
\begin{equation*}
p_{*}(t,r)\nu(\cdot)=\int_{\mathcal{H}_{\mu}^{0}}p(r,\xi;t,\cdot)\nu(\mathrm{d}\xi).
\end{equation*}
Then $p_{*}(t,r):\mathcal{P}(\mathcal{H}_{\mu}^{0})\rightarrow\mathcal{P}(\mathcal{H}_{\mu}^{0})$ is the dual operator of $p(t,r)$, that is for any $\varphi\in C_{b}(\mathcal{H}_{\mu}^{0})$ and $\nu\in\mathcal{P}(\mathcal{H}_{\mu}^{0})$,
\begin{equation*}
(p(t,r)\varphi,\nu)=(\varphi,p_{*}(t,r)\nu).
\end{equation*}
By \eqref{pian}, we find that for all $t\geq r$, $p_*(t,r)$ maps $\mathcal{P}_2(\mathcal{H}_\mu^0)$ into
$\mathcal{P}_2(\mathcal{H}_\mu^0)$. We now define a non-autonomous dynamical system
$S(t,\tau)$, $t\geq \tau$, associated with the family of operators
$p_*(t,\tau)$. For $t\in\mathbb{R}^+$ and $\tau\in\mathbb{R}$, let
\[S(t,\tau):\mathcal{P}_2(\mathcal{H}_\mu^0)\to \mathcal{P}_2(\mathcal{H}_\mu^0)\]
be defined by
\[S(t,\tau)\nu=p_*(\tau+t,\tau)\nu,\qquad\nu\in\mathcal{P}_2(\mathcal{H}_\mu^0).\]
\begin{lem}\label{lem6}
Suppose $(P0)$-$(P3)$, $(Q0)$-$(Q1)$ and \eqref{hong}  hold. Then $S(t,\tau)$  is a continuous non-autonomous dynamical system in $\mathcal{P}_{2}(\mathcal{H}_{\mu}^{0})$ generated by \eqref{lu}. More precisely, $S(t,\tau):\mathcal{P}_{2}(\mathcal{H}_{\mu}^{0})\rightarrow\mathcal{P}_{2}(\mathcal{H}_{\mu}^{0})$ satisfies the following conditions:

$(a)$ $S(0,\tau)=I_{\mathcal{P}_{2}(\mathcal{H}_{\mu}^{0})}$, for all $\tau\in\mathbb{R}$;

$(b)$ $S(q+t,\tau)=S(t,\tau+q)\circ S(q,\tau)$, for any $\tau\in\mathbb{R}$ and $t,q\in\mathbb{R}^{+}$;

$(c)$ $S(t,\tau):\mathcal{P}_{2}(\mathcal{H}_{\mu}^{0})\rightarrow\mathcal{P}_{2}(\mathcal{H}_{\mu}^{0})$ is continuous, for every $\tau\in\mathbb{R}$ and $t\in\mathbb{R}^{+}$.
\end{lem}
\begin{proof}
We first prove  $(a)$. Since $S(t,\tau)\nu=p_{*}(t+\tau,\tau)\nu$, let $t=0$, we have $S(0,\tau)\nu=p_{*}(\tau,\tau)\nu$. Thus, $p_{*}(\tau,\tau)\nu=\nu$, that is, $S(0,\tau)=I_{\mathcal{P}_{2}(\mathcal{H}_{\mu}^{0})}$. Next, we prove  $(b)$. For the left-hand side of $(b)$, we have $S(q+t,\tau)=p_{*}(q+t+\tau,\tau)\nu$. On the other hand, for the right-hand side of $(b)$, we have $S(t,\tau+q)S(q,\tau)\nu=S(t,\tau+q)p_{*}(q+\tau,\tau)\nu=p_{*}(q+t+\tau,\tau+q)p_{*}(q+\tau,\tau)\nu$. Then we can obtain $(b)$ from the Markov property of the solutions of \eqref{lu}. Now we prove $(c)$. Suppose $\nu_{n}\rightarrow\nu$ in $\mathcal{P}_{2}(\mathcal{H}_{\mu}^{0})$, we need to claim that $S(t,\tau)\nu_{n}\rightarrow S(t,\tau)\nu$ in $\mathcal{P}_{2}(\mathcal{H}_{\mu}^{0})$ for every $\tau\in\mathbb{R}$ and $t\in\mathbb{R}^{+}$. Let $\varphi\in C_{b}(\mathcal{H}_{\mu}^{0})$, by Lemma \ref{lem5}, we have $p(\tau+t,\tau)\varphi\in C_{b}(\mathcal{H}_{\mu}^{0})$ for all $\tau\in\mathbb{R}$ and $t\in\mathbb{R}^{+}$, and hence
\begin{align}\label{55}
&\lim\limits_{n\rightarrow\infty}(\varphi,S(t,\tau)\nu_{n})
=\lim\limits_{n\rightarrow\infty}(\varphi,p_{*}(\tau+t,\tau)\nu_{n})
=\lim\limits_{n\rightarrow\infty}(p(\tau+t,\tau)\varphi,\nu_{n})\notag\\
&=(p(\tau+t,\tau)\varphi,\nu)
=(\varphi,p_{*}(\tau+t,\tau)\nu)
=(\varphi,S(t,\tau)\nu),
\end{align}
as desired.
\end{proof}

By Lemma \ref{Le1}, we obtain a $\mathcal{D}$-pullback absorbing set for $S$ associated with \eqref{lu}, as stated in the following lemma.
\begin{lem}\label{lem7}
Suppose that $(P0)$-$(P3)$, $(Q0)$-$(Q1)$, \eqref{hong} and \eqref{19} hold. Given $\tau\in\mathbb{R}$, denote by
\begin{equation}\label{56}
K(\tau)=B_{\mathcal{P}_{2}(\mathcal{H}_{\mu}^{0})}\left(L_{1}^{\frac{1}{2}}(\tau)\right),
\end{equation}
where
\begin{equation}\label{57}
L_{1}(\tau)=M_{1}+M_{1}\int_{-\infty}^{\tau}e^{-\frac{\delta}{2}(\tau-s)}\|g(s,\cdot)\|^{2}\mathrm{d}s,
\end{equation}
and $M_{1}>0$ is the same constant as in Lemma \ref{Le1},independent of $\tau$, $\mu$ and $\varepsilon$. Then $K=\{K(\tau):\tau\in\mathbb{R}\}\in\mathcal{D}$ is a closed $\mathcal{D}$-pullback absorbing set of $S$.
\end{lem}
\begin{proof}
{\bf Step 1:} We prove $K(\tau)$ is a closed subset of $\mathcal{P}_{2}(\mathcal{H}_{\mu}^{0})$ for any $\tau\in\mathbb{R}$. For any $m\in \mathbb{N}$ and $\{\nu_{n}\}_{n\in\mathbb{N}}\in K(\tau)$ with $\nu_{n}\rightharpoonup \nu$ weakly, we have
\begin{align*}
&\int_{\mathcal{H}_{\mu}^{0}}\|x\|_{\mathcal{H}_{\mu}^{0}}^{2}\wedge m~\nu(\mathrm{d}x)\\
\leq&\left|\int_{\mathcal{H}_{\mu}^{0}}\|x\|_{\mathcal{H}_{\mu}^{0}}^{2}\wedge m~\nu(\mathrm{d}x)-\int_{\mathcal{H}_{\mu}^{0}}\|x\|_{\mathcal{H}_{\mu}^{0}}^{2}\wedge m~\nu_{n}(\mathrm{d}x)\right|+\int_{\mathcal{H}_{\mu}^{0}}\|x\|_{\mathcal{H}_{\mu}^{0}}^{2}\wedge m~\nu_{n}(\mathrm{d}x)\\
\leq&\left|\int_{\mathcal{H}_{\mu}^{0}}\|x\|_{\mathcal{H}_{\mu}^{0}}^{2}\wedge m~\nu(\mathrm{d}x)-\int_{\mathcal{H}_{\mu}^{0}}\|x\|_{\mathcal{H}_{\mu}^{0}}^{2}\wedge m~\nu_{n}(\mathrm{d}x)\right|+L_{1}(\tau).
\end{align*}
Let $n\rightarrow \infty$ and then $m\rightarrow+\infty$. By Fatou's lemma, we have
$$\int_{\mathcal{H}_{\mu}^{0}}\|x\|_{\mathcal{H}_{\mu}^{0}}^{2}\wedge m~\nu(\mathrm{d}x)\leq L_{1}(\tau).$$
Hence, $\nu\in K(\tau)$, which implies that $K(\tau)$ is a closed subset of $\mathcal{P}_{2}(\mathcal{H}_{\mu}^{0})$ for any $\tau$.

{\bf Step 2:}.  We  prove $K=\{K(\tau):\tau\in\mathbb{R}\}\in\mathcal{D}$. By \eqref{56}-\eqref{57} and \eqref{19}, we have
\begin{align*}
&e^{\frac{\delta}{2}\tau}\|K(\tau)\|^{2}_{\mathcal{P}_{2}(\mathcal{H}_{\mu}^{0})}=e^{\frac{\delta}{2}\tau}L_{1}(\tau)=e^{\frac{\delta}{2}\tau}M_{1}+M_{1}\int_{-\infty}^{\tau}e^{\frac{\delta}{2} s}\|g(s,\cdot)\|^{2}\mathrm{d}s\rightarrow 0,~~~\mbox{as}~\tau\rightarrow-\infty,
\end{align*}
and hence $K=\{K(\tau):\tau\in\mathbb{R}\}\in\mathcal{D}$.

{\bf Step 3:} We prove $K=\{K(\tau)|\tau\in \mathbb{R}\}$ is a closed $\mathcal{D}$-pullback absorbing set for $S$. By \eqref{56} and Lemma \ref{Le1}, we see that for any $\mathcal{L}(\xi):=\nu\in D(\tau-t)$, $\tau\in\mathbb{R}$, and $D=\{D(t):t\in\mathbb{R}\}\in\mathcal{D}$, there exists $T=T(\tau,D)>0$ independent of $\varepsilon$ and $\mu$, such that for all $t\geq T$, $0<\varepsilon\leq 1$, $S$ satisfies
$$S(t,\tau-t)\nu=\mathcal{L}(U(\tau,\tau-t,\xi)).$$
Hence,
$$\|S(t,\tau-t)\nu\|_{\mathcal{P}_{2}(\mathcal{H}_{\mu}^{0})}^{2}=\int_{\mathcal{H}_{\mu}^{0}}\|x\|^{2}\mathrm{d}(S(t,\tau-t)\nu)(x)=\mathbb{E}\|U(\tau,\tau-t,\xi)\|_{\mathcal{H}_{\mu}^{0}}^{2}\leq L_{1}(\tau).$$
Then by the definition of $K(\tau)$, we have
$$S(t,\tau-t)\nu\in K(\tau).$$
Since $\nu\in D(\tau-t)$ is arbitrary, this implies that
\begin{equation}\label{58}
S(t,\tau-t)D(\tau-t)\subseteq K(\tau),
\end{equation}
which along with Step 1 and Step 2 concludes the proof.
\end{proof}
Following, we establish the $\mathcal{D}$-pullback asymptotically compact of $S$ associated with \eqref{lu}.
\begin{lem}\label{lem8}
If $(P0)$-$(P3)$, $(Q0)$-$(Q2)$, \eqref{hong} and \eqref{19} hold. Then $S$ is $\mathcal{D}$-pullback asymptotic compact in $\mathcal{P}_{2}(\mathcal{H}_{\mu}^{0})$. That is, for every $\tau\in\mathbb{R}$, $\{S(t_{n},\tau-t_{n})\nu_{n}\}_{n=1}^{\infty}$ has a convergent subsequence in $\mathcal{P}_{2}(\mathcal{H}_{\mu}^{0})$ whenever $t_{n}\rightarrow+\infty$ and $\nu_{n}\in D(\tau-t_{n})$ with $D\in\mathcal{D}$.
\end{lem}
\begin{proof}
Fix $\tau\in\mathbb{R}$, $D=\{D(t):t\in\mathbb{R}\}\in\mathcal{D}$,
let $t_n\to+\infty$ and
$\nu_n\in D(\tau-t_n)$. For each $n\in\mathbb{N}$, choose
$\xi_n=(\xi_{n,1},\xi_{n,2})
\in L_{\mathcal{F}_{\tau-t_n}}^2
(\Omega,\mathcal{H}_{\mu}^{0})$
such that $
\mathcal{L}(\xi_n)=\nu_n. $
Set
\[U_n=U(\tau,\tau-t_n,\xi_n)=\bigl(u(\tau,\tau-t_n,\xi_{n,1}),\eta(\tau,\tau-t_n,\xi_{n,2})\bigr)\]
and
\[\widetilde U_n=\widetilde U(\tau,\tau-t_n,0)=\bigl(\widetilde u(\tau,\tau-t_n,0),\widetilde\eta(\tau,\tau-t_n,0)\bigr).\]
By Lemmas~\ref{Lec2} and~\ref{hx2}, there exist
$T=T(\tau,D)>0$ and a positive constant $L_2(\tau)$,
independent of $n$, such that, whenever $t_n\geq T$,
\begin{align}\label{5.5}
\mathbb{E}
\|\widetilde U_n\|_{\mathcal{Z}_{\mu}^{\alpha}}^{2}
\leq L_2(\tau).
\end{align}
Now, we show that
$\{\mathcal{L}(\widetilde U_n)\}_{n=1}^{\infty}$
is tight in $\mathcal{H}_{\mu}^{0}$.
Let $\epsilon>0$ be arbitrary. Choose $R>0$ sufficiently large such that
$\frac{L_2(\tau)}{R^2}<\epsilon.$
Since $t_n\to+\infty$, we may choose
$n_0\in\mathbb{N}$ so that $t_n\geq T$ whenever $n\geq n_0$.
For such $n$, applying Chebyshev's inequality, together with \eqref{5.5},
we obtain
\[\begin{aligned}
\mathbb{P}
\left\{\|\widetilde U_n\|_{\mathcal{Z}_{\mu}^{\alpha}}>R\right\}
&\leq\frac{1}{R^2}\mathbb{E}\|\widetilde U_n\|_{\mathcal{Z}_{\mu}^{\alpha}}^{2}
\leq\frac{L_2(\tau)}{R^2}<\epsilon.
\end{aligned}
\]
Therefore,
\[\mathbb{P}
\left\{
\widetilde U_n\in B_{\mathcal{Z}_{\mu}^{\alpha}}(R)
\right\}
\geq 1-\epsilon,
\qquad n\geq n_0,\]
where
$B_{\mathcal{Z}_{\mu}^{\alpha}}(R)
=\left\{
z\in \mathcal{Z}_{\mu}^{\alpha}:
\|z\|_{\mathcal{Z}_{\mu}^{\alpha}}\leq R
\right\}.$
This, together with the compactly  embedding $\mathcal{Z}_{\mu}^{\alpha}\hookrightarrow\mathcal{H}_{\mu}^{0}$, implies that
$\{\mathcal{L}(\widetilde U_n)\}_{n\geq n_0}$
is tight in $\mathcal{H}_{\mu}^{0}$. In addition, by Lemma~\ref{yao}, we have
\[\mathbb{E}\|U_n-\widetilde U_n\|_{\mathcal{H}_{\mu}^{0}}^{2}\leq Ce^{-\delta t_n}\mathbb{E}\|\xi_n\|_{\mathcal{H}_{\mu}^{0}}^{2}.\]
Since $\mathcal{L}(\xi_n)=\nu_n\in D(\tau-t_n)$, we have
$\mathbb{E}\|\xi_n\|_{\mathcal{H}_{\mu}^{0}}^{2}\leq\|D(\tau-t_n)\|_{\mathcal{P}_2(\mathcal{H}_{\mu}^{0})}^{2}.$
It then follows from the definition of $\mathcal{D}$ that
\[\begin{aligned}
\mathbb{E}
\|U_n-\widetilde U_n\|_{\mathcal{H}_{\mu}^{0}}^{2}
&\leq Ce^{-\delta t_n}
\|D(\tau-t_n)\|_{\mathcal{P}_2(\mathcal{H}_{\mu}^{0})}^{2}\longrightarrow 0,\qquad n\to\infty.
\end{aligned}\]
Consequently, $U_n-\widetilde U_n\rightarrow 0~\text{in probability in }\mathcal{H}_{\mu}^{0}.$ Since
$\{\mathcal{L}(\widetilde U_n)\}_{n=1}^{\infty}$
is tight in $\mathcal{H}_{\mu}^{0}$ and
$U_n-\widetilde U_n\to0$ in probability in
$\mathcal{H}_{\mu}^{0}$, the sequence $\{\mathcal{L}(U_n)\}_{n=1}^{\infty}$
is also tight in $\mathcal{H}_{\mu}^{0}$.
By Prokhorov's theorem, there exist a subsequence, still denoted by
$\{\mathcal{L}(U_n)\}_{n\geq1}$, and a probability measure
$\nu\in\mathcal{P}(\mathcal{H}_{\mu}^{0})$ such that
\[\mathcal{L}(U_n)\rightharpoonup\nu~\text{in }\mathcal{P}(\mathcal{H}_{\mu}^{0}).\]
Moreover, by Lemma~\ref{Le1}, for all sufficiently large $n$, we know
\[\begin{aligned}
\int_{\mathcal{H}_{\mu}^{0}}\|\xi\|_{\mathcal{H}_{\mu}^{0}}^{2}\mathcal{L}(U_n)(\mathrm{d}\xi)=\mathbb{E}\|U_n\|_{\mathcal{H}_{\mu}^{0}}^{2}\leq
M_1+M_1\int_{-\infty}^{\tau}e^{-\frac{\delta}{2}(\tau-s)}\|g(s,\cdot)\|_{H}^{2}\mathrm{d}s=: C_\tau<\infty.
\end{aligned}
\]
Hence, by the lower semicontinuity of  weak convergence, we have
\[\begin{aligned}
\int_{\mathcal{H}_{\mu}^{0}}\|\xi\|_{\mathcal{H}_{\mu}^{0}}^{2}\nu(\mathrm{d}\xi)\leq\liminf_{n\to\infty}\int_{\mathcal{H}_{\mu}^{0}}
\|\xi\|_{\mathcal{H}_{\mu}^{0}}^{2}\mathcal{L}(U_n)(\mathrm{d}\xi)\leq C_\tau<\infty.
\end{aligned}
\]
Therefore,
\[\nu\in\mathcal{P}_2(\mathcal{H}_{\mu}^{0}).\]
Consequently, the subsequence
$\{\mathcal{L}(U_n)\}_{n\geq1}$ converges to $\nu$ in
$\mathcal{P}_2(\mathcal{H}_{\mu}^{0})$.

Finally, since $\mathcal{L}(U_n)=S(t_n,\tau-t_n)\nu_n,$
we conclude that
$\{S(t_n,\tau-t_n)\nu_n\}_{n=1}^{\infty}$
has a convergent subsequence in $\mathcal{P}_2(\mathcal{H}_{\mu}^{0})$.
Therefore, $S$ is $\mathcal{D}$-pullback asymptotically compact in
$\mathcal{P}_2(\mathcal{H}_{\mu}^{0})$.
\end{proof}

As a consequence, we obtain the existence and uniqueness of the $\mathcal{D}$-pullback measure attractors for \eqref{lu} on $\mathcal{P}_{2}(\mathcal{H}_{\mu}^{0})$.
\begin{thm}\label{thm1}
If $(P0)$-$(P3)$,\eqref{hong}, \eqref{19} and $(Q0)$-$(Q2)$ hold, then for every $0<\varepsilon\leq1$, $S$ associated with \eqref{lu} has a unique $\mathcal{D}$-pullback measure attractor $\mathcal{A}=\{\mathcal{A}(\tau):\tau\in\mathbb{R}\}\in\mathcal{D}$ in $\mathcal{P}_{2}(\mathcal{H}_{\mu}^{0})$. Moreover, for each $\tau\in\mathbb{R}$, it satisfies
\begin{align*}
\mathcal{A}(\tau)=\omega(K,\tau)=&\{\psi(0,\tau):\psi~is~a~\mathcal{D}\mbox{-}complete~orbit~of~S\}\\
=&\{\xi(\tau):\xi~is~a~\mathcal{D}\mbox{-}complete~solution~of~S\},
\end{align*}
where $K=\{K(\tau):\tau\in\mathbb{R}\}$ is the $\mathcal{D}$-pullback absorbing set of $S$ as given by Lemma \ref{lem7}.
\end{thm}
\begin{proof}
By the definition of $\mathcal D$, it is clear that $\mathcal D$ is inclusion-closed. Lemma \ref{lem6} shows that $S$ is a continuous non-autonomous dynamical system on $\mathcal{P}_{2}(\mathcal{H}_{\mu}^{0})$. In addition, by Lemma \ref{lem7}, $S$ admits a closed
$\mathcal{D}$-pullback absorbing set $K$ in $\mathcal{P}_{2}(\mathcal{H}_{\mu}^{0})$, and by Lemma \ref{lem8}, it is $\mathcal{D}$-pullback asymptotic compact in $\mathcal{P}_{2}(\mathcal{H}_{\mu}^{0})$. Following the argument of [\cite{new3}, Lemma 2.21], we have
$$\mathcal A(\tau)=\omega(K,\tau),~~\tau\in\mathbb R.$$
The pullback asymptotic compactness and continuity of $S$, together with the absorbing property of $K$, imply that $\mathcal A(\tau)$ is nonempty, compact, invariant and pullback attracting. Furthermore,
$$\mathcal A(\tau)\subset K(\tau),~~\tau\in\mathbb R.$$
Since $\mathcal D$ is inclusion-closed and $K\in\mathcal D$, it follows that $\mathcal A\in\mathcal D$. Therefore, $\mathcal A$ is the unique $\mathcal D$-pullback measure attractor. Its characterization by $\mathcal D$-complete orbits and $\mathcal D$-complete solutions follows analogously from \cite[Lemma 2.18]{new3}, . This completes the proof.
\end{proof}
\section{Asymptotic Autonomy of Measure Attractors}
\setcounter{equation}{0}
 This section is devoted
to the asymptotic  autonomy   of the  measure attractor of
problem \eqref{lu} as $\tau\rightarrow +\infty$. That is, in Section 5, we have proved that system \eqref{lu} possesses a  pullback measure attractor $\{\mathcal{A}(\tau)\}_{\tau\in\mathbb{R}}$. Moreover, as $t\rightarrow\infty$, system \eqref{lu} collapses to the following system \eqref{shu2}. We will prove that the pullback measure attractor $\{\mathcal{A}(\tau)\}_{\tau\in\mathbb{R}}$ of system \eqref{lu} converges to the measure attractor $\mathcal{A}_{\infty}$ of system \eqref{shu2}.
\begin{equation}\label{shu2}
\left\{
\begin{aligned}
&\mathrm{d}v(t)=
-\kappa A_{\alpha}v(t)\mathrm{d}t
-(1-\kappa)\int_{0}^{\infty}\mu(s)A_{\alpha}\hat{\eta}(t,s)\mathrm{d}s\mathrm{d}t
-f(x,v(t))\mathrm{d}t-\lambda v(t)\mathrm{d}t\\
&+g_{\infty}(x)\mathrm{d}t+\varepsilon\sigma(v(t))\mathrm{d}W(t),~~~ t>0, x\in\mathcal{O},\\
&\frac{\mathrm{d}}{\mathrm{d}t}\hat{\eta}(t)=\mathcal{T}_{\mu}\hat{\eta}(t)+v(t),~~~ t>0,  x\in\mathcal{O},\\
&v(t,x)=0,\qquad\hat{\eta}(t,s,x)=0,~~~ t>0, s\in \mathbb{R}^{+}, x\in\partial\mathcal{O},\\
&v(0,x):=\xi_{1}(x),\qquad
\hat{\eta}(0,s,x)=\int_{-s}^0 \hat{\psi}(r)\mathrm{d}r=:\xi_{2}(s,x),
\quad s\in\mathbb{R}^+,\ x\in\mathcal{O}.
\end{aligned}
\right.
\end{equation}

First,  we give the abstract result for the
 asymptotic  autonomy    of  pullback measure attractors  of a   non-autonomous dynamical system
 in   a probability measure  space $\mathcal P_2(X)$.

Let  $S(\cdot,\cdot)$ be  a  non-autonomous dynamical system
and $\Phi(\cdot)$ be an autonomous dynamical system  on $\mathcal P_2(X)$, respectively. In particular, the transition semigroup corresponding to $\Phi(\cdot)$ and its dual are denoted by $\hat{p}(\cdot)$ and $\hat{p}^{*}(\cdot)$, respectively.
By Theorem \ref{thm1}, we know $S(\cdot,\cdot)$ has a pullback measure attractor $\{\mathcal A(\tau)\}_{\tau\in \R}$. Suppose further that  $\Phi(\cdot)$
 has a  measure attractor $\mathcal A_{\infty}$.
Suppose   $S(\cdot,\cdot)$ is  asymptotically autonomous to $\Phi(\cdot)$ if for each $t\geq 0$,
\be\label{sem1}
\mathop {\lim }\limits_{n \to+\infty }d_{\mathcal P_2(X)
 \left( {S\left({t,\tau_n}\right)x_{\tau_n},\Phi\left(t\right)x_0}\right)}=0,
\ee
whenever $\tau_n\rightarrow \infty$, $x_{\tau_n} \in \mathcal A(\tau_n)$ and $x_{\tau_n}\rightarrow x_0\in \mathcal{A}_{\infty}$.

We also assume
the following condition: for some $R>0$,
\be\label{sem2}
\bigcup\limits_{\tau \geq 0 } \mathcal A (\tau)\,\,
\text{ is pre-compact   in}\,\,    B_ {\mathcal P_2(X)} (R).
 \ee
Then, we give the abstract theorem of     the
asymptotic autonomy of
   $\mathcal A_{\tau}$  as $\tau\rightarrow +\infty$.
\begin{thm}
\label{semcon}\cite[Theorem 2]{lii}
Suppose \eqref{sem1}-\eqref{sem2} hold. Then
\be  \label{sem4}
d_{\mathcal P_2(X)} (\mathcal A (\tau),
 \mathcal A_\infty)
\to 0,
\quad \text{as} \quad \tau \to   +\infty.
\ee
\end{thm}
Now, we prove the asymptotic  autonomy   of   measure attractor of
problem \eqref{lu} as $\tau\rightarrow +\infty$. We begin by presenting several necessary lemmas and assumptions.

$(G0)$ The function $g$ satisfies that there exists  $M>0$ such that
\[
\mathop {\sup}\limits_{\tau  > 0 } \int_{ - \infty }^0 {e^{\frac{\delta}{2} s}
 \left\| {g\left( {s + \tau },\cdot \right)} \right\|^2 }\mathrm{ d}s < M.
\]

$(G1)$ We assume that for $t>0$,
\[
\mathop {\lim }\limits_{\tau  \to +\infty } \int_0^t {e^{-\left( \alpha_{3}+\frac{1}{2}C_{L}^{2}\right)s}\left\| {g\left( {\tau+s},\cdot \right) - g_\infty(\cdot)  } \right\|^2} \mathrm{ d}s = 0.
\]
\begin{lem}\label{Lsc}
Suppose that $(P0)$-$(P3)$, \eqref{hong}, \eqref{19}, $(Q0)$-$(Q2)$, and $(G0)$-$(G1)$ hold.
Then, for any fixed $t\geq 0$ and any compact subset $K$ of $\mathcal{H}_{\mu}^{0}$,
the solutions $U=(u,\eta)$ and $V=(v,\hat{\eta})$ of systems
\eqref{lu} and \eqref{shu2}, respectively, satisfy
\[
\mathop {\lim }\limits_{\tau  \to +\infty }
\mathop {\sup }\limits_{\xi  \in K}
 \E {\left\| {U\left( {\tau
  + t,\tau ,\xi } \right) - V\left( {t,\xi } \right)} \right\|^2 }  = 0.
\]
\end{lem}
\begin{proof}
Let $z_{1}(t)= u(\tau+t,\tau,\xi_{1})-v(t,\xi_{1})$ and $\zeta_{1}(t)=\eta(\tau+t,s,\tau,\xi_{2})-\hat{\eta}(t,s,\xi_{2})$, then we have
\begin{equation}\label{yao1}
\left\{
\begin{aligned}
&\mathrm{d}z_{1}(t)=-\kappa A_{\alpha}z_{1}(t)\mathrm{d}t
-(1-\kappa)\int_0^\infty \mu(s)A_{\alpha} \zeta_{1}(t,s)\mathrm{d}t
-\left(f(x, u(\tau+t))-f(x,v(t))\right)\mathrm{d}t\\
&-\lambda z_{1}(t)\mathrm{d}t+(g(\tau+t,\cdot)-g_{\infty}(\cdot))\mathrm{d}t+ \varepsilon\left(\sigma( u(\tau+t))-\sigma(v(t))\right)\mathrm{d}W(t), \\[0.5em]
&\frac{\mathrm{d}}{\mathrm{d}t}\zeta_{1}(t)
=\mathcal{T}_\mu \zeta_{1}(t)+z_{1}(t), \\[0.5em]
&\left(z_{1}(0),\zeta_{1}(0)\right)=0.
\end{aligned}
\right.
\end{equation}
Define the basic energy functional $\Psi_0(z_{1},\zeta_{1}):=\frac12\|z_{1}\|_H^2+\frac{1-\kappa}{2}\|\zeta_{1}\|_{M_\mu^0}^2.$
Applying It\^{o}'s formula to $\Psi_0(z_{1}(t),\zeta_{1}(t))$, it yields
\begin{equation}\label{hui}
\begin{aligned}
&\mathrm{d}\Psi_0(z_{1}(t),\zeta_{1}(t))\\[0.8ex]
=&\Bigl[-\frac{\kappa C(n,\alpha)}{2}\|z_{1}(t)\|_{\dot{H}(\mathbb{R}^{n})}^2+(1-\kappa)\langle\mathcal{T}_\mu\zeta_{1}(t),\zeta_{1}(t)\rangle_{M_\mu^0}-\langle f(x, u(\tau+t))-f(x,v(t)),z_{1}(t)\rangle_H\\[0.8ex]
&+\frac{1}{2}\|\sigma(u(\tau+t))-\sigma(v(t))\|_{\mathcal{L}_{2}(U,H)}^{2}-\lambda\|z_{1}(t)\|_{H}^{2}+\langle g(\tau+t,\cdot)-g_{\infty}(\cdot),z_{1}(t)\rangle_{H}\Bigr]\mathrm{d}t\\[0.8ex]
&+\langle z_{1}(t),\sigma(u(\tau+t))-\sigma(v(t))\mathrm{d}W(t)\rangle_{H}.
\end{aligned}
\end{equation}
It follows from the dissipativity of $\mathcal{T}_{\mu}$ in \eqref{lii1} that
\[\langle\mathcal{T}_\mu\zeta_{1}(t),\zeta_{1}(t)\rangle_{M_\mu^0}\leq-\frac{\delta}{2}\|\zeta_{1}(t)\|_{M_\mu^0}^2.\]
Moreover, by $(P2)$, we have
\[-\langle f(x, u(\tau+t))-f(x,v(t)),z_{1}(t)\rangle_H\leq \alpha_{3}\|z_{1}(t)\|_H^2.\]
For the noise term, by assumption $(Q0)$, we know
\[\|\sigma( u(\tau+t))-\sigma(v(t))\|_{\mathcal{L}_{2}(U,H)}^2\leq C_L^{2}\|z_{1}(t)\|_H^2.\]
Finally, combining the above bounds, taking the expectation over \eqref{hui} and  integrating over $(0,t)$. we obtain
\begin{align}\label{sc2}
\begin{split}
& \E\left(\frac12\|z_{1}(t)\|_H^2+\frac{1-\kappa}{2}\|\zeta_{1}(t)\|_{M_\mu^0}^2\right) \\
\le&\E\left(\frac12\|z_{1}(0)\|_H^2+\frac{1-\kappa}{2}\|\zeta_{1}(0)\|_{M_\mu^0}^2 \right)
+ \alpha_{3}\int_0 ^t
{\E {\left\| {z_1\left(r\right)} \right\|^2 } }\mathrm{ d}r \\
 & + \frac{1}{\lambda }\int_0^t {\left\| {g\left( {\tau+r},\cdot \right) - g_\infty (\cdot) } \right\|} ^2 \mathrm{d}r
  + \frac{1}{2}C_L^{2}
   \int_0^t {\E {\left\| {z_1\left( r\right)} \right\|^2 } } \mathrm{d}r.
 \end{split}
\end{align}
By Gronwall's inequality, we have
\begin{align}\label{sc3}
\begin{split}
& \E\left(\frac12\|z_{1}(t)\|_H^2+\frac{1-\kappa}{2}\|\zeta_{1}(t)\|_{M_\mu^0}^2\right) \\
 \le &\E\left( \frac12\|z_{1}(0)\|_H^2+\frac{1-\kappa}{2}\|\zeta_{1}(0)\|_{M_\mu^0}^2
 \right) e^{\left( \alpha_{3}+ \frac{1}{2}C_L^{2}\right)t}\nonumber\\
 &+ \frac{1}{\lambda }\int_0^t {e^{\left( \alpha_{3}+ \frac{1}{2}C_L^{2}\right)\left({t-r}\right)}\left\| {g\left( {\tau+r} ,\cdot\right) - g_\infty (\cdot) } \right\|^2}  \mathrm{d}r\\
  = &\frac{1}{\lambda }\int_0^t {e^{\left( \alpha_{3}+ \frac{1}{2}C_L^{2}\right)\left({t-r}\right)}\left\| {g\left( {\tau+r},\cdot \right) - g_\infty(\cdot)  } \right\|^2}\mathrm{d}r,
 \end{split}
\end{align}
which together with $(G1)$ completes the proof.
\end{proof}
\begin{lem}\label{Lmc}
Assume that $(P0)$-$(P3)$, \eqref{hong}, \eqref{19}, $(Q0)$-$(Q2)$, and $(G0)$-$(G1)$ hold true,
and let $\nu_n\rightharpoonup\nu$ in $\mathcal P_2(\mathcal H_{\mu}^{0})$ and
$\tau_n\to+\infty$. Then
\[
\mathop {\lim }\limits_{n \to \infty } \left( {\varphi,S\left( {t,\tau_n} \right)\nu _n } \right) = \left( {
  \varphi,\Phi\left( {t } \right)\nu} \right),\quad \text{for any }\varphi\in BUC(\mathcal{H}_{\mu}^{0}),
\]
where  $BUC(\mathcal{H}_{\mu}^{0})$  is the family  of
 all bounded uniformly continuous functions defined on $\mathcal{H}_{\mu}^{0}$.
\end{lem}
\begin{proof}
We take $\varphi\in BUC(\mathcal{H}_{\mu}^{0})$.
 The weak convergence of the sequence $\{\nu_n \}_{n=1}^{\infty}
\subseteq   \mathcal P_{2}(\mathcal{H}_{\mu}^{0})$ to $\nu\in  \mathcal P_{2}(\mathcal{H}_{\mu}^{0})$ is equivalent to
that for every  $\varphi\in BUC(\mathcal{H}_{\mu}^{0})$,
$$
\lim_{n\to \infty }
  \left( { \varphi, \nu_n  } \right)
  =\left( { \varphi, \nu  } \right).
  $$
Note that $\nu_n\rightarrow \nu$ in $\mathcal P_2(\mathcal{H}_{\mu}^{0})$,
and hence  for  every $\varepsilon>0$, there exists a
compact set $K=K(\varepsilon) \subset \mathcal{H}_{\mu}^{0}$ such that
\be\label{hbb}
 \nu_n
\left( K \right)\geq 1-\varepsilon, \quad \text{for all }n\in \N.
\ee
By \eqref{hbb}  we obtain for $t\geq 0$,
\begin{align}\label{hcc}
&\left| {\left( {\varphi ,S\left( {t,\tau_n } \right)\nu_n } \right)-\left( {
\varphi, \Phi\left( {t } \right)\nu_n } \right)} \right|\nonumber\\
=&\left|\int_{\mathcal{H}_{\mu}^{0}}\varphi(\xi)\left(S(t,\tau_{n})\nu_{n}\right)(\mathrm{d}\xi)-\int_{\mathcal{H}_{\mu}^{0}}\varphi(\xi)\left(\Phi(t)\nu_{n}\right)(\mathrm{d}\xi)\right|\nonumber\\
=&\left|\int_{\mathcal{H}_{\mu}^{0}}\varphi(\xi)\left(p^{*}(\tau_{n}+t,\tau_{n})\nu_{n}\right)(\mathrm{d}\xi)-\int_{\mathcal{H}_{\mu}^{0}}\varphi(\xi)\left(\hat{p}^{*}(t)\nu_{n}\right)(\mathrm{d}\xi)\right|\nonumber\\
=&\left|\int_{\mathcal{H}_{\mu}^{0}}\left(p(\tau_{n}+t,\tau_{n})\varphi(\xi)\right)\nu_{n}(\mathrm{d}\xi)-\int_{\mathcal{H}_{\mu}^{0}}\left(\hat{p}(t)\varphi(\xi)\right)\nu_{n}(\mathrm{d}\xi)\right|\nonumber\\
=&\left| {\int_{\mathcal{H}_{\mu}^{0}} {\E \varphi\left( {U\left( {\tau_n+t,\tau_n,\xi} \right)}
\right)} \nu_n \left( {\mathrm{d}\xi} \right) -
 \int_{\mathcal{H}_{\mu}^{0}} {\E \varphi\left( {V \left( {t,\xi} \right)}
\right)} \nu_n \left( {\mathrm{d}\xi} \right) } \right| \\
  \le &\int_{\mathcal{H}_{\mu}^{0}} {\E\left| {\varphi\left( {U\left( {\tau_n+t,\tau_n,\xi} \right)} \right)
 - \varphi\left( {V\left( {t,\xi} \right)} \right)} \right|}
 \nu_n \left( {\mathrm{d}\xi} \right)\nonumber\\
 \le& \int_{K} {\E\left| { \varphi\left( {U\left( {\tau_n+t,\tau_n,\xi} \right)} \right)
 - \varphi\left( {V\left( {t,\xi} \right)} \right)} \right|}
  \nu_n \left( {\mathrm{d}\xi} \right)+ 2\varepsilon\sup_{\xi\in \mathcal{H}_{\mu}^{0}} |\varphi(\xi)|.\nonumber
 \end{align}
 Due to  $\varphi\in BUC(\mathcal{H}_{\mu}^{0})$, for every  $\varepsilon>0$,
 there exists   $\delta>0$ such that
   $|\varphi(y)-\varphi(z)|<\varepsilon$
   for all $y,z\in \mathcal{H}_{\mu}^{0}$ with  $\|y-z\|<\delta$.
Consequently, we obtain
\begin{align}\label{hdd}
&\int_{K}\E\left|\varphi\left(U\left(\tau_n+t,\tau_n,\xi\right)\right)-\varphi\left(V\left(t,\xi\right)\right)
\right|\nu_n\left(\mathrm d\xi\right)\nonumber\\
=&\int_K\left(\int_{\left\{\left\|U\left(\tau_n+t,\tau_n,\xi\right)-V\left(t,\xi\right)\right\|
\geq\delta\right\}}\left|\varphi\left(U\left(\tau_n+t,\tau_n,\xi\right)\right)-\varphi\left(V\left(t,\xi\right)\right)
\right|\mathbb P(\mathrm d\omega)\right)\nu_n\left(\mathrm d\xi\right)\nonumber\\
&+\int_K\left(\int_{\left\{\left\|U\left(\tau_n+t,\tau_n,\xi\right)-V\left(t,\xi\right)\right\|
<\delta\right\}}\left|\varphi\left(U\left(\tau_n+t,\tau_n,\xi\right)\right)-\varphi\left(V\left(t,\xi\right)\right)
\right|\mathbb P(\mathrm d\omega)\right)
\nu_n\left(\mathrm d\xi\right)\nonumber\\
\leq&2\sup_{\zeta\in\mathcal H_\mu^0}|\varphi(\zeta)|\int_K\mathbb P\left(\left\|U\left(\tau_n+t,\tau_n,\xi\right)-V\left(t,\xi\right)
\right\|\geq\delta\right)\nu_n\left(\mathrm d\xi\right)\nonumber\\
&+\varepsilon\int_K\mathbb P\left(\left\|U\left(\tau_n+t,\tau_n,\xi\right)-V\left(t,\xi\right)\right\|<\delta\right)\nu_n\left(\mathrm d\xi\right)\nonumber\\
\leq&2\sup_{\zeta\in\mathcal H_\mu^0}|\varphi(\zeta)|\sup_{\xi\in K}\mathbb P\left(\left\|U\left(\tau_n+t,\tau_n,\xi\right)-V\left(t,\xi\right)\right\|\geq\delta\right)\int_K\nu_n\left(\mathrm d\xi\right)+\varepsilon\int_K\nu_n\left(\mathrm d\xi\right)\nonumber\\
\leq&2\sup_{\zeta\in\mathcal H_\mu^0}|\varphi(\zeta)|\sup_{\xi\in K}\mathbb P\left(\left\|U\left(\tau_n+t,\tau_n,\xi\right)-V\left(t,\xi\right)\right\|\geq\delta\right)+\varepsilon.
\end{align}
It follows from Chebyshev's inequality, and
\eqref{hcc}--\eqref{hdd} that, for every $\varepsilon>0$ and all sufficiently
large $n$,
\begin{align*}
&\left|\int_{\mathcal H_{\mu}^{0}}\E \varphi\left(U\left(\tau_n+t,\tau_n,\xi\right)\right)\nu_n(\mathrm d\xi)-\int_{\mathcal H_{\mu}^{0}}\E\varphi\left(V(t,\xi)\right)\nu_n(\mathrm d\xi)\right|\\
\leq&\varepsilon+2\sup_{\zeta\in\mathcal H_{\mu}^{0}}|\varphi(\zeta)|\sup_{\xi\in K}\mathbb P\left(\left\|U\left(\tau_n+t,\tau_n,\xi\right)
-V(t,\xi)\right\|\geq\delta\right)+2\varepsilon\sup_{\zeta\in\mathcal H_{\mu}^{0}}|\varphi(\zeta)|\\
\leq&\varepsilon+\frac{2}{\delta^{2}}\sup_{\zeta\in\mathcal H_{\mu}^{0}}|\varphi(\zeta)|\sup_{\xi\in K}\E\left\|U\left(\tau_n+t,\tau_n,\xi\right)-V(t,\xi)\right\|^{2}+2\varepsilon\sup_{\zeta\in\mathcal H_{\mu}^{0}}|\varphi(\zeta)|.
\end{align*}
By Lemma \ref{Lsc}, we have
\[\lim_{n\to\infty}\sup_{\xi\in K}\E\left\|U\left(\tau_n+t,\tau_n,\xi\right)-V(t,\xi)\right\|^{2}=0.\]
Hence, for the above $\varepsilon>0$, there exists $N_{\varepsilon}\in\mathbb N$ such that, for all $n\geq N_{\varepsilon}$,
\[\frac{1}{\delta^{2}}\sup_{\xi\in K}\E\left\|U\left(\tau_n+t,\tau_n,\xi\right)-V(t,\xi)\right\|^{2}\leq\varepsilon.\]
Consequently,
\begin{align*}
&\limsup_{n\to\infty}\left|\int_{\mathcal H_{\mu}^{0}}\E \varphi\left(U\left(\tau_n+t,\tau_n,\xi\right)\right)\nu_n(\mathrm d\xi)-\int_{\mathcal H_{\mu}^{0}}\E \varphi\left(V(t,\xi)\right)\nu_n(\mathrm d\xi)\right|\\
\leq&\varepsilon+4\varepsilon\sup_{\zeta\in\mathcal H_{\mu}^{0}}|\varphi(\zeta)|.
\end{align*}
Since $\varepsilon>0$ is arbitrary, letting $\varepsilon\to0$ yields
\begin{align*}
\lim_{n\to\infty}\left|\int_{\mathcal H_{\mu}^{0}}\E \varphi\left(U\left(\tau_n+t,\tau_n,\xi\right)\right)\nu_n(\mathrm d\xi)-
\int_{\mathcal H_{\mu}^{0}}\E \varphi\left(V(t,\xi)\right)\nu_n(\mathrm d\xi)\right|=0.
\end{align*}
Together with
$\nu_n\rightharpoonup\nu$ in $\mathcal P_2(\mathcal H_{\mu}^{0})$,
this completes the proof.
\end{proof}
We next show that there exists some $R>0$ such that
$\bigcup_{\tau\geq 0}\mathcal A(\tau)$
is pre-compact in $B_{\mathcal P_2(\mathcal H_\mu^0)}(R)$.
\begin{lem}\label{Lac}
Suppose that $(P0)$--$(P3)$, \eqref{hong}, \eqref{19}, \eqref{zhuo}, $(Q0)$--$(Q2)$ and $(G0)$--$(G1)$ hold. Then there exists a constant $R>0$ such that
 the set $\bigcup_{\tau\geq 0}\mathcal A(\tau)$ is precompact in
$B_{\mathcal P_2(\mathcal H_\mu^0)}(R)$.
\end{lem}
\begin{proof}
By Lemma \ref{Le1} and assumption $(G0)$, there exists $R>0$ such that
$\bigcup_{\tau\geq0}\mathcal A(\tau)
\subset B_{\mathcal P_2(\mathcal H_\mu^0)}(R).$
Let $\{\nu_n\}_{n\geq1}$ be any sequence in $\bigcup_{\tau\geq0}\mathcal{A}(\tau).$
For each $n\geq1$, choose $\tau_n\geq0$ such that $\nu_n\in\mathcal{A}(\tau_n).$
To establish the pre-compactness of
$\bigcup_{\tau\geq0}\mathcal A(\tau)$ in
$B_{\mathcal P_2(\mathcal H_\mu^0)}(R)$, it is enough to show that
the sequence $\{\nu_n\}_{n\geq1}$ admits a convergent subsequence.

By the invariance of the pullback measure attractor
$\{\mathcal A(\tau)\}_{\tau\in\mathbb R}$, for each $n\geq1$
and $m\geq1$, there exists
$\hat{\nu}_{n,m}\in\mathcal A(\tau_n-t_m)$
such that
\be\label{pc1}
\nu_n=S\left( {t_m ,\tau _n-t_m }\right)\hat{\nu }_{n,m},
\ee
where  the sequence $t_m\rightarrow \infty$ as $m\rightarrow \infty$. For each $n\geq1$, choose $m_n\geq1$ sufficiently
large and set $\widehat\nu_n:=\widehat\nu_{n,m_n}.$
Let $\xi_n\in L^2_{\mathcal F_{\tau_n-t_{m_n}}}(\Omega;\mathcal H_\mu^0)$
be a random variable such that
\begin{align}\label{song}
\mathcal L(\xi_n)=\widehat\nu_n.
\end{align}
Set $U_n:=U(\tau_n,\tau_n-t_{m_n},\xi_n)$ and let $\widetilde U_n:=\widetilde U(\tau_n,\tau_n-t_{m_n},0)$
be the solution of the controlled system \eqref{ecu}. By \eqref{pc1}, we have
\begin{align}\label{jiang}
\mathcal L(U_n)=\nu_n.
\end{align}
Since $\mathcal A\in\mathcal D$ and $\delta_0$ has zero second moment, the family $\{\mathcal A(s)\cup\{\delta_0\}:s\in\mathbb R\}$
belongs to $\mathcal D$. By Lemmas \ref{Lec2} and \ref{hx2}, together with assumption (G0), $m_n$ can be
chosen sufficiently large such that there exists a constant $M>0$,
independent of $n$, satisfying
\begin{equation}\label{6.17}
\mathbb E
\|\widetilde U_n\|_{\mathcal{Z}_\mu^\alpha}^2
\leq M.
\end{equation}
In addition, the embedding $\mathcal{Z}_\mu^\alpha\hookrightarrow\mathcal H_\mu^0$ is compact. Thus, the family $
\left\{\mathcal L(\widetilde U_n)\right\}_{n\geq1}$ is tight in $\mathcal H_\mu^0$.

On the other hand, by \eqref{song}, we have
\[\begin{aligned}
\mathbb{E}\|\xi_n\|_{\mathcal{H}_{\mu}^{0}}^{2}=\int_{\mathcal{H}_{\mu}^{0}}\|\xi\|_{\mathcal{H}_{\mu}^{0}}^{2}\widehat{\nu}_n(\mathrm{d}\xi).
\end{aligned}
\]
Since $\widehat{\nu}_n\in\mathcal{A}(\tau_n-t_{m_n})$, Lemma~\ref{yao} implies
\[\begin{aligned}
\mathbb{E}\|U_n-\widetilde{U}_n\|_{\mathcal{H}_{\mu}^{0}}^{2}\leq
C e^{-\delta t_{m_n}}\mathbb{E}\|\xi_n\|_{\mathcal{H}_{\mu}^{0}}^{2}\leq
C e^{-\delta t_{m_n}}\|\mathcal{A}(\tau_n-t_{m_n})\|_{\mathcal{P}_2(\mathcal{H}_{\mu}^{0})}^{2}.
\end{aligned}
\]
Set $s_n:=\tau_n-t_{m_n}.$ We choose $m_n$ sufficiently large so that $s_n\to-\infty~\text{as }n\to\infty.$
Since $t_{m_n}=\tau_n-s_n$ and $\tau_n\geq0$, we obtain
$e^{-\delta t_{m_n}}=e^{-\delta\tau_n}e^{\delta s_n}\leq e^{\delta s_n}.$
Moreover, for all sufficiently large $n$, we have $s_n<0$.
By the proof of Lemma~\ref{yao} and assumption $(G2)$, we take $c=\min\left\{2\left(\lambda+\kappa l_N-\alpha_3-\frac12 C_L^2\right),\delta\right\}=\delta.$
Hence, since $s_n<0$ for all sufficiently large $n$,
$e^{\delta s_n}\leq e^{\frac{\delta}{2}s_n}.$
Therefore,
\[\begin{aligned}
C e^{-\delta t_{m_n}}\|\mathcal{A}(\tau_n-t_{m_n})\|_{\mathcal{P}_2(\mathcal{H}_{\mu}^{0})}^{2}\leq
C e^{\frac{\delta}{2}s_n}\|\mathcal{A}(s_n)\|_{\mathcal{P}_2(\mathcal{H}_{\mu}^{0})}^{2}\longrightarrow0,~ n\to\infty.
\end{aligned}
\]
Furthermore, we have
\begin{align}\label{jiang1}
\mathbb E\|U_n-\widetilde U_n\|_{\mathcal H_\mu^0}^2\rightarrow0.
\end{align}
Consequently, by \eqref{jiang} and \eqref{jiang1}, we have
\begin{align}\label{jiang2}
d_{\mathcal{P}_2(\mathcal{H}_{\mu}^{0})}
\bigl(\nu_n,\mathcal{L}(\widetilde{U}_n)\bigr)
&=\sup_{\substack{\varphi\in L_b(\mathcal{H}_{\mu}^{0})\nonumber\\
\|\varphi\|_L\leq 1}}
\left|\int_{\mathcal{H}_{\mu}^{0}}\varphi(\xi)\,\nu_n(d\xi)
-\int_{\mathcal{H}_{\mu}^{0}}\varphi(\xi)\mathcal{L}(\widetilde{U}_n)(d\xi)\right|\nonumber\\
&=\sup_{\substack{\varphi\in L_b(\mathcal{H}_{\mu}^{0})\nonumber\\\|\varphi\|_L\leq 1}}
\left|\mathbb{E}\varphi(U_n)-\mathbb{E}\varphi(\widetilde{U}_n)\right|\nonumber\\
&\leq\sup_{\substack{\varphi\in L_b(\mathcal{H}_{\mu}^{0})\nonumber\\\|\varphi\|_L\leq 1}}\mathbb{E}\left|\varphi(U_n)-\varphi(\widetilde{U}_n)\right|\nonumber\\
&\leq\mathbb{E}\|U_n-\widetilde{U}_n\|_{\mathcal{H}_{\mu}^{0}}\nonumber\\
&\leq\left(\mathbb{E}\|U_n-\widetilde{U}_n\|_{\mathcal{H}_{\mu}^{0}}^{2}\right)^{1/2}\longrightarrow 0,~ n\to\infty.
\end{align}
In addition, since
$\{\mathcal{L}(\widetilde{U}_n)\}_{n\geq1}$ is tight in
$\mathcal{H}_{\mu}^{0}$, by Prokhorov's theorem, there exist a
subsequence, still denoted by
$\{\mathcal{L}(\widetilde{U}_n)\}_{n\geq1}$, and a probability measure
$\nu\in\mathcal{P}(\mathcal{H}_{\mu}^{0})$ such that
\[\mathcal{L}(\widetilde{U}_n)
\rightharpoonup \nu\quad\text{in }\mathcal{P}(\mathcal{H}_{\mu}^{0}).\]
Since the metric $d_{\mathcal{P}(\mathcal{H}_{\mu}^{0})}$
metrizes the weak convergence of probability measures, we have
\begin{align}\label{tata}
&d_{\mathcal{P}(\mathcal{H}_{\mu}^{0})}
\bigl(\mathcal{L}(\widetilde{U}_n),\nu\bigr)
=\sup_{\substack{\varphi\in L_b(\mathcal{H}_{\mu}^{0})\\\|\varphi\|_L\leq1}}
\left|\int_{\mathcal{H}_{\mu}^{0}}\varphi(\xi)\,\mathcal{L}(\widetilde{U}_n)(\mathrm{d}\xi)-\int_{\mathcal{H}_{\mu}^{0}}\varphi(\xi)\nu(\mathrm{d}\xi)\right|
\longrightarrow0,
\qquad n\to\infty.
\end{align}
Moreover, since $\nu_n\in\mathcal{A}(\tau_n)$, by \eqref{jiang} and $\bigcup_{\tau\geq0}\mathcal{A}(\tau)\subset B_{\mathcal{P}_2(\mathcal{H}_{\mu}^{0})}(R),$ we have
\[\mathbb{E}\|U_n\|_{\mathcal{H}_{\mu}^{0}}^{2}=\int_{\mathcal{H}_{\mu}^{0}}\|\xi\|_{\mathcal{H}_{\mu}^{0}}^{2}\nu_n(\mathrm{d}\xi)\leq R^{2}.\]
Combining this with \eqref{jiang1}, we obtain
\[\begin{aligned}
\left(\mathbb{E}\|\widetilde{U}_n\|_{\mathcal{H}_{\mu}^{0}}^{2}\right)^{1/2}
\leq\left(\mathbb{E}\|U_n\|_{\mathcal{H}_{\mu}^{0}}^{2}\right)^{1/2}
+\left(\mathbb{E}\|U_n-\widetilde{U}_n\|_{\mathcal{H}_{\mu}^{0}}^{2}\right)^{1/2}
\leq R+\left(\mathbb{E}\|U_n-\widetilde{U}_n\|_{\mathcal{H}_{\mu}^{0}}^{2}\right)^{1/2}.
\end{aligned}\]
Since $\mathcal{L}(\widetilde{U}_n)\rightharpoonup \nu~\text{in }\mathcal{P}(\mathcal{H}_{\mu}^{0}),$
the lower semicontinuity  yields
\begin{align*}
\int_{\mathcal{H}_{\mu}^{0}}
\|\xi\|_{\mathcal{H}_{\mu}^{0}}^{2}\,\nu(d\xi)
\leq\liminf_{n\to\infty}\int_{\mathcal{H}_{\mu}^{0}}\|\xi\|_{\mathcal{H}_{\mu}^{0}}^{2}
\mathcal{L}(\widetilde{U}_n)(\mathrm{d}\xi)
\leq R^{2}<\infty.
\end{align*}
Therefore,
\[\nu\in B_{\mathcal P_2(\mathcal H_\mu^0)}(R)\subset\mathcal P_2(\mathcal H_\mu^0).\]
Moreover, since $\mathcal{L}(\widetilde{U}_n),\nu\in\mathcal{P}_2(\mathcal{H}_{\mu}^{0}),$  the \eqref{tata} can be written as
\[d_{\mathcal{P}_2(\mathcal{H}_{\mu}^{0})}\bigl(\mathcal{L}(\widetilde{U}_n),\nu\bigr)\longrightarrow 0,~ n\to\infty.\]
Together with this, \eqref{jiang2} and the triangle inequality yield
\[\begin{aligned}
d_{\mathcal{P}_2(\mathcal{H}_{\mu}^{0})}(\nu_n,\nu)
\leq d_{\mathcal{P}_2(\mathcal{H}_{\mu}^{0})}
\bigl(\nu_n,\mathcal{L}(\widetilde{U}_n)\bigr)+
d_{\mathcal{P}_2(\mathcal{H}_{\mu}^{0})}\bigl(\mathcal{L}(\widetilde{U}_n),\nu\bigr)
\longrightarrow0,~ n\to\infty.
\end{aligned}
\]
Hence, $\{\nu_n\}_{n\geq1}$ admits a convergent subsequence in
$\mathcal{P}_2(\mathcal{H}_{\mu}^{0})$.
Since $\{\nu_n\}_{n\geq1}$ was chosen arbitrarily from
$\bigcup_{\tau\geq0}\mathcal{A}(\tau)$ and the limit $\nu$ belongs to
$B_{\mathcal{P}_2(\mathcal{H}_{\mu}^{0})}(R)$, we conclude that $\bigcup_{\tau\geq0}\mathcal{A}(\tau)$ is precompact in $B_{\mathcal{P}_2(\mathcal{H}_{\mu}^{0})}(R)$.
\end{proof}
The following result establishes the desired asymptotic upper semicontinuity.
\begin{thm}\label{thm_aa}
Under assumptions $(P0)$-$(P3)$, \eqref{hong}, \eqref{19}, \eqref{zhuo}, $(Q0)$-$(Q2)$  and $(G0)$-$(G1)$, we have
\be \label{anta}
\mathop {\lim }\limits_{\tau  \to  + \infty } d_{\mathcal P_2 (\mathcal{H}_{\mu}^{0})}\left
( {\mathcal A\left( \tau  \right), \mathcal A_\infty  } \right) = 0.
\ee
\end{thm}
\begin{proof}
Based   on  Lemmas \ref{Lmc} and \ref{Lac},
we obtain \eqref{anta}  immediately   from Theorem \ref{semcon}.
\end{proof}

\section{Upper Semicontinuity of Pullback Measure Attractors with Respect to the Noise Intensity}
\setcounter{equation}{0}
In this section, we study the upper semicontinuity of the
$\mathcal D$-pullback measure attractors of system \eqref{lu}
as $\varepsilon\to0$. We begin with an abstract upper semicontinuity criterion for
pullback measure attractors on $\mathcal P_2(\mathcal H_\mu^0)$.

Suppose that $\Theta$ is an interval of $\mathbb R$. For each
$\theta\in\Theta$, let $S_\theta$ denote the non-autonomous
dynamical system on $\mathcal P_2(\mathcal H_\mu^0)$ generated by
system \eqref{lu}. Assume that $S_\theta$ possesses a
$\mathcal D$-pullback measure attractor
$\mathcal A_\theta\in\mathcal D$ for every $\theta\in\Theta$.
Suppose further that there exists $\theta_0\in\Theta$ such that,
for every $\tau\in\mathbb R$ and $t\in\mathbb R^+$,
\begin{equation}\label{65}
\lim\limits_{n\rightarrow\infty}\sup\limits_{\nu\in\mathcal{A}_{\theta_{n}}}d_{\mathcal{P}_{p}(X)}
\left(S_{\theta_{n}}(t,\tau)\nu,S_{\theta_{0}}(t,\tau)\nu\right)=0,
\end{equation}
for any $\theta_{n}\rightarrow\theta_{0}$.

In addition, we assume that
\begin{equation}\label{66}
K=\left\{K(\tau)=\bigcup\limits_{\theta\in\Theta}\mathcal{A}_{\theta}(\tau):\tau\in\mathbb{R}\right\}\in\mathcal{D}.
\end{equation}
Then, we give the abstract theorem of the upper semicontinuity of $\mathcal{A}_{\theta}$ as $\theta\rightarrow\theta_{0}$.
\begin{thm}\label{thm2}\cite[Theorem 2.11]{new1}
Suppose \eqref{65}-\eqref{66} hold. Then for $\tau\in\mathbb{R}$,
\begin{equation}\label{67}
\lim\limits_{\theta\rightarrow\theta_{0}}d_{\mathcal{P}_{p}(X)}(\mathcal{A}_{\theta}(\tau),\mathcal{A}_{\theta_{0}}(\tau))=0.
\end{equation}
\end{thm}
Based on the abstract criterion established above, we now consider
the upper semicontinuity of the $\mathcal D$-pullback measure attractors
associated with system \eqref{lu} as $\varepsilon\to0$.  It is worth noting that the conclusions obtained in the preceding sections remain valid when $\varepsilon=0$, in which case the proof becomes simpler. For $\varepsilon\in[0,1]$, denote by $U^{\varepsilon}(t,\tau,\xi)$
the solution of \eqref{lu} with initial value
$\xi\in L^{2}_{\mathcal F_{\tau}}(\Omega,\mathcal H_{\mu}^{0})$, and let
$p_{*}^{\varepsilon}(t,\tau)$ be the associated dual transition operator.
The induced non-autonomous dynamical system on
$\mathcal P_{2}(\mathcal H_{\mu}^{0})$ is defined by
\[S^{\varepsilon}(t,\tau)\nu=p_{*}^{\varepsilon}(\tau+t,\tau)\nu.\]
Let $\mathcal A_{\varepsilon}$ denote its $\mathcal D$-pullback measure
attractor. We next study the convergence of $U^{\varepsilon}$ as
$\varepsilon\to0$.
\begin{lem}\label{guo}
Suppose $(P0)$-$(P3)$, $(Q0)$-$(Q1)$, \eqref{hong} and \eqref{19} hold. Then given $\tau\in\mathbb{R}$, $\varepsilon_{1},\varepsilon_{2}\in[0,1]$, $T>0$ and $\mathcal{K}(\tau)>0$, if $\xi\in L^{2}_{\mathcal{F}_{\tau}}(\Omega,\mathcal{H}_{\mu}^{0})$ with $\mathbb{E}\|\xi\|_{\mathcal{H}_{\mu}^{0}}^{2}\leq\mathcal{K}^{2}(\tau)$, there exists $C=C(\tau,T,\mathcal{K}(\tau),\alpha_{3},C_{\sigma},C_{L})>0$, independent of $\varepsilon_{i}~(i=1,2)$, such that for $t\in[0,T]$,
\begin{equation}\label{68}
\sup\limits_{\mathbb{E}(\|\xi\|^{2})\leq\mathcal{K}^{2}(\tau)}\mathbb{E}\|U^{\varepsilon_{1}}(\tau+t,\tau,\xi)-U^{\varepsilon_{2}}(\tau+t,\tau,\xi)\|_{\mathcal{H}_{\mu}^{0}}^{2}
\leq C|\varepsilon_{1}-\varepsilon_{2}|^{2}.
\end{equation}
\end{lem}
\begin{proof}
For simplicity, throughout the proof we suppress the dependence on the common
initial data $\xi$ and write
$U_i(r):= U^{\varepsilon_i}(r,\tau,\xi)= \bigl(u_i(r),\eta_i(r)\bigr),~r\in[\tau,\tau+t],~i=1,2.$
Define the basic energy functional $\Psi_0(u_{1}-u_{2},\eta_{1}-\eta_{2}):=\frac12\|u_{1}-u_{2}\|_H^2+\frac{1-\kappa}{2}\|\eta_{1}-\eta_{2}\|_{M_\mu^0}^2$. Applying It\^{o}'s formula to $\Psi_0(u_{1}(t)-u_{2}(t),\eta_{1}(t)-\eta_{2}(t))$ and using the dissipativity of the memory, it yields for every $r\in[\tau,\tau+t]$,
\begin{align}\label{guo0}
&\frac12\|u_{1}(r)-u_{2}(r)\|_H^2+\frac{1-\kappa}{2}\|\eta_{1}(r)-\eta_{2}(r)\|_{M_\mu^0}^2\nonumber\\
\leq&
-\int_{\tau}^{r}\langle f(x, u_{1}(l))-f(x,u_{2}(l)),u_{1}(l)-u_{2}(l)\rangle_{H}\mathrm{d}l\nonumber\\
&+\frac{1}{2}\int_{\tau}^{r}\|\varepsilon_{1}\sigma( u_{1}(l))-\varepsilon_{2}\sigma(u_{2}(l))\|_{\mathcal{L}_{2}(U,H)}^{2}\mathrm{d}l\nonumber\\
&+\int_{\tau}^{r}\langle\varepsilon_{1}\sigma(u_{1}(l))-\varepsilon_{2}\sigma(u_{2}(l))\mathrm{d}W(l),u_{1}(l)-u_{2}(l)\rangle.
\end{align}
For the first term on the right-hand side of \eqref{guo0}, by $(P2)$, we have
\[-\int_{\tau}^{r}\langle f(x, u_{1}(l))-f(x,u_{2}(l)),u_{1}(l)-u_{2}(l)\rangle_{H}\mathrm{d}l\leq \alpha_{3}\int_{\tau}^{r} \|u_{1}(l)-u_{2}(l)\|_{H}^{2}\mathrm{d}l.\]
Taking the supremum over $r\in[\tau,\tau+t]$ and then taking expectation yields
\begin{align}\label{guo1}
&\mathbb{E}\left(\sup\limits_{\tau\leq r\leq \tau+t}\left(\frac12\|u_{1}(r)-u_{2}(r)\|_H^2+\frac{1-\kappa}{2}\|\eta_{1}(r)-\eta_{2}(r)\|_{M_\mu^0}^2\right)\right)\nonumber\\
\leq&\alpha_{3}\mathbb{E}\int_{\tau}^{\tau+t}\|u_{1}(l)-u_{2}(l)\|_{H}^{2}\mathrm{d}l\nonumber\\
&+\frac{1}{2}\mathbb{E}\int_{\tau}^{\tau+t}\|\varepsilon_{1}\sigma(u_{1}(l))-\varepsilon_{2}\sigma(u_{2}(l))\|_{\mathcal{L}_{2}(U,H)}^{2}\mathrm{d}l\nonumber\\
&+\mathbb{E}\left(\sup\limits_{\tau\leq r\leq \tau+t}\left|\int_{\tau}^{r}\langle\varepsilon_{1}\sigma( u_{1}(l))-\varepsilon_{2}\sigma(u_{2}(l))\mathrm{d}W(l),u_{1}(l)-u_{2}(l)\rangle\right|\right).
\end{align}
Next, we estimate each term on the right-hand side of \eqref{guo1}.
For the second term on the right-hand side of \eqref{guo1}, by $(Q0)$ and $(Q1)$, we have
\begin{align*}
&\frac{1}{2}\mathbb{E}\int_{\tau}^{\tau+t}\|\varepsilon_{1}\sigma(u_{1}(l))-\varepsilon_{2}\sigma(u_{2}(l))\|_{\mathcal{L}_{2}(U,H)}^{2}\mathrm{d}l\\
\leq&\mathbb{E}\int_{\tau}^{\tau+t}\varepsilon_{1}^{2}\|\sigma( u_{1}(l))-\sigma(u_{2}(l))\|_{\mathcal{L}_{2}(U,H)}^{2}\mathrm{d}l+\mathbb{E}\int_{\tau}^{\tau+t}|\varepsilon_{1}-\varepsilon_{2}|^{2}\| \sigma(u_{2}(l))\|_{\mathcal{L}_{2}(U,H)}^{2}\mathrm{d}l\\
\leq&\varepsilon_{1}^{2}C_L^{2}\int_{\tau}^{\tau+t}\mathbb{E}\left(\sup\limits_{\tau\leq r\leq l}\| u_{1}(r)-u_{2}(r)\|_{H}^{2}\mathrm{d}l\right)+|\varepsilon_{1}-\varepsilon_{2}|^{2}2C_{\sigma}^{2}\int_{\tau}^{\tau+t}\mathbb{E}\left(1+\| u_{2}(l)\|_{H}^{2}\right)\mathrm{d}l.
\end{align*}
For the third term on the right-hand side of \eqref{guo1}, by $(Q0)$, $(Q1)$ and BDG inequality, we have
\begin{align*}
&\mathbb{E}\left(\sup\limits_{\tau\leq r\leq \tau+t}\left|\int_{\tau}^{r}\langle\varepsilon_{1}\sigma( u_{1}(l))-\varepsilon_{2}\sigma(u_{2}(l))\mathrm{d}W(l),u_{1}(l)-u_{2}(l)\rangle\right|\right)\\
\leq&\mathbb{E}\left(\sup\limits_{\tau\leq r\leq \tau+t}\left|\int_{\tau}^{r}\langle\varepsilon_{1}\left(\sigma( u_{1}(l))-\sigma(u_{2}(l))\right)\mathrm{d}W(l),u_{1}(l)-u_{2}(l)\rangle\right|\right)\\
&+\mathbb{E}\left(\sup\limits_{\tau\leq l\leq \tau+t}\left|\int_{\tau}^{r}\langle|\varepsilon_{1}-\varepsilon_{2}|\sigma(u_{2}(l))\mathrm{d}W(l),u_{1}(l)-u_{2}(l)\rangle\right|\right)\\
\leq&\frac{1}{8}\mathbb{E}\left(\sup\limits_{\tau\leq r\leq \tau+t}\|u_{1}(r)-u_{2}(r)\|_{H}^{2}\right)+2\varepsilon_{1}^{2}C_{L}^{2}C_{b}\int_{\tau}^{\tau+t}\mathbb{E}\left(\sup\limits_{\tau\leq r\leq l}\|u_{1}(r)-u_{2}(r)\|_{H}^{2}\right)\mathrm{d}l\\
&+\frac{1}{8}\mathbb{E}\left(\sup\limits_{\tau\leq r\leq \tau+t}\|u_{1}(r)-u_{2}(r)\|_{H}^{2}\right)+4|\varepsilon_{1}-\varepsilon_{2}|^{2}C_{\sigma}^{2}C_{b}\int_{\tau}^{\tau+t}\mathbb{E}\left(1+ \|u_{2}(l)\|_{H}^{2}\right)\mathrm{d}l,
\end{align*}
where $C_b>0$ denotes the constant in the BDG inequality. It follows from above estimate that
\begin{align}\label{guo2}
&\mathbb{E}\left(\sup\limits_{\tau\leq r\leq \tau+t}\left(\frac14\|u_{1}(r)-u_{2}(r)\|_H^2+\frac{1-\kappa}{2}\|\eta_{1}(r)-\eta_{2}(r)\|_{M_\mu^0}^2\right)\right)\nonumber\\
\leq&\left(\alpha_{3}+\varepsilon_{1}^{2}C_L^{2}+2\varepsilon_{1}^{2}C_{L}^{2}C_{b}\right)\int_{\tau}^{\tau+t}\mathbb{E}\left(\sup\limits_{\tau\leq r\leq l}\|u_{1}(r)-u_{2}(r)\|_{H}^{2}\right)\mathrm{d}l\\
&+\left(2|\varepsilon_{1}-\varepsilon_{2}|^{2}C_{\sigma}^{2}+4|\varepsilon_{1}-\varepsilon_{2}|^{2}C_{\sigma}^{2}C_{b}\right)T\nonumber\\
&+\left(2|\varepsilon_{1}-\varepsilon_{2}|^{2}C_{\sigma}^{2}+4|\varepsilon_{1}-\varepsilon_{2}|^{2}C_{\sigma}^{2}C_{b}\right)\int_{\tau}^{\tau+t}\mathbb{E}\| u_{2}(l)\|_{H}^{2}\mathrm{d}l.
\end{align}
By integrating \eqref{lu22} on $(\tau,\tau+t)$, we have
\begin{align}\label{guo33}
\int_{\tau}^{\tau+t}\mathbb{E}\| u_{2}(l)\|_{H}^{2}\mathrm{d}l\leq M_{6}\mathbb{E}\|\xi\|_{\mathcal{H}_{\mu}^{0}}^{2}+M_{6}\int_{\tau}^{\tau+t}\left(1+\|g(l,\cdot)\|_{H}^{2}\right)\mathrm{d}l.
\end{align}
By \eqref{guo2},\eqref{19} and \eqref{guo33}, we find that for every $T>0$, there exists $c_{1}=c_{1}(\tau,T,\mathcal{K}(\tau),\alpha_{3},C_{\sigma},C_{L},\\ \int_{\tau}^{\tau+t}\left(1+\|g(l,\cdot)\|_{H}^{2}\right)\mathrm{d}l, C_{b})>0$, independent of $\varepsilon_{1}$ and $\varepsilon_{2}$, such that for all $t\in[0,T]$ and $\xi\in L^{2}_{\mathcal{F}_{\tau}}(\Omega,\mathcal{H}_{\mu}^{0})$ with $\mathbb{E}\|\xi\|^{2}\leq\mathcal{K}^{2}(\tau)$
\begin{align*}
&\mathbb{E}\left(\sup\limits_{\tau\leq r\leq \tau+t}\left(\frac14\|u_{1}(r)-u_{2}(r)\|_H^2+\frac{1-\kappa}{2}\|\eta_{1}(r)-\eta_{2}(r)\|_{M_\mu^0}^2\right)\right)\\
\leq&\left(\alpha_{3}+\varepsilon_{1}^{2}C_L^{2}+2\varepsilon_{1}^{2}C_{L}^{2}C_{b}\right)\int_{\tau}^{\tau+t}\mathbb{E}\left(\sup\limits_{\tau\leq r\leq l}\left(\|u_{1}(r)-u_{2}(r)\|_{H}^{2}+\|\eta_{1}(r)-\eta_{2}(r)\|_{M_\mu^0}^2\right)\right)\mathrm{d}l+c_{1}|\varepsilon_{1}-\varepsilon_{2}|^{2}T.
\end{align*}
By Gronwall's inequality, we obtain for all $t\in[0,T]$,
\begin{align*}
&\mathbb{E}\left(\sup\limits_{\tau\leq r\leq \tau+t}\left(\frac14\|u_{1}(r)-u_{2}(r)\|_H^2+\frac{1-\kappa}{2}\|\eta_{1}(r)-\eta_{2}(r)\|_{M_\mu^0}^2\right)\right)\\[0.8ex]
\leq&c_{1}|\varepsilon_{1}-\varepsilon_{2}|^{2}Te^{\left(\alpha_{3}+\varepsilon_{1}^{2}C_L^{2}+2\varepsilon_{1}^{2}C_{L}^{2}C_{b}\right)T}.
\end{align*}
Hence,
$$\sup\limits_{\mathbb{E}\|\xi\|^{2}\leq\mathcal{K}^{2}(\tau)}\mathbb{E}\|U^{\varepsilon_{1}}(\tau+t,\tau,\xi)-U^{\varepsilon_{2}}(\tau+t,\tau,\xi)\|_{\mathcal{H}_{\mu}^{0}}^{2}
\leq C|\varepsilon_{1}-\varepsilon_{2}|^{2},$$
as desired.
\end{proof}
\begin{lem}\label{lem9}
Suppose that $(P0)$--$(P3)$, \eqref{hong},  \eqref{19}, and $(Q0)$--$(Q2)$ are satisfied.
For any $\tau\in\mathbb{R}$ and $\mathcal{K}(\tau)>0$,
the following estimate holds for every $t\in\mathbb{R}^{+}$:
\begin{equation*}
\lim\limits_{\varepsilon\rightarrow0}\sup\limits_{\nu\in B_{\mathcal{P}_{2}(\mathcal{H}_{\mu}^{0})}(\mathcal{K}(\tau))}d_{\mathcal{P}_{2}(\mathcal{H}_{\mu}^{0})}
(S^{\varepsilon}(t,\tau)\nu,S^{0}(t,\tau)\nu)=0.
\end{equation*}
\end{lem}
\begin{proof}
For each $\nu\in B_{\mathcal{P}_2(\mathcal{H}_{\mu}^{0})}(\mathcal{K}(\tau)),$ let $\xi_{\nu}\in L_{\mathcal{F}_{\tau}}^{2}(\Omega;\mathcal{H}_{\mu}^{0})$ be such that
$\mathcal{L}(\xi_{\nu})=\nu.$ Then, by the definition of
$B_{\mathcal{P}_2(\mathcal{H}_{\mu}^{0})}(\mathcal{K}(\tau))$, we know
\[\mathbb{E}\|\xi_{\nu}\|_{\mathcal{H}_{\mu}^{0}}^{2}=\int_{\mathcal{H}_{\mu}^{0}}\|\xi\|_{\mathcal{H}_{\mu}^{0}}^{2}\,\nu(d\xi)\leq \mathcal{K}^{2}(\tau).\]
By the definition of
$d_{\mathcal{P}_2(\mathcal{H}_{\mu}^{0})}$, we have
\[\begin{aligned}
&d_{\mathcal{P}_2(\mathcal{H}_{\mu}^{0})}
\bigl(S^{\varepsilon}(t,\tau)\nu,S^{0}(t,\tau)\nu\bigr)\\
&=\sup_{\substack{\varphi\in L_b(\mathcal{H}_{\mu}^{0})\\
\|\varphi\|_L\leq1}}\left|\int_{\mathcal{H}_{\mu}^{0}}\varphi(x)\,S^{\varepsilon}(t,\tau)\nu(\mathrm{d}x)-\int_{\mathcal{H}_{\mu}^{0}}\varphi(x)\,S^{0}(t,\tau)\nu(\mathrm{d}x)\right|\\
&=\sup_{\substack{\varphi\in L_b(\mathcal{H}_{\mu}^{0})\\\|\varphi\|_L\leq1}}\left|\mathbb{E}\varphi\bigl(U^{\varepsilon}(\tau+t,\tau,\xi_{\nu})\bigr)-\mathbb{E}\varphi\bigl(U^{0}(\tau+t,\tau,\xi_{\nu})\bigr)
\right|\\
&\leq\sup_{\substack{\varphi\in L_b(\mathcal{H}_{\mu}^{0})\\\|\varphi\|_L\leq1}}\mathbb{E}
\left|\varphi\bigl(U^{\varepsilon}(\tau+t,\tau,\xi_{\nu})\bigr)-\varphi\bigl(U^{0}(\tau+t,\tau,\xi_{\nu})\bigr)\right|\\
&\leq\mathbb{E}\left\|U^{\varepsilon}(\tau+t,\tau,\xi_{\nu})-U^{0}(\tau+t,\tau,\xi_{\nu})\right\|_{\mathcal{H}_{\mu}^{0}}\\
&\leq\left(\mathbb{E}\left\|U^{\varepsilon}(\tau+t,\tau,\xi_{\nu})-U^{0}(\tau+t,\tau,\xi_{\nu})\right\|_{\mathcal{H}_{\mu}^{0}}^{2}\right)^{1/2}.
\end{aligned}
\]
Therefore,
\[\begin{aligned}
&\sup_{\nu\in
B_{\mathcal{P}_2(\mathcal{H}_{\mu}^{0})}(\mathcal{K}(\tau))}d_{\mathcal{P}_2(\mathcal{H}_{\mu}^{0})}\bigl(S^{\varepsilon}(t,\tau)\nu,S^{0}(t,\tau)\nu\bigr)\\
&\leq\sup_{\nu\in B_{\mathcal{P}_2(\mathcal{H}_{\mu}^{0})}(\mathcal{K}(\tau))}\left(\mathbb{E}\left\|U^{\varepsilon}(\tau+t,\tau,\xi_{\nu})-U^{0}(\tau+t,\tau,\xi_{\nu})\right\|_{\mathcal{H}_{\mu}^{0}}^{2}\right)^{1/2}\\
&\leq\sup_{\substack{\xi\in L_{\mathcal{F}_{\tau}}^{2}(\Omega;\mathcal{H}_{\mu}^{0})\\\mathbb{E}\|\xi\|_{\mathcal{H}_{\mu}^{0}}^{2}\leq \mathcal{K}^{2}(\tau)}}\left(\mathbb{E}
\left\|U^{\varepsilon}(\tau+t,\tau,\xi)-U^{0}(\tau+t,\tau,\xi)\right\|_{\mathcal{H}_{\mu}^{0}}^{2}\right)^{1/2},
\end{aligned}
\]
which along with Lemma \ref{guo} implies that for all $t\in\mathbb{R}^{+}$,
\[\lim_{\varepsilon\to0}\sup_{\nu\in B_{\mathcal{P}_2(\mathcal{H}_{\mu}^{0})}(\mathcal{K}(\tau))}d_{\mathcal{P}_2(\mathcal{H}_{\mu}^{0})}\bigl(S^{\varepsilon}(t,\tau)\nu,S^{0}(t,\tau)\nu\bigr)
=0.\]
This completes the proof.
\end{proof}
In addition, by Lemma \ref{lem7}, we have
\begin{align}\label{guo5}
\mathcal{K}=\{\mathcal{K}(\tau)=\bigcup_{\varepsilon\in[0,1]}\mathcal{A}_{\varepsilon}(\tau):\tau\in\mathbb{R}\}\in\mathcal{D}.
\end{align}
Then the main results of this section are given below.
\begin{thm}\label{thm3}
Suppose $(P0)$-$(P3)$, \eqref{hong}, \eqref{19} and $(Q0)$-$(Q2)$ hold. Then for $\tau\in\mathbb{R}$,
\begin{equation}\label{71}
\lim\limits_{\varepsilon\rightarrow0}d_{\mathcal{P}_{2}(\mathcal{H}_{\mu}^{0})}(\mathcal{A}_{\varepsilon}(\tau),\mathcal{A}_{0}(\tau))=0.
\end{equation}
\end{thm}
\begin{proof}
Based on \eqref{guo5} and Lemma \ref{lem9}, we obtain \eqref{71} immediately from Theorem \ref{thm2}.
\end{proof}

\section{Upper Semicontinuity of Pullback Measure Attractors in the Short-Memory Limit}
\setcounter{equation}{0}
In this section, we investigate the limiting behavior of the
$\mathcal{D}$-pullback measure attractors associated with system \eqref{eu1}
in the short-memory limit. More precisely, as the memory parameter
$\varepsilon_{1}\to0$, the rescaled memory kernel $K_{\varepsilon_{1}}$ concentrates
at the origin and converges, in an appropriate sense, to the Dirac measure
$\delta_0$. Hence, the hereditary memory term is replaced in the limit by
an instantaneous term, and system \eqref{eu1} reduces to the corresponding
memoryless stochastic fractional reaction-diffusion equation. Namely, for
$K=\delta_0$, system \eqref{eu1} becomes
 \begin{equation}\label{kai}
\left\{
\begin{aligned}
&\mathrm{d}u^{0}(t)
=
-(-\Delta)^{\alpha}u^{0}(t)\mathrm{d}t
-f(x,u^{0}(t))\mathrm{d}t-\lambda u^{0}(t)\mathrm{d}t
+g(t,x)\mathrm{d}t
\\[1.0ex]
&+\varepsilon\sigma(u^{0}(t))\mathrm{d}W(t),~~~ t>\tau,\ x\in\mathcal{O},\\[1.0ex]
&u^{0}(t,x)=0,
~~~t>\tau,\ x\in \mathbb{R}^{n}\setminus\mathcal{O},\\[1.0ex]
&u^{0}(\tau,x)=\xi_{1}(x),
~~~ x\in\mathcal{O}.
\end{aligned}
\right.
\end{equation}
More precisely, given \(\varepsilon_{1}>0\),
define
\begin{equation}\label{kai1}
K_{\varepsilon_{1}}(s):=\frac{1}{\varepsilon_{1}}K\left(\frac{s}{\varepsilon_{1}}\right).
\end{equation}
Assuming that
\begin{equation}\label{kai2}
\int_{0}^{\infty}K(s)\mathrm{d}s=1,
\end{equation}
then \(K_{\varepsilon_{1}}\) also satisfies \eqref{kai2} and \(K_{\varepsilon_{1}}\)
converges to \(\delta_{0}\) in the sense of distributions as
\(\varepsilon_{1}\to0\), namely
\[
\int_{0}^{\infty}K_{\varepsilon_{1}}(s)\varphi(s)\,\mathrm{d}s
\to
\varphi(0),
\qquad \text{as } \varepsilon_{1}\to0,
\]
for all test functions \(\varphi\in C_{0}^{\infty}([0,\infty))\), where
\(C_{0}^{\infty}([0,\infty))\) denotes the class of smooth functions over
\([0,\infty)\) with compact support. Thus, upon replacing \(K\) by \(K_{\varepsilon_{1}}\) in \eqref{eu1} and letting
\(\varepsilon_{1}\to0\), we formally recover \eqref{kai} from \eqref{eu1}.
In other words, the past becomes increasingly irrelevant as memory fades away.

In addition, by \eqref{new10} and \eqref{kai1}, we have
\begin{equation}\label{kai3}
\mu_{\varepsilon_{1}}(s)=\frac{1}{\varepsilon_{1}^{2}}
\mu\left(\frac{s}{\varepsilon_{1}}\right).
\end{equation}
For clarity, we use the convention that $\eqref{lu}_{\varepsilon_{1}}$ refers to the system \eqref{lu} with $\mu_{\varepsilon_{1}}$ replacing $\mu$. To be more precise, for each $\varepsilon_{1}\in(0,1]$, the system $\eqref{lu}_{\varepsilon_{1}}$  is given as follows:
\begin{equation}\label{kai4}
\left\{
\begin{aligned}
&\mathrm{d}u^{\varepsilon_{1}}(t)=
-\kappa A_{\alpha}u^{\varepsilon_{1}}(t)\mathrm{d}t
-(1-\kappa)\int_{0}^{\infty}\mu_{\varepsilon_{1}}(s)A_{\alpha}\eta^{\varepsilon_{1}}(t,s)\mathrm{d}s\mathrm{d}t
-f(x,u^{\varepsilon_{1}}(t))\mathrm{d}t\\
&-\lambda u^{\varepsilon_{1}}(t)\mathrm{d}t+g(t,x)\mathrm{d}t+\varepsilon\sigma(u^{\varepsilon_{1}}(t))\mathrm{d}W(t), ~~~t>\tau, x\in\mathcal{O},\\
&\frac{\mathrm{d}}{\mathrm{d}t}\eta^{\varepsilon_{1}}(t)=\mathcal{T}_{\mu}\eta^{\varepsilon_{1}}(t)+u^{\varepsilon_{1}}(t),\qquad t>\tau,  x\in\mathcal{O},\\
&u^{\varepsilon_{1}}(t,x)=0,\qquad\eta^{\varepsilon_{1}}(t,s,x)=0,~~~ t>\tau, s\in \mathbb{R}^{+}, x\in\mathbb{R}^{n}\setminus\mathcal{O},\\
&u^{\varepsilon_{1}}(\tau,x):=\xi_{1}(x),~~~
\eta^{\varepsilon_{1}}(\tau,s,x)=\int_{-s}^0 \psi^{\varepsilon_{1}}(r)\mathrm{d}r:=\xi_{2}(s,x),
~~~ s\in\mathbb{R}^+,\ x\in\mathcal{O}.
\end{aligned}
\right.
\end{equation}
First, we establish an abstract criterion for upper semicontinuity with respect to the memory kernel of pullback measure attractors associated with a family of non-autonomous dynamical systems on the spaces $\mathcal{P}_{2}(\mathcal{H}_{\mu_{\varepsilon_{1}}}^{0})$.
 Let
$S_{\mu_{\varepsilon_{1}}}(t,\tau):\mathcal P_{2}(\mathcal{H}_{\mu_{\varepsilon_{1}}}^{0})\to\mathcal P_{2}(\mathcal{H}_{\mu_{\varepsilon_{1}}}^{0}),~~t\in\mathbb{R}^{+},\ \tau\in\mathbb R,$
be the continuous non-autonomous dynamical system generated by the equation \eqref{kai4} with memory parameter $\mu_{\varepsilon_{1}}$, and let
$S_{0}(t,\tau):\mathcal P_{2}(H)\to\mathcal P_{2}(H)$ be the continuous non-autonomous dynamical system generated by the corresponding memoryless equation \eqref{kai}.

By Theorem \ref{thm1}, $S_{\mu_{\varepsilon_{1}}}$ possesses a \(\mathcal D_{\mu_{\varepsilon_{1}}}\)-pullback measure attractor
\[\mathcal A_{\mu_{\varepsilon_{1}}}=\{\mathcal A_{\mu_{\varepsilon_{1}}}(\tau):\tau\in\mathbb R\}.\]
Suppose that \(S_{0}\) possesses a \(\mathcal D_{0}\)-pullback measure attractor $\mathcal A_0=\{\mathcal A_0(\tau):\tau\in\mathbb R\}$.
Let $\mathcal M:\mathcal H_{\mu_{\varepsilon_{1}}}^{0}\to H$ be the mapping which extracts the first component of each element in
$\mathcal H_{\mu_{\varepsilon_{1}}}^{0}$, namely $\mathcal M U=u,$ $U=(u,\eta)\in\mathcal H_{\mu_{\varepsilon_{1}}}^{0}.$  Let $\mathcal I:H\to\mathcal H_{\mu_{\varepsilon_{1}}}^{0}$
be the canonical embedding defined by $\mathcal I u=(u,0),$ $u\in H.$ By \eqref{lem7}, we know that $K_{\varepsilon_1}=\{ K_{\varepsilon_1}(\tau):\tau\in\mathbb R\}$ is the $\mathcal{D}_{\mu_{\varepsilon_{1}}}$-pullback absorbing set of $S_{\mu_{\varepsilon_{1}}}$.

We next establish that the projection $\mathcal M$ maps the pullback absorbing family of $S_{\mu_{\varepsilon_1}}$ into a pullback absorbing family for the limiting dynamical system $S_0$.
\begin{lem}\label{fei}
Let $K_{\varepsilon_1}=\{K_{\varepsilon_1}(\tau):\tau\in\mathbb R\}$ be the $\mathcal{D}_{\mu_{\varepsilon_{1}}}$-pullback absorbing set of $S_{\mu_{\varepsilon_{1}}}$.
Define
\[K_{0,\varepsilon_{1}}(\tau)=\{\nu\circ \mathcal{M}^{-1}:\nu\in K_{\varepsilon_{1}}(\tau)\},\qquad \tau\in\mathbb{R}.\]
Then
\[K_{0,\varepsilon_{1}}=\{K_{0,\varepsilon_{1}}(\tau):\tau\in\mathbb{R}\}\in \mathcal{D}_0,\]
where $\mathcal{D}_0=\left\{\mathcal{D}_0=\{\mathcal{D}_0(\tau):\tau\in\mathbb{R}\}\subset \mathcal{P}_2(H):
\lim_{\tau\to-\infty} e^{\frac{\delta}{2} \tau}\|\mathcal{D}_0(\tau)\|_{\mathcal{P}_2(H)}^2=0
\right\}.$
\end{lem}

\begin{proof}
For any \(\tau\in\mathbb{R}\) and any \(\nu\in K_{\varepsilon_{1}}(\tau)\), by the definition of the operator $\mathcal{M}$, we have
\begin{align*}
\int_H \|u\|_H^2\mathrm{d}(\nu\circ \mathcal{M}^{-1})(u)
=&
\int_{\mathcal{H}_{\mu_{\varepsilon_1}}^0}\|\mathcal{M}(u,\eta)\|_H^2\mathrm{d}\nu(u,\eta)=\int_{\mathcal{H}_{\mu_{\varepsilon_1}}^0}\|u\|_H^2\mathrm{d}\nu(u,\eta)\nonumber\\
\leq& C\int_{\mathcal{H}_{\mu_{\varepsilon_1}}^0}\|(u,\eta)\|_{\mathcal{H}_{\mu_{\varepsilon_1}}^0}^2\mathrm{d}\nu(u,\eta).
\end{align*}
where $\nu\circ\mathcal M^{-1}$  defined by
$(\nu\circ\mathcal M^{-1})(A)=\nu(\mathcal M^{-1}(A))$ for every Borel set $A\subset H$. By Lemma \ref{lem7}, we know for every $\nu\in K_{\varepsilon_{1}}(\tau)$, there exists a positive
function $L_1(\tau)$ such that
\[\sup_{0<\varepsilon_1\leq1}\sup_{\nu\in K_{\varepsilon_1}(\tau)}\int_{\mathcal H^0_{\mu_\varepsilon}}\|(u,\eta)\|^2_{\mathcal H^0_{\mu_\varepsilon}}\mathrm{d}\nu(u,\eta)\le L_1(\tau).\]
Therefore, by the definition of $K_{0,\varepsilon_{1}}(\tau)$, we have
\[\int_H \|u\|_H^2\mathrm{d}(\nu\circ \mathcal{M}^{-1})(u)\leq C L_1(\tau),\]
which implies
\[\sup_{0<\varepsilon_1\leq1}\|K_{0,\varepsilon_{1}}(\tau)\|_{\mathcal{P}_2(H)}^2\leq C L_1(\tau).\]
Consequently,
\[e^{\frac{\delta}{2} \tau}\sup_{0<\varepsilon_1\leq1}\|K_{0,\varepsilon_{1}}(\tau)\|_{\mathcal{P}_2(H)}^2\leq C e^{\frac{\delta}{2} \tau}L_1(\tau).\]
From assumption \eqref{19} and Lemma \ref{lem7}, we obtain
\[\lim_{\tau\to-\infty}e^{\frac{\delta }{2}\tau}\sup_{0<\varepsilon_1\leq1}\|K_{0,\varepsilon_{1}}(\tau)\|_{\mathcal{P}_2(H)}^2=0.\]
According to the definition of $\mathcal{D}_0$, we have
\[K_{0,\varepsilon_{1}}=\{K_{0,\varepsilon_{1}}(\tau):\tau\in\mathbb{R}\}\in \mathcal{D}_0.\]
The proof is complete.
\end{proof}
For later use, define
$K_0(\tau)=\overline{\bigcup_{0<\varepsilon_1\le 1}
K_{0,\varepsilon_1}(\tau)},$ $\tau\in\mathbb R.$
Then
$K_0=\{K_0(\tau):\tau\in\mathbb R\}\in \mathcal{D}_0.$
\begin{lem}\label{fei1}
Suppose that $(P0)$-$(P3)$, $(Q0)$-$(Q2)$, \eqref{hong}, \eqref{19}  and \eqref{kai2} hold. For every $\varepsilon_1\in(0,1]$
and $R>0$, define
\[\begin{aligned}
B_{\varepsilon_1}(R):=\Bigg\{\nu_{\varepsilon_1}\in\mathcal P_2( \mathcal{H}_{\mu_{\varepsilon_1}}^\alpha):
\int_{\mathcal{H}_{\mu_{\varepsilon_1}}^\alpha}\left(\|A_{\alpha}^{1/2}u\|_{H}^2+\|\eta\|_{M_{\mu_{\varepsilon_1}}^\alpha}^2\right)\mathrm{d}\nu_{\varepsilon_1}(u,\eta)\le R\Bigg\}.
\end{aligned}
\]
Then, for every $\tau\in\mathbb R$, $t>\tau$ and $R>0$,
\[\lim_{\varepsilon_1\to0}\sup_{\nu_{\varepsilon_1}\in B_{\varepsilon_1}(R)}
d_{\mathcal P_2(\mathcal H_{\mu_{\varepsilon_1}}^0)}
\left(S_{\mu_{\varepsilon_1}}(t-\tau,\tau)\nu_{\varepsilon_1},\left[S_0(t-\tau,\tau)(\nu_{\varepsilon_1}\circ \mathcal{M}^{-1})\right]\circ \mathcal{I}^{-1}\right)=0.\]
\end{lem}
\begin{proof}
Let $\xi=(\xi_1,\xi_2)$ be an $\mathcal H_{\mu_{\varepsilon_1}}^\alpha$-valued random variable such that $\mathcal L(\xi)=\nu_{\varepsilon_1}\in B_{\varepsilon_1}(R).$
By the definition of $B_{\varepsilon_1}(R)$, we have
\begin{equation}\label{8.6}
\mathbb E\|A_{\alpha}^{1/2}\xi_1\|_H^2+\mathbb E\|\xi_2\|_{M_{\mu_{\varepsilon_1}}^\alpha}^2\leq R.
\end{equation}
Since $\mathcal{H}_{\mu_{\varepsilon_1}}^\alpha\hookrightarrow\mathcal{H}_{\mu_{\varepsilon_1}}^0,$ the random variable $\xi$ can also be regarded as an
$\mathcal{H}_{\mu_{\varepsilon_1}}^0$-valued initial value.
Let $U^{\varepsilon_{1}}=(u^{\varepsilon_1}, \eta^{\varepsilon_1})$ be the solution of the short-memory system \eqref{kai4} corresponding to the initial value $\xi=(\xi_1,\xi_2)$.
We introduce an auxiliary history variable associated with the
memoryless solution $u^0$. More precisely, let $U^{0,\varepsilon_1}=(u^0,\eta^{0,\varepsilon_1})$
be determined by
\begin{equation}\label{8.7}
\left\{\begin{aligned}
&\mathrm{d}u^0(r)
=-A_\alpha u^0(r)\mathrm{d}r-f(x,u^0(r))\mathrm{d}r-\lambda u^0(r)\mathrm{d}r+g(r,x)\mathrm{d}r\\
&+\varepsilon\sigma(u^0(r))\mathrm{d}W(r),~~~~r>\tau, x\in\mathcal{O},\\
&\frac{\mathrm{d}}{\mathrm{d}r}\eta^{0,\varepsilon_1}(r)
=\mathcal{T}_{\mu_{\varepsilon_1}}\eta^{0,\varepsilon_1}(r)+u^0(r),~~~~s\in\mathbb{R}^{+},r>\tau, x\in\mathcal{O},\\
&u^{0}(t,x)=0,~~~~r>\tau, x\in\mathbb{R}^{n}\setminus\mathcal{O},\\
&u^0(\tau,x)=\xi_1(x),\qquad\eta^{0,\varepsilon_1}(\tau,s,x)=\xi_2(s,x),~~~~s\in\mathbb{R}^{+},x\in\mathcal{O}.
\end{aligned}
\right.
\end{equation}
Notice that the first component of \eqref{8.7} is exactly the memoryless problem \eqref{kai}, whereas the second component is only an auxiliary history equation.
 By the representation formula \eqref{x}, for $r>\tau$, we have
\begin{equation}\label{8.8}
\eta^{0,\varepsilon_1}(r,s)=
\begin{cases}
\displaystyle\int_0^su^0(r-q)\mathrm{d}q,&0<s\leq r-\tau,\\[3mm]
\displaystyle\xi_2(s-(r-\tau))+\int_0^{r-\tau}u^0(r-q)\mathrm{d}q,&s>r-\tau.
\end{cases}
\end{equation}
Set $z^{\varepsilon_1}(r)=u^{\varepsilon_1}(r)-u^0(r),~\zeta^{\varepsilon_1}(r)=\eta^{\varepsilon_1}(r)-\eta^{0,\varepsilon_1}(r).$
Since the two extended systems start from the same initial value,
we have
\begin{equation}\label{8.9}
\left\{
\begin{aligned}
&\mathrm{d}z^{\varepsilon_1}(r)=-\kappa A_\alpha z^{\varepsilon_1}(r)\mathrm{d}r-\lambda z^{\varepsilon_1}(r)\mathrm{d}r
-\bigl[f(x,u^{\varepsilon_1}(r))-f(x,u^0(r))\bigr]\mathrm{d}r \\
&-(1-\kappa)\int_0^\infty\mu_{\varepsilon_1}(s)A_\alpha\eta^{\varepsilon_1}(r,s)\mathrm{d}s\mathrm{d}r
+(1-\kappa)A_\alpha u^0(r)\mathrm{d}r \\
&+\varepsilon\bigl[\sigma(u^{\varepsilon_1}(r))
-\sigma(u^0(r))\bigr]\mathrm{d}W(r),~~~~r>\tau, x\in \mathcal{O},\\
&\frac{\mathrm{d}}{\mathrm{d}r}\zeta^{\varepsilon_1}(r)
=\mathcal{T}_{\mu_{\varepsilon_1}}\zeta^{\varepsilon_1}(r)
+z^{\varepsilon_1}(r),~~~~s\in \mathbb{R}^{+},r>\tau, x\in \mathcal{O},\\
&z^{\varepsilon_1}(r,x)=0,~~~~r>\tau,x\in \mathbb{R}^{n}\setminus\mathcal{O},\\
&z^{\varepsilon_1}(\tau,x)=0,~
\zeta^{\varepsilon_1}(\tau,s,x)=0,~~~~s\in \mathbb{R}^{+}, x\in \mathcal{O}.\\
\end{aligned}
\right.
\end{equation}
Then define $\Psi^{\varepsilon_1}(r)=\frac12\|z^{\varepsilon_1}(r)\|_H^2+\frac{1-\kappa}{2}\|\zeta^{\varepsilon_1}(r)\|_{M_{\mu_{\varepsilon_1}}^0}^2.$
Using \eqref{lii2} and \eqref{kai3}, we have
\begin{align}\label{yaot}
\mu_{\varepsilon_1}'(s)\le -\frac{\delta}{\varepsilon_1}\mu_{\varepsilon_1}(s).
\end{align}
Applying It\^o's formula to \eqref{8.9} and
using (P2), (Q0) and \eqref{hong}, we obtain
\begin{equation}\label{8.12}
\begin{aligned}
&\frac{\mathrm{d}}{\mathrm{d}r}\mathbb{E}\Psi^{\varepsilon_1}(r)
+\frac{\kappa C(n,\alpha)}{2}\mathbb{E}\|z^{\varepsilon_1}(r)\|_{\dot{H}^{\alpha}(\mathbb{R}^{n})}^2
+\frac{\delta(1-\kappa)}{2\varepsilon_1}
\mathbb{E}\|\zeta^{\varepsilon_1}(r)\|_{M_{\mu_{\varepsilon_1}}^0}^2+(2\lambda-C_{L}^{2})\mathbb{E}\|z^{\varepsilon_1}(r)\|_H^2\\
\leq&\alpha_{3}\mathbb{E}\|z^{\varepsilon_1}(r)\|_H^2+(1-\kappa)\mathbb{E}\Bigg[-\int_0^\infty\mu_{\varepsilon_1}(s)\left\langle
A_{\alpha}\eta^{0,\varepsilon_1}(r,s),
z^{\varepsilon_1}(r)\right\rangle_H\mathrm{d}s\\
&+\left\langle A_{\alpha}u^0(r),z^{\varepsilon_1}(r)\right\rangle_H\Bigg].
\end{aligned}
\end{equation}
Next, we estimate the final two terms in \eqref{8.12}. By assuming $K(\infty)=0$, \eqref{new10} and \eqref{kai2}, we obtain
\begin{align}\label{xin}
\int_{0}^{\infty}s\mu_{\varepsilon_{1}}(s)\mathrm{d}s=\int_{0}^{\infty}s\frac{1}{\varepsilon^{2}}\mu\left(\frac{s}{\varepsilon_{1}}\right)\mathrm{d}s=\int_{0}^{\infty}s\mu(s)\mathrm{d}s=1.
\end{align}
Therefore,
\begin{equation}\label{first5}
\begin{aligned}
&-\mathbb{E}\left(\int_0^\infty\mu_{\varepsilon_1}(s)\left\langle
A_{\alpha}\eta^{0,\varepsilon_1}(r,s),
z^{\varepsilon_1}(r)\right\rangle_H\mathrm{d}s+\left\langle A_{\alpha}u^0(r),z^{\varepsilon_1}(r)\right\rangle_H\right)\\
=&-\mathbb{E}\left(\int_0^\infty\mu_{\varepsilon_1}(s)\left\langle
A_{\alpha}\eta^{0,\varepsilon_1}(r,s),
z^{\varepsilon_1}(r)\right\rangle_H\mathrm{d}s\right)+\mathbb{E}\left(\int_0^\infty s\mu_{\varepsilon_1}(s)\left\langle A_{\alpha}u^0(r),z^{\varepsilon_1}(r)\right\rangle_H \mathrm{d}s\right)\\
=&-\mathbb{E}\int_{(r-\tau)\varepsilon_1^\gamma}^{\infty}
\mu_{\varepsilon_1}(s)\left\langle
A_{\alpha}\eta^{0,\varepsilon_1}(r,s),
z^{\varepsilon_1}(r)
\right\rangle_H\mathrm{d}s\\
&+\mathbb{E}\int_{(r-\tau)\varepsilon_1^\gamma}^{\infty}
s\mu_{\varepsilon_1}(s)\left\langle A_{\alpha}u^0(r),
z^{\varepsilon_1}(r)\right\rangle_H\mathrm{d}s\\
&-\mathbb{E}\int_{0}^{(r-\tau)\varepsilon_1^\gamma}
\mu_{\varepsilon_1}(s)\left\langle A_{\alpha}\bigl(\eta^{0,\varepsilon_1}(r,s)-su^0(r)\bigr),z^{\varepsilon_1}(r)\right\rangle_H\mathrm{d}s\\
=:&-I_1^{\varepsilon_1}(r)+I_2^{\varepsilon_1}(r)-I_3^{\varepsilon_1}(r),
\end{aligned}
\end{equation}
where $\gamma$ is a positive constant. Now we deal with each term on the right-hand side of the equation above.
By \eqref{lii2} and \eqref{kai3}, we have
\begin{align}\label{shui}
\int_{(r-\tau)\varepsilon_1^\gamma}^{\infty}
\mu_{\varepsilon_1}(s)\mathrm{d}s=\frac{1}{\varepsilon_1^2}\int_{(r-\tau)\varepsilon_1^\gamma}^{\infty}\mu\left(\frac{s}{\varepsilon_1}\right)\mathrm{d}s
=&\frac{1}{\varepsilon_1}\int_{(r-\tau)\varepsilon_1^{\gamma-1}}^{\infty}\mu(\rho)\mathrm{d}\rho
\leq\frac{\mu(0)}{\varepsilon_1}\int_{(r-\tau)\varepsilon_1^{\gamma-1}}^{\infty}e^{-\delta\rho}\mathrm{d}\rho\nonumber\\
=&\frac{\mu(0)}{\delta\varepsilon_1}
e^{-\delta(r-\tau)\varepsilon_1^{\gamma-1}}.
\end{align}
In addition, taking the inner product of the second equation of \eqref{8.7} with $\eta^{0,\varepsilon_1}$ and using
\eqref{yaot}, \eqref{lii2} and \eqref{kai3}, we obtain
\begin{align}\label{shui1}
&\frac{1}{2}\frac{\mathrm{d}}{\mathrm{d}r}
\|\eta^{0,\varepsilon_1}(r)\|_{M_{\mu_{\varepsilon_1}}^0}^2+\frac{\delta}{2\varepsilon_1}\|\eta^{0,\varepsilon_1}(r)\|_{M_{\mu_{\varepsilon_1}}^0}^2\nonumber\\
\leq&\left|
\left\langle u^0(r),\eta^{0,\varepsilon_1}(r)\right\rangle_{M_{\mu_{\varepsilon_1}}^0}\right|\nonumber\\
\leq&\|u^0(r)\|_V\left(\int_0^\infty \mu_{\varepsilon_1}(s)\mathrm{d}s\right)^{1/2}
\|\eta^{0,\varepsilon_1}(r)\|_{M_{\mu_{\varepsilon_1}}^0}\nonumber\\
\leq&\frac{C}{\sqrt{\varepsilon_1}}\|u^0(r)\|_V\|\eta^{0,\varepsilon_1}(r)\|_{M_{\mu_{\varepsilon_1}}^0}\nonumber\\
\leq&\frac{c}{2\varepsilon_1}\|\eta^{0,\varepsilon_1}(r)\|_{M_{\mu_{\varepsilon_1}}^0}^2+C\|u^0(r)\|_V^2.
\end{align}
Therefore,
\begin{equation}\label{first1}
\frac{\mathrm{d}}{\mathrm{d}r}
\mathbb{E}\|\eta^{0,\varepsilon_1}(r)\|_{M_{\mu_{\varepsilon_1}}^0}^2+\frac{c}{\varepsilon_1}\mathbb{E}\|\eta^{0,\varepsilon_1}(r)\|_{M_{\mu_{\varepsilon_1}}^0}^2
\leq C\mathbb{E}\|u^0(r)\|_V^2.
\end{equation}
Since $\mathbb E\|\xi_1\|_{\mathbb{H}^{\alpha}}^2\leq R$,  by Lemma \ref{buchong1} and Lemma \ref{buchong2}, there exists a constant
$C_{\tau,t,R}>0$, independent of $\varepsilon_1\in(0,1]$, such that
\begin{align}\label{first03}
&\sup_{0<\varepsilon_1\leq1}\sup_{\nu_{\varepsilon_1}\in B_{\varepsilon_1}(R)}
\Bigg[\sup_{r\in[\tau,t]}\left(\mathbb{E}\|A_{\alpha}^{1/2}u^{\varepsilon_1}(r)\|_H^2+\mathbb{E}\|A_{\alpha}^{1/2}u^0(r)\|_H^2\right)\nonumber\\
&+\mathbb{E}\int_\tau^t\left(\|A_\alpha u^{\varepsilon_1}(r)\|_H^2+\|A_\alpha u^0(r)\|_H^2\right)\mathrm{d}r\Bigg]
\leq C_{\tau,t,R}.
\end{align}
It follows from \eqref{wu1}, \eqref{first1} and fractional Poincar\'{e} inequality that
\begin{equation}\label{wu2}
\frac{\mathrm{d}}{\mathrm{d}r}
\mathbb{E}\|\eta^{0,\varepsilon_1}(r)\|_{M_{\mu_{\varepsilon_1}}^0}^2+\frac{c}{\varepsilon_1}\mathbb{E}\|\eta^{0,\varepsilon_1}(r)\|_{M_{\mu_{\varepsilon_1}}^0}^2
\leq C\mathbb{E}\|A_{\alpha}^{1/2}u^0(r)\|_H^2.
\end{equation}
Furthermore, by \eqref{first03}, we have
\[\frac{\mathrm{d}}{\mathrm{d}r}\mathbb E\|\eta^{0,\varepsilon_1}(r)\|_{M_{\mu_{\varepsilon_1}}^0}^2+\frac{c}{\varepsilon_1}
\mathbb E\|\eta^{0,\varepsilon_1}(r)\|_{M_{\mu_{\varepsilon_1}}^0}^2\leq C_{\tau,t,R}.\]
Multiplying $e^{\frac{c}{\varepsilon_1}(r-\tau)}$ and integrating over $[\tau,r]$, we deduce that
\[\begin{aligned}
\mathbb E\|\eta^{0,\varepsilon_1}(r)\|_{M_{\mu_{\varepsilon_1}}^0}^2\leq& e^{-\frac{c}{\varepsilon_1}(r-\tau)}\mathbb E\|\eta^{0,\varepsilon_1}(\tau)\|_{M_{\mu_{\varepsilon_1}}^0}^2+C_{\tau,t,R}\int_\tau^re^{-\frac{c}{\varepsilon_1}(r-s)}\mathrm{d}s\\
\leq&e^{-\frac{c}{\varepsilon_1}(r-\tau)}\mathbb E\|\xi_2\|_{M_{\mu_{\varepsilon_1}}^0}^2+C_{\tau,t,R}\varepsilon_1.
\end{aligned}
\]
Since $\mathbb E\|\xi_2\|_{M_{\mu_{\varepsilon_1}}^\alpha}^2\leq R$ and $M_{\mu}^{\alpha}\hookrightarrow M_{\mu}^{0}$, we conclude that
\begin{align}\label{wu2}
\mathbb E\|\eta^{0,\varepsilon_1}(r)\|_{M_{\mu_{\varepsilon_1}}^0}^2\leq Re^{-\frac{c}{\varepsilon_1}(r-\tau)}+C_{\tau,t,R}\varepsilon_1,\quad r\in[\tau,t].
\end{align}
We now estimate the three terms on the right-hand side of \eqref{first5}.
For the  $I_{1}^{\varepsilon_1}$, by Cauchy's inequality, \eqref{shui}, \eqref{first03} and \eqref{wu2}, we have
\begin{align}\label{first6}
&|I_{1}^{\varepsilon_1}(r)|
\leq\left(\int_{(r-\tau)\varepsilon_{1}^{\gamma}}^\infty
\mu_{\varepsilon_1}(s)\mathrm{d}s\right)^{1/2}\left(\mathbb E\|\eta^{0,\varepsilon_1}(r)\|_{M_{\mu_{\varepsilon_1}}^0}^2\right)^{1/2}\times
\left(\mathbb E\|A_{\alpha}^{1/2}z^{\varepsilon_1}(r)\|_H^2\right)^{1/2}\nonumber\\
\leq&\left(\frac{\mu(0)}{\delta\varepsilon_1}
e^{-\delta (r-\tau)\varepsilon_1^{\gamma-1}}\right)^{\frac{1}{2}}\left(R e^{-\frac{c}{\varepsilon_1}(r-\tau)}+C_{\tau,t,R}\varepsilon_1\right)^{\frac{1}{2}}\left(C_{\tau,t,R}\right)^{\frac{1}{2}}\nonumber\\
=&\left(\frac{\mu(0)}{\delta}\right)^{1/2}\varepsilon_1^{-1/2}e^{-\frac{\delta}{2}(r-\tau)\varepsilon_1^{\gamma-1}}
\times\left(R e^{-\frac{c}{\varepsilon_1}(r-\tau)}+ C_{\tau,t,R}\varepsilon_1\right)^{1/2}
\left( C_{\tau,t,R}\right)^{1/2}.
\end{align}
Moreover,
\begin{align*}
\left(R e^{-\frac{c}{\varepsilon_1}(r-\tau)}+ C_{\tau,t,R}\varepsilon_1\right)^{1/2}\leq R^{1/2}e^{-\frac{c}{2\varepsilon_1}(r-\tau)}+\left(C_{\tau,t,R}\right)^{1/2}
\varepsilon_1^{1/2}.
\end{align*}
Hence,
\begin{align}\label{first9}
|I_{1}^{\varepsilon_1}(r)|
\leq C_{\tau,t,R}\varepsilon_1^{-1/2}
e^{-\frac{\delta}{2}(r-\tau)\varepsilon_1^{\gamma-1}}
e^{-\frac{c}{2\varepsilon_1}(r-\tau)}
+C_{\tau,t,R}e^{-\frac{\delta}{2}(r-\tau)\varepsilon_1^{\gamma-1}}.
\end{align}
Integrating \eqref{first9} over $[\tau,t]$, we get
\begin{align}\label{first10}
\int_\tau^t
|I_{1}^{\varepsilon_1}(r)|\mathrm{d}r
\leq C_{\tau,t,R}\varepsilon_1^{-1/2}\int_\tau^te^{-\frac{\delta}{2}(r-\tau)\varepsilon_1^{\gamma-1}}e^{-\frac{c}{2\varepsilon_1}(r-\tau)}\mathrm{d}r
+C_{\tau,t,R}\int_\tau^te^{-\frac{\delta}{2}(r-\tau)\varepsilon_1^{\gamma-1}}\mathrm{d}r.
\end{align}
Since $e^{-\frac{\delta}{2}(r-\tau)\varepsilon_1^{\gamma-1}}\leq1,~ r\in[\tau,t],$ the first integral on the right-hand side of \eqref{first10} satisfies
\begin{align}\label{first11}
\varepsilon_1^{-1/2}\int_\tau^te^{-\frac{\delta}{2}(r-\tau)\varepsilon_1^{\gamma-1}}
e^{-\frac{c}{2\varepsilon_1}(r-\tau)}\mathrm{d}r\leq& \varepsilon_1^{-1/2}\int_\tau^te^{-\frac{c}{2\varepsilon_1}(r-\tau)}\mathrm{d}r
=\varepsilon_1^{-1/2}\int_0^{t-\tau}e^{-\frac{c}{2\varepsilon_1}h}\mathrm{d}h\nonumber\\
=&\frac{2}{c}\varepsilon_1^{1/2}\left(1-e^{-\frac{c}{2\varepsilon_1}(t-\tau)}\right)\leq\frac{2}{c}\varepsilon_1^{1/2}.
\end{align}
The second integral on the right-hand side of \eqref{first10} satisfies
\begin{align}\label{first122}
\int_\tau^t e^{-\frac{\delta}{2}(r-\tau)\varepsilon_1^{\gamma-1}}\mathrm{d}r
=\int_0^{t-\tau}e^{-\frac{\delta}{2}h\varepsilon_1^{\gamma-1}}\mathrm{d}h
=\frac{2}{\delta}\varepsilon_1^{1-\gamma}\left(1-e^{-\frac{\delta}{2}(t-\tau)\varepsilon_1^{\gamma-1}}\right)
\leq\frac{2}{\delta}\varepsilon_1^{1-\gamma}.
\end{align}
Combining \eqref{first10}-\eqref{first122}, we obtain
\begin{equation}\label{first12}
\int_\tau^t
|I_{1}^{\varepsilon_1}(r)|\mathrm{d}r\leq C_{\tau,t,R}\left(\varepsilon_1^{1/2}+\varepsilon_1^{1-\gamma}\right).
\end{equation}
For the $I_{2}^{\varepsilon_1}$, by Cauchy's inequality, we have
\begin{align}\label{first13}
\int_{(r-\tau)\varepsilon_{1}^{\gamma}}^\infty s\mu_{\varepsilon_1}(s)\mathrm{d}s\leq\left(\int_{(r-\tau)\varepsilon_{1}^{\gamma}}^\infty s^2\mu_{\varepsilon_1}(s)\mathrm{d}s\right)^{1/2}
\left(\int_{(r-\tau)\varepsilon_{1}^{\gamma}}^\infty\mu_{\varepsilon_1}(s)\mathrm{d}s\right)^{1/2}.
\end{align}
Moreover, by \eqref{kai3} and \eqref{lii2}, we have
\[\int_0^\infty s^2\mu_{\varepsilon_1}(s)\mathrm{d}s=\varepsilon_1\int_0^\infty q^2\mu(q)\mathrm{d}q\leq\frac{2\mu(0)}{\delta^{3}}.\]
 Combining this with
\eqref{shui}, we find
\begin{equation}\label{first14}
\int_{(r-\tau)\varepsilon_{1}^{\gamma}}^\infty s\mu_{\varepsilon_1}(s)\mathrm{d}s\leq Ce^{-\frac{\delta}{2}
(r-\tau)\varepsilon_1^{\gamma-1}}.
\end{equation}
Thus, by \eqref{first03}, \eqref{first13} and \eqref{first14}, we have
\begin{align}\label{first15}
\int_\tau^t
|I_{2}^{\varepsilon_1}(r)|\mathrm{d}r
\leq C_{\tau,t,R}\int_\tau^{t}e^{-\frac{\delta}{2}(r-\tau)\varepsilon_1^{\gamma-1}}\mathrm{d}r\leq
C_{\tau,t,R}\varepsilon_1^{1-\gamma}.
\end{align}
For the  $I_{3}^{\varepsilon_1}$,  since $\gamma\in(0,1)$ and $0<\varepsilon_1\leq1$, we have $(r-\tau)\varepsilon_1^\gamma\leq r-\tau.$
Hence, for $0<s\leq(r-\tau)\varepsilon_1^\gamma$, it follows from \eqref{8.8} that
\[\eta^{0,\varepsilon_1}(r,s)=\int_0^s u^0(r-q)\mathrm{d}q.\]
Consequently,
\begin{equation}\label{8.28}
\eta^{0,\varepsilon_1}(r,s)-su^0(r)=\int_0^s\bigl(u^0(r-q)-u^0(r)\bigr)\mathrm{d}q.
\end{equation}
Hence,
\begin{align}\label{8.29}
|I_3^{\varepsilon_1}(r)|\leq\mathbb{E}\Bigg[\|A_\alpha z^{\varepsilon_1}(r)\|_H\int_0^{(r-\tau)\varepsilon_1^\gamma}\mu_{\varepsilon_1}(s)\int_0^s
\|u^0(r-q)-u^0(r)\|_H\mathrm{d}q\mathrm{d}s
\Bigg].
\end{align}
By \eqref{first03}, we have
\begin{align}\label{8.30}
&\sup_{0<\varepsilon_1\leq1}\sup_{\nu_{\varepsilon_1}\in B_{\varepsilon_1}(R)}
\mathbb{E}\int_\tau^t\|A_\alpha z^{\varepsilon_1}(r)\|_H^2\mathrm{d}r\nonumber\\
\leq&2\sup_{0<\varepsilon_1\leq1}\sup_{\nu_{\varepsilon_1}\in B_{\varepsilon_1}(R)}\mathbb{E}\int_\tau^t
\left(\|A_\alpha u^{\varepsilon_1}(r)\|_H^2+\|A_\alpha u^0(r)\|_H^2\right)\mathrm{d}r\nonumber\\
\leq& C_{\tau,t,R}.
\end{align}
Set $\displaystyle J_{\varepsilon_1}(r):=\int_0^{(r-\tau)\varepsilon_1^\gamma}\mu_{\varepsilon_1}(s)\int_0^s\|u^0(r-q)-u^0(r)\|_H\mathrm{d}q\mathrm{d}s.$
By the Cauchy-Schwarz inequality, we have
\begin{align*}
\int_0^s\|u^0(r-q)-u^0(r)\|_H\mathrm{d}q\leq&
\left(\int_0^s1\,dq\right)^{1/2}\left(\int_0^s\|u^0(r-q)-u^0(r)\|_H^2\mathrm{d}q\right)^{1/2}\nonumber\\
=&s^{1/2}\left(\int_0^s\|u^0(r-q)-u^0(r)\|_H^2\mathrm{d}q\right)^{1/2}.
\end{align*}
Applying the Cauchy-Schwarz inequality again, we have
\begin{align}\label{wu3}
J_{\varepsilon_1}^2(r)
&\leq\left[\int_0^{(r-\tau)\varepsilon_1^\gamma}s^{1/2}\mu_{\varepsilon_1}(s)
\left(\int_0^s\|u^0(r-q)-u^0(r)\|_H^2\mathrm{d}q\right)^{1/2}\mathrm{d}s\right]^2\nonumber\\
&\leq\left(\int_0^{(r-\tau)\varepsilon_1^\gamma}s\mu_{\varepsilon_1}(s)\mathrm{d}s\right)
\times\left(\int_0^{(r-\tau)\varepsilon_1^\gamma}\mu_{\varepsilon_1}(s)\int_0^s\|u^0(r-q)-u^0(r)\|_H^2\mathrm{d}q\mathrm{d}s\right).
\end{align}
Furthermore, for the first term on the right-hand side of \eqref{wu3}, by \eqref{xin}, we know
$$\int_0^{(r-\tau)\varepsilon_1^\gamma}s\mu_{\varepsilon_1}(s)\mathrm{d}s\leq\int_0^\infty s\mu_{\varepsilon_1}(s)\mathrm{d}s
\leq 1.$$
Consequently,
\begin{align}\label{8.31}
J_{\varepsilon_1}^2(r)
\leq\int_0^{(r-\tau)\varepsilon_1^\gamma}\mu_{\varepsilon_1}(s)\int_0^s\|u^0(r-q)-u^0(r)\|_H^2\mathrm{d}q\mathrm{d}s.
\end{align}
Therefore, by Fubini's theorem, we have
\begin{align}\label{8.32}
\mathbb{E}\int_\tau^t J_{\varepsilon_1}^2(r)\mathrm{d}r
\leq\int_0^{(t-\tau)\varepsilon_1^\gamma}\mu_{\varepsilon_1}(s)\int_0^s\int_{\tau+s\varepsilon_1^{-\gamma}}^t\mathbb{E}
\|u^0(r-q)-u^0(r)\|_H^2\mathrm{d}r\mathrm{d}q\mathrm{d}s.
\end{align}
Since $0<\varepsilon_1\leq1$ and $0\leq q\leq s$, we have $s\varepsilon_1^{-\gamma}\geq s\geq q.$
Hence, $\tau+s\varepsilon_1^{-\gamma}\geq\tau+q.$
Therefore,
\begin{align}\label{8.33}
\mathbb{E}\int_\tau^t J_{\varepsilon_1}^2(r)\mathrm{d}r
\leq\int_0^{(t-\tau)\varepsilon_1^\gamma}\mu_{\varepsilon_1}(s)\int_0^s\int_{\tau+q}^t
\mathbb{E}\|u^0(r-q)-u^0(r)\|_H^2\mathrm{d}r\mathrm{d}q\mathrm{d}s.
\end{align}
Moreover, since $0\leq q\leq s\leq(t-\tau)\varepsilon_1^\gamma\leq t-\tau,$
Lemma \ref{buchong3} can be applied with $h=q$. Thus, for every $q\in[0,t-\tau]$,
\begin{equation}\label{18.34}
\sup_{\substack{\xi_1\in L^2(\Omega;\mathbb{H}^{\alpha})\\
\mathbb{E}\|\xi_1\|_{\mathbb{H}^{\alpha}}^2\leq R}}
\mathbb{E}\int_{\tau+q}^t\|u^0(r-q,\tau,\xi_1)-u^0(r,\tau,\xi_1)\|_H^2\mathrm{d}r
\leq C_{\tau,t,R}q.
\end{equation}
Therefore, it follows from \eqref{lii2}, \eqref{kai3}, \eqref{xin}, \eqref{8.32} and \eqref{18.34} that
\begin{align}\label{8.34}
&\mathbb{E}\int_\tau^t J_{\varepsilon_1}^2(r)\mathrm{d}r\leq C_{\tau,t,R}\int_0^\infty\mu_{\varepsilon_1}(s)\int_0^s q\mathrm{d}q\mathrm{d}s
=\frac{C_{\tau,t,R}}{2}\int_0^\infty s^2\mu_{\varepsilon_1}(s)\mathrm{d}s\nonumber\\
=&\frac{C_{\tau,t,R}}{2}\int_0^\infty s^2\frac{1}{\varepsilon_1^2}\mu\left(\frac{s}{\varepsilon_1}\right)\mathrm{d}s
=\frac{C_{\tau,t,R}}{2}\varepsilon_1\int_0^\infty \rho^2\mu(\rho)\mathrm{d}\rho\leq
-\frac{C_{\tau,t,R}}{2}\varepsilon_{1}\frac{1}{\delta}
\int_0^\infty \rho^2\mu'(\rho)\mathrm{d}\rho\nonumber\\
=&-\frac{C_{\tau,t,R}}{2}\varepsilon_{1}\frac{1}{\delta}
\left(\left[\rho^2\mu(\rho)\right]_{0}^{\infty}-2\int_0^\infty \rho\mu(\rho)\mathrm{d}\rho\right)\nonumber\\
=&\frac{C_{\tau,t,R}}{2}\varepsilon_{1}\frac{2}{\delta}\nonumber\\
=:& C_{\tau,t,R}\varepsilon_1.
\end{align}
Combining \eqref{8.29}, \eqref{8.30}, \eqref{8.34} and using the Cauchy--Schwarz inequality, we obtain
\begin{align}\label{8.35}
\int_\tau^t |I_3^{\varepsilon_1}(r)|\mathrm{d}r\leq\left(\mathbb{E}\int_\tau^t\|A_\alpha z^{\varepsilon_1}(r)\|_H^2\mathrm{d}r\right)^{1/2}
\left(\mathbb{E}\int_\tau^tJ_{\varepsilon_1}^2(r)\mathrm{d}r\right)^{1/2}
\leq C_{\tau,t,R}\varepsilon_1^{1/2}.
\end{align}
Combining the estimates for
$I_1^{\varepsilon_1}$, $I_2^{\varepsilon_1}$ and $I_3^{\varepsilon_1}$, we obtain
\begin{align}\label{first24}
&\sup_{\nu_{\varepsilon_1}\in B_{\varepsilon_1}(R)}
\int_\tau^t\Big(|I_1^{\varepsilon_1}(r)|+|I_2^{\varepsilon_1}(r)|+|I_3^{\varepsilon_1}(r)|\Big)\mathrm{d}r\nonumber\\
\leq& C_{\tau,t,R}\left(2\varepsilon_1^{1/2}+2\varepsilon_1^{1-\gamma}\right)\rightarrow0,~~ \text{as}~~ \varepsilon_1\to0.
\end{align}
By \eqref{8.12}, for every $r\in[\tau,t]$, we obtain
\begin{align}\label{first25}
\mathbb E\Psi_{\varepsilon_1}(r)\leq C\int_\tau^r\mathbb E\Psi_{\varepsilon_1}(s)\mathrm{d}s
+C\int_\tau^r\Big(|I_1^{\varepsilon_1}(s)|+|I_2^{\varepsilon_1}(s)|+|I_3^{\varepsilon_1}(s)|\Big)\mathrm{d}s.
\end{align}
It follows from \eqref{first24} that
\begin{align*}
\mathbb E\Psi_{\varepsilon_1}(r)
\leq C\int_\tau^r\mathbb E\Psi_{\varepsilon_1}(s)\mathrm{d}s+
C_{\tau,t,R}\left(2\varepsilon_1^{1/2}+2\varepsilon_1^{1-\gamma}\right).
\end{align*}
Hence, by Gronwall's inequality, we have
\begin{align*}
\sup_{\nu_{\varepsilon_1}\in B_{\varepsilon_1}(R)}\sup_{r\in[\tau,t]}
\mathbb E\Psi_{\varepsilon_1}(r)
\leq C_{\tau,t,R}\left(2\varepsilon_1^{1/2}+2\varepsilon_1^{1-\gamma}\right).
\end{align*}
Consequently,
\begin{equation}\label{first26}
\lim_{\varepsilon_1\to0}\sup_{\nu_{\varepsilon_1}\in B_{\varepsilon_1}(R)}\mathbb E
\left(\|z^{\varepsilon_1}(t)\|_H^2+\|\zeta^{\varepsilon_1}(t)\|_{M_{\mu_{\varepsilon_1}}^0}^2\right)=0.
\end{equation}
Since $\eta^{\varepsilon_1}(t)=\zeta^{\varepsilon_1}(t)+\eta^{0,\varepsilon_1}(t),$ we have
\begin{align}\label{first27}
&\mathbb E\left\|U^{\varepsilon_1}(t,\tau,\xi)-\mathcal{I}u^0(t,\tau,\xi_1)\right\|_{\mathcal H_{\mu_{\varepsilon_1}}^0}^2
=\mathbb E\|z^{\varepsilon_1}(t)\|_H^2+\mathbb E\|\eta^{\varepsilon_1}(t)\|_{M_{\mu_{\varepsilon_1}}^0}^2\nonumber\\
\leq&\mathbb E\|z^{\varepsilon_1}(t)\|_H^2+2\mathbb E\|\zeta^{\varepsilon_1}(t)\|_{M_{\mu_{\varepsilon_1}}^0}^2+2\mathbb E\|\eta^{0,\varepsilon_1}(t)\|_{M_{\mu_{\varepsilon_1}}^0}^2.
\end{align}
By \eqref{wu2}, taking $r=t$, we have
\begin{align}
\sup_{\nu_{\varepsilon_1}\in B_{\varepsilon_1}(R)}
\mathbb E\|\eta^{0,\varepsilon_1}(t)\|_{M_{\mu_{\varepsilon_1}}^0}^2
\leq Re^{-\frac{c}{\varepsilon_1}(t-\tau)}+C_{\tau,t,R}\varepsilon_1.
\end{align}
Since $t>\tau$ is fixed, it follows that
\begin{equation}\label{first30}
\lim_{\varepsilon_1\to0}
\sup_{\nu_{\varepsilon_1}\in B_{\varepsilon_1}(R)}
\mathbb E\|\eta^{0,\varepsilon_1}(t)\|_{M_{\mu_{\varepsilon_1}}^0}^2=0.
\end{equation}
Combining \eqref{first26}, \eqref{first27} and \eqref{first30}, we obtain
\begin{equation}\label{first31}
\lim_{\varepsilon_1\to0}
\sup_{\nu_{\varepsilon_1}\in B_{\varepsilon_1}(R)}
\mathbb E\left\|U^{\varepsilon_1}(t,\tau,\xi)-\mathcal{I}u^0(t,\tau,\xi_1)\right\|_{\mathcal H_{\mu_{\varepsilon_1}}^0}^2=0.
\end{equation}
Moreover, since  $\mathcal L\left(U^{\varepsilon_1}(t,\tau,\xi)\right)=S_{\mu_{\varepsilon_1}}(t-\tau,\tau)\nu_{\varepsilon_1},$
and
$\mathcal L\left(\mathcal{I}u^0(t,\tau,\xi_1)\right)=\left[S_0(t-\tau,\tau)\left(\nu_{\varepsilon_1}\circ \mathcal{M}^{-1}\right)\right]\circ \mathcal{I}^{-1},$
for every $\varphi\in L_b(\mathcal H_{\mu_{\varepsilon_1}}^0)$ with $\|\varphi\|_L\le1$, we have
\begin{align}\label{first40}
&d_{\mathcal P_2(\mathcal H_{\mu_{\varepsilon_1}}^0)}
\left(S_{\mu_{\varepsilon_1}}(t-\tau,\tau)\nu_{\varepsilon_1},\bigl[
S_0(t-\tau,\tau)(\nu_{\varepsilon_1}\circ \mathcal{M}^{-1})\bigr]\circ \mathcal{I}^{-1}\right)\nonumber\\
=&\sup_{\substack{\varphi\in L_b(\mathcal H_{\mu_{\varepsilon_1}}^0)
\|\varphi\|_L\leq1}}
\left|\int \varphi\mathrm{d}\mathcal L\bigl(U^{\varepsilon_1}(t,\tau,\xi)\bigr)-\int \varphi\mathrm{d}\mathcal L\bigl(\mathcal{I}u^0(t,\tau,\xi_1)\bigr)\right|\nonumber\\
=&\sup_{\substack{\varphi\in L_b(\mathcal H_{\mu_{\varepsilon_1}}^0)\\\|\varphi\|_L\leq1}}
\left|\mathbb E\varphi\bigl(U^{\varepsilon_1}(t,\tau,\xi)\bigr)-\mathbb E\varphi\bigl(\mathcal{I}u^0(t,\tau,\xi_1)\bigr)\right|\nonumber\\
\leq&\mathbb E\left(\|\bigl(U^{\varepsilon_1}(t,\tau,\xi)\bigr)-\bigl(\mathcal{I}u^0(t,\tau,\xi_1)\bigr)\|_{\mathcal H_{\mu_{\varepsilon_1}}^0}\right)\nonumber\\
\leq&\mathbb E\left(\|\bigl(U^{\varepsilon_1}(t,\tau,\xi)\bigr)-\bigl(\mathcal{I}u^0(t,\tau,\xi_1)\bigr)\|_{\mathcal H_{\mu_{\varepsilon_1}}^0}^{2}\right)^{\frac{1}{2}}.
\end{align}
Taking the supremum over $\nu_{\varepsilon_1}\in B_{\varepsilon_1}(R)$ and letting $\varepsilon_1\to0$, by
\eqref{first31} we conclude that
\[\lim_{\varepsilon_1\to0}\sup_{\nu_{\varepsilon_1}\in B_{\varepsilon_1}(R)}
d_{\mathcal P_2(\mathcal H_{\mu_{\varepsilon_1}}^0)}
\left(S_{\mu_{\varepsilon_1}}(t-\tau,\tau)\nu_{\varepsilon_1},\left[S_0(t-\tau,\tau)
\left(\nu_{\varepsilon_1}\circ \mathcal{M}^{-1}\right)\right]\circ \mathcal{I}^{-1}\right)=0.\]
The proof is complete.
\end{proof}
\begin{lem}\label{lv77}
Suppose that $(P0)$-$(P3)$, $(Q0)$-$(Q2)$, \eqref{hong}, \eqref{19} and \eqref{kai2} hold. Then, for every $\tau\in\mathbb{R}$, there exists a
constant $L_*(\tau)>0$, independent of
$\varepsilon_1\in(0,1]$, such that, for every $\nu_{\varepsilon_1}\in\mathcal{A}_{\mu_{\varepsilon_1}}(\tau)$,
one has
\begin{equation}\label{08.45}
\nu_{\varepsilon_1}\in
\mathcal{P}_2(\mathcal{H}_{\mu_{\varepsilon_1}}^\alpha)
~\text{and}~\int_{\mathcal{H}_{\mu_{\varepsilon_1}}^\alpha}\left(\|A_{\alpha}^{1/2}u\|_H^2+\|\eta\|_{M_{\mu_{\varepsilon_1}}^\alpha}^2\right)
\mathrm{d}\nu_{\varepsilon_1}(u,\eta)\leq L_*(\tau).
\end{equation}
Consequently,
\[\mathcal{A}_{\mu_{\varepsilon_1}}(\tau)\subset B_{\varepsilon_1}(L_*(\tau)),~ 0<\varepsilon_1\leq1,\]
where $B_{\varepsilon_1}(\cdot)$ is defined in Lemma \ref{fei1}.
\end{lem}
\begin{proof}
Fix $\tau\in\mathbb{R}$, $0<\varepsilon_1\leq1$ and $\nu_{\varepsilon_1}\in\mathcal{A}_{\mu_{\varepsilon_1}}(\tau)$.
Let $t_n\to+\infty$. By the invariance of the pullback measure attractor, for every $n\in\mathbb{N}$, there exists
$\nu_{\varepsilon_1,n}\in\mathcal{A}_{\mu_{\varepsilon_1}}(\tau-t_n)$
such that
\begin{equation}\label{08.46}
\nu_{\varepsilon_1}
=S_{\mu_{\varepsilon_1}}(t_n,\tau-t_n)\nu_{\varepsilon_1,n}.
\end{equation}
Let $\xi_n=(\xi_{n,1},\xi_{n,2})$ be an $\mathcal{H}_{\mu_{\varepsilon_1}}^0$-valued random variable
such that
$\mathcal{L}(\xi_n)=\nu_{\varepsilon_1,n},$
and set $U_n^{\varepsilon_1}:=U^{\varepsilon_1}(\tau,\tau-t_n,\xi_n).$
Then, by \eqref{08.46}, we have
\begin{equation}\label{08.47}
\mathcal{L}(U_n^{\varepsilon_1})=\nu_{\varepsilon_1}.
\end{equation}
Let $\widetilde U_n^{\varepsilon_1}=\widetilde U^{\varepsilon_1}(\tau,\tau-t_n,0)$ be the solution of the controlled system \eqref{ecu}, with
$\mu$ replaced by $\mu_{\varepsilon_1}$ and zero initial value. Set
$\widetilde\nu_{\varepsilon_1,n}:=\mathcal L(\widetilde U_n^{\varepsilon_1}).$
Since $\nu_{\varepsilon_1,n}\in\mathcal{A}_{\mu_{\varepsilon_1}}(\tau-t_n)\subset K_{\varepsilon_1}(\tau-t_n),$
where $K_{\varepsilon_1}$ is the pullback absorbing family given by Lemma \ref{lem7}.
Furthermore, by Lemma \ref{yao}, we have
\begin{align}\label{08.50}
d_{\mathcal{P}_2(\mathcal{H}_{\mu_{\varepsilon_1}}^0)}^2\left(\widetilde\nu_{\varepsilon_1,n},\nu_{\varepsilon_1}\right)
\leq\mathbb{E}\left\|\widetilde U_n^{\varepsilon_1}-U_n^{\varepsilon_1}\right\|_{\mathcal{H}_{\mu_{\varepsilon_1}}^0}^2\leq Ce^{-ct_{n}}\mathbb{E}\|\xi_{n}\|_{\mathcal H_{\mu_{\varepsilon_1}}^0}^{2}\longrightarrow0,
\end{align}
this implies
\begin{align}\label{xiaoxuan}
\widetilde\nu_{\varepsilon_1,n}\rightharpoonup\nu_{\varepsilon_1}\quad\text{in}~\mathcal P_2(\mathcal H_{\mu_{\varepsilon_1}}^0).
\end{align}

Next, as in \cite{r10} Theorem 2.5, we define $P_N$ as the projection onto the space spanned by the first
$N$ eigenfunctions of $A_\alpha$.  For $R,N\geq1$, define
\[\psi_{R,N}(u,\eta):=R\wedge\left(\|P_NA_{\alpha}^{1/2}u\|_H^2+\|P_N\eta\|_{M_{\mu_{\varepsilon_1}}^\alpha}^2\right).\]
For each fixed $R$ and $N$, $\psi_{R,N}$ is bounded and continuous
on $\mathcal H_{\mu_{\varepsilon_1}}^0$. Hence, by \eqref{xiaoxuan}, we have
\begin{align}\label{xiaoxuan1}
\int_{\mathcal H_{\mu_{\varepsilon_1}}^0}
\psi_{R,N}(u,\eta)\mathrm{d}\nu_{\varepsilon_1}(u,\eta)
=\lim_{n\to\infty}\int_{\mathcal H_{\mu_{\varepsilon_1}}^0}\psi_{R,N}(u,\eta)\mathrm{d}\widetilde\nu_{\varepsilon_1,n}(u,\eta)
\leq C_\tau.
\end{align}
Letting $R\to\infty$, by the monotone convergence theorem, we have
$$\int_{\mathcal H_{\mu_{\varepsilon_1}}^0}\left(\|P_NA_{\alpha}^{1/2}u\|_H^2+\|P_N\eta\|_{M_{\mu_{\varepsilon_1}}^\alpha}^2\right)\mathrm{d}\nu_{\varepsilon_1}(u,\eta)\leq C_\tau.$$
Then letting $N\to\infty$ and applying the monotone convergence theorem again, we obtain
$$\nu_{\varepsilon_1}\bigl(\mathcal H_{\mu_{\varepsilon_1}}^\alpha\bigr)=1$$
and
$$\int_{\mathcal H_{\mu_{\varepsilon_1}}^\alpha}\left(\|A_{\alpha}^{1/2}u\|_H^2+\|\eta\|_{M_{\mu_{\varepsilon_1}}^\alpha}^2\right)
\mathrm{d}\nu_{\varepsilon_1}(u,\eta)\leq C_\tau.$$
Therefore,
$$\nu_{\varepsilon_1}\in\mathcal P_2\bigl(\mathcal H_{\mu_{\varepsilon_1}}^\alpha\bigr).$$
Taking $L_*(\tau):=C_\tau$, we obtain
\begin{align}\label{8.50}
\int_{\mathcal H_{\mu_{\varepsilon_1}}^\alpha}
\left(\|A_{\alpha}^{1/2}u\|_H^2+\|\eta\|_{M_{\mu_{\varepsilon_1}}^\alpha}^2\right)d\nu_{\varepsilon_1}(u,\eta)\leq L_*(\tau).
\end{align}
Since $\nu_{\varepsilon_1}\in
\mathcal A_{\mu_{\varepsilon_1}}(\tau)$ was arbitrary, it follows
from the definition of $B_{\varepsilon_1}(L_*(\tau))$ that
\[\mathcal A_{\mu_{\varepsilon_1}}(\tau)\subset B_{\varepsilon_1}(L_*(\tau)),~0<\varepsilon_1\leq1.\]
This completes the proof.
\end{proof}
\begin{rem}
Lemma \ref{lv77} shows that the pullback measure attractor $\mathcal A_{\mu_{\varepsilon_1}}(\tau)$ possesses higher order
regularity in $\mathcal H_{\mu_{\varepsilon_1}}^\alpha$ uniformly with
respect to $\varepsilon_1\in(0,1]$.
\end{rem}
\begin{thm}\label{thm4}
Suppose $(P0)$-$(P3)$, \eqref{hong}, \eqref{19}, $(Q0)$-$(Q2)$ and \eqref{kai2} hold. Then for $\tau\in \mathbb{R}$,
\begin{align}\label{kai8}
\lim_{\varepsilon_{1}\to0}d_{\mathcal{P}_2(\mathcal H_{\mu_{\varepsilon_{1}}}^0)}\left(\mathcal A_{\mu_{\varepsilon_{1}}}(\tau),\mathcal A_0(\tau)\circ \mathcal{I}^{-1}\right)=0.
\end{align}
\end{thm}
\begin{proof}
We argue by contradiction. Suppose that \eqref{kai8} is false. Then there exist $\tau\in\mathbb R$, $\eta_0>0$, a sequence $\varepsilon_{1,n}\to0$, and
$\nu_n\in \mathcal{A}_{\mu_{\varepsilon_{1,n}}}(\tau)$
such that
\begin{align}\label{kai9}
d_{\mathcal{P}_2(\mathcal{H}_{\mu_{\varepsilon_{1,n}}}^0)}
\left(\nu_n,\mathcal{A}_0(\tau)\circ \mathcal{I}^{-1}\right)\geq \eta_0,
~~ n\in\mathbb N.
\end{align}
For any $T>0$, by the invariance of the pullback measure attractor
$\mathcal{A}_{\mu_{\varepsilon_{1,n}}}(\tau)$, for every $n\in\mathbb N$, there exists
$\widetilde\nu_n\in \mathcal{A}_{\mu_{\varepsilon_{1,n}}}(\tau-T)$
such that
\begin{align}\label{kai10}
\nu_n=S_{\mu_{\varepsilon_{1,n}}}(T,\tau-T)\widetilde\nu_n.
\end{align}
By Lemma \ref{lv77}, there exists a positive constant $L_*(\tau-T)$, independent of
$n$, such that
$\widetilde\nu_n\in B_{\varepsilon_{1,n}}(L_*(\tau-T)).$
Hence, applying Lemma \ref{fei1} with the initial time $\tau-T$, the terminal time
$\tau$ and $R=L_*(\tau-T)$, we obtain
\begin{align}\label{kai11}
&\lim_{n\to\infty}
d_{\mathcal{P}_2(\mathcal{H}_{\mu_{\varepsilon_{1,n}}}^0)}
\left(S_{\mu_{\varepsilon_{1,n}}}(T,\tau-T)\widetilde\nu_n,\left[
S_0(T,\tau-T)\left(\widetilde\nu_n\circ \mathcal{M}^{-1}\right)\right]\circ \mathcal{I}^{-1}\right)=0.
\end{align}
Combining \eqref{kai10} and \eqref{kai11}, we have
\begin{align}\label{kai12}
\lim_{n\to\infty}d_{\mathcal{P}_2(\mathcal{H}_{\mu_{\varepsilon_{1,n}}}^0)}
\left(\nu_n,\left[S_0(T,\tau-T)\left(\widetilde\nu_n\circ \mathcal{M}^{-1}\right)\right]\circ \mathcal{I}^{-1}\right)=0.
\end{align}
On the other hand, since $\widetilde\nu_n\in \mathcal{A}_{\mu_{\varepsilon_{1,n}}}(\tau-T),$
we have $\widetilde\nu_n\in K_{\varepsilon_{1,n}}(\tau-T).$
Therefore, by Lemma \ref{fei}, we derive
\begin{align*}
\widetilde\nu_n\circ \mathcal{M}^{-1}\in K_{0,\varepsilon_{1,n}}(\tau-T)\subset K_{0}(\tau-T),~~ n\in\mathbb N.
\end{align*}
Consequently,
\begin{align}\label{kai13}
S_0(T,\tau-T)\left(\widetilde\nu_n\circ \mathcal{M}^{-1}\right)\in
S_0(T,\tau-T)K_{0}(\tau-T).
\end{align}
By Lemma \ref{fei}, we know $K_{0}=\{K_{0,\varepsilon_{1}}(s):s\in\mathbb R\}\in \mathcal{D}_0$. Since
$\mathcal{A}_0(\tau)$ is the $\mathcal{D}_0$-pullback measure attractor of the system \eqref{kai}, we have
\begin{align}\label{kai14}
\lim_{T\to\infty}
d_{\mathcal{P}_2(H)}
\left(S_0(T,\tau-T)K_0(\tau-T),\mathcal{A}_0(\tau)\right)=0.
\end{align}
Since $\mathcal{I}:H\to \mathcal{H}_{\mu_{\varepsilon_{1}}}^0$ defined by $\mathcal{I}u=(u,0)$ is an
isometric embedding, it follows from \eqref{kai14} that
\begin{align}\label{kai15}
\lim_{T\to\infty}
\sup_{n\in\mathbb N}
d_{\mathcal{P}_2(\mathcal{H}_{\mu_{\varepsilon_{1,n}}}^0)}
\left(\left[S_0(T,\tau-T)\left(\widetilde\nu_n\circ \mathcal{M}^{-1}\right)
\right]\circ \mathcal{I}^{-1},
\mathcal{A}_0(\tau)\circ \mathcal{I}^{-1}
\right)=0.
\end{align}
Now, for every $T>1$ and $n\in\mathbb N$, by the triangle inequality, we have
\begin{align}\label{kai155}
&d_{\mathcal{P}_2(H_{\mu_{\varepsilon_{1,n}}}^0)}
\left(\nu_n,\mathcal{A}_0(\tau)\circ \mathcal{I}^{-1}
\right)\nonumber\\
\leq& d_{\mathcal{P}_2(\mathcal{H}_{\mu_{\varepsilon_{1,n}}}^0)}
\left(\nu_n,
\left[S_0(T,\tau-T)\left(\widetilde\nu_n\circ \mathcal{M}^{-1}\right)
\right]\circ \mathcal{I}^{-1}\right)\nonumber\\
&+d_{\mathcal{P}_2(\mathcal{H}_{\mu_{\varepsilon_{1,n}}}^0)}
\left(\left[S_0(T,\tau-T)\left(\widetilde\nu_n\circ \mathcal{M}^{-1}\right)
\right]\circ \mathcal{I}^{-1},\mathcal{A}_0(\tau)\circ \mathcal{I}^{-1}\right).
\end{align}
Let $\delta>0$ be arbitrary. By \eqref{kai15}, we may choose $T>1$ sufficiently
large such that
\begin{align}\label{kai16}
\sup_{n\in\mathbb N}
d_{\mathcal{P}_2(\mathcal{H}_{\mu_{\varepsilon_{1,n}}}^0)}
\left(\left[S_0(T,\tau-T)\left(\widetilde\nu_n\circ \mathcal{M}^{-1}\right)\right]\circ \mathcal{I}^{-1},\mathcal{A}_0(\tau)\circ \mathcal{I}^{-1}\right)
<\frac{\delta}{2}.
\end{align}
For this fixed $T$, by \eqref{kai12}, there exists $N\in\mathbb N$ such that for all $n\ge \mathbb{N}$,
\begin{align}\label{kai17}
d_{\mathcal{P}_2(\mathcal{H}_{\mu_{\varepsilon_{1,n}}}^0)}
\left(\nu_n,\left[S_0(T,\tau-T)
\left(\widetilde\nu_n\circ \mathcal{M}^{-1}\right)
\right]\circ \mathcal{I}^{-1}\right)
<\frac{\delta}{2}.
\end{align}
Combining \eqref{kai155}-\eqref{kai17}, we obtain
\[d_{\mathcal{P}_2(\mathcal{H}_{\mu_{\varepsilon_{1,n}}}^0)}
\left(\nu_n,\mathcal{A}_0(\tau)\circ \mathcal{I}^{-1}\right)<\delta,~~ n\ge \mathbb{N}.\]
Taking $\delta=\eta_0/2$, we get a contradiction with \eqref{kai9}. Therefore,
\[\lim_{\varepsilon_1\to0}d_{P_2(\mathcal{H}_{\mu_{\varepsilon_1}}^0)}
\left(\mathcal{A}_{\mu_{\varepsilon_1}}(\tau),\mathcal{A}_0(\tau)\circ \mathcal{I}^{-1}\right)=0.\]
The proof is complete.
\end{proof}
\section{Appendix}
\setcounter{equation}{0}
\begin{lem}\label{buchong1}
Assume that $(P0)$--$(P3)$, $(Q0)$--$(Q2)$, and \eqref{19} hold.
For each $\xi_1\in L_{\mathcal{F}_{\tau}}^2(\Omega;\mathbb{H}^{\alpha})$, let
$u^0(\cdot,\tau,\xi_1)$ be the solution of \eqref{kai}.
Then, for every $\tau<t$ and $R>0$, there exists a constant
$C_{\tau,t,R}>0$ such that
\begin{equation}\label{bu1}
\sup_{\substack{\xi_1\in L_{\mathcal{F}_{\tau}}^2(\Omega;\mathbb{H}^{\alpha})
\mathbb{E}\|\xi_1\|_ {\mathbb{H}^{\alpha}}^2\leq R}}
\left[\sup_{\theta\in[\tau,t]}\mathbb{E}\|u^0(\theta,\tau,\xi_1)\|_{\mathbb{H}^{\alpha}}^2+\mathbb{E}\int_\tau^t\|A_\alpha u^0(\theta,\tau,\xi_1)\|_H^2\mathrm{d}\theta\right]
\leq C_{\tau,t,R}.
\end{equation}
\end{lem}
\begin{proof}
Applying It\^{o}'s formula to \eqref{kai} gives
\begin{align}\label{bu2}
&\mathrm{d}\|A_{\alpha}^{1/2}u^0(\theta)\|_H^2+2\|A_{\alpha}u^0(\theta)\|_H^2\mathrm{d}\theta+2\lambda\|A_{\alpha}^{1/2}u^0(\theta)\|_H^2\mathrm{d}\theta\nonumber\\[0.8ex]
&+2\bigl(f(\cdot,u^0(\theta)),A_{\alpha}u^0(\theta)\bigr)_{H}\mathrm{d}\theta\nonumber\\[0.8ex]
=&2\bigl<g(\theta),A_{\alpha}u^0(\theta)\bigr>_H\mathrm{d}\theta+\varepsilon^2\|A_{\alpha}^{1/2}\sigma(u^0(\theta))\|_{\mathcal L_2(U,H)}^2\mathrm{d}\theta\nonumber\\[0.8ex]
&+2\varepsilon\bigl<A_{\alpha}^{1/2}u^0(\theta),A_{\alpha}^{1/2}\sigma(u^0(\theta))\mathrm{d}W(\theta)\bigr>_H .
\end{align}
We next estimate the terms in \eqref{bu2} one by one. As in the proof of Lemma \ref{Lec2}, we have
\begin{align*}
&-\langle{f\left( {x,u^{0}\left( t \right)} \right), A_{\alpha}  u^{0}\left( t \right)}\rangle_{H}\leq
\left(\alpha_{3}+\epsilon\right)\|A_{\alpha}^{1/2}u^{0}(t)\|_{H}^{2}+\frac{\kappa}{4}\|A_{\alpha}u^{0}(t)\|_{H}^{2}
+(\frac{1}{\epsilon}+\frac{\kappa}{\lambda_{1}})\|A_{\alpha}^{1/2}\psi_{4}\|_{H}^2.
\end{align*}
For the external force, Young's inequality implies
\begin{equation}\label{bu3}
2\bigl<g(\theta),A_{\alpha}u^0(\theta)\bigr>_H\leq\frac{3}{4}\|A_{\alpha}u^0(\theta)\|_H^2+C\|g(\theta)\|_H^2.
\end{equation}
Moreover, by  $(Q2)$ and $\varepsilon\in[0,1]$, we know
\begin{equation}\label{bu4}
\varepsilon^2\|A_{\alpha}^{1/2}\sigma(u^0(\theta))\|_{\mathcal L_2(U,H)}^2\leq C_{r}^{2}\bigl(1+\|A_{\alpha}^{1/2}u^0(\theta)\|_H^2\bigr).
\end{equation}
Substituting the above estimates into \eqref{bu2},  we obtain
\begin{align}\label{bu5}
&\mathrm{d}\|A_{\alpha}^{1/2}u^0(\theta)\|_H^2+\kappa\|A_\alpha u^0(\theta)\|_H^2\mathrm{d}\theta\nonumber\\
\leq&\Bigg[\left(\alpha_3+\epsilon\right)\|A_{\alpha}^{1/2}u^0(t)\|_H^2
+(\frac{1}{\epsilon}+\frac{\kappa}{\lambda_{1}})\|A_{\alpha}^{1/2}\psi_4\|_H^2\nonumber\\
&+C\|g(\theta)\|_H^2+C_r^2+C_r^2\|A_{\alpha}^{1/2}u^0(\theta)\|_H^2\Bigg]\mathrm{d}\theta\nonumber\\
&+2\epsilon\left\langle A_{\alpha}^{1/2}u^0(\theta),A_{\alpha}^{1/2}\sigma(u^0(\theta))\mathrm{d}W(\theta)\right\rangle_H.
\end{align}
Taking expectations in \eqref{bu5}, we have
\begin{align*}
&\frac{\mathrm{d}}{\mathrm{d}\theta}\mathbb{E}\|A_{\alpha}^{1/2}u^0(\theta)\|_H^2+
\kappa\mathbb{E}\|A_\alpha u^0(\theta)\|_H^2\nonumber\\[0.8ex]
\leq&C\mathbb{E}\|A_{\alpha}^{1/2}u^0(\theta)\|_H^2+C\left(1+\|A_{\alpha}^{1/2}\psi_4\|_H^2+\|g(\theta)\|_H^2\right).
\end{align*}
Applying Gronwall's inequality, for every $\theta\in[\tau,t]$, we obtain
\begin{align}\label{bu6}
&\mathbb{E}\|A_{\alpha}^{1/2}u^0(\theta,\tau,\xi_1)\|_H^2\nonumber\\
\leq& e^{C(\theta-\tau)}\mathbb{E}\|\xi_1\|_{\mathbb{H}^{\alpha}}^2+C\int_\tau^\theta e^{C(\theta-s)}
\left(1+\|A_{\alpha}^{1/2}\psi_4\|_H^2+\|g(s)\|_H^2\right)\mathrm{d}s.
\end{align}
By \eqref{19}, for every fixed $\tau<t$, we have
\begin{align}\label{bu7}
\int_\tau^t\|g(s)\|_H^2\mathrm{d}s=
\int_\tau^te^{-\frac{\delta}{2}s}e^{\frac{\delta}{2}s}\|g(s)\|_H^2\mathrm{d}s
\leq e^{-\frac{\delta}{2}\tau}\int_{-\infty}^te^{\frac{\delta}{2}s}\|g(s)\|_H^2\mathrm{d}s<\infty.
\end{align}
Therefore, using
$\mathbb{E}\|\xi_1\|_{\mathbb{H}^{\alpha}}^2\leq R$ in \eqref{bu6}, we have
\begin{equation}\label{bu8}
\sup_{\substack{\xi_1\in L^2(\Omega;\mathbb{H}^{\alpha})\mathbb{E}\|\xi_1\|_{\mathbb{H}^{\alpha}}^2\leq R}}\sup_{\theta\in[\tau,t]}
\mathbb{E}\|A_{\alpha}^{1/2}u^0(\theta,\tau,\xi_1)\|_H^2\leq C_{\tau,t,R}.
\end{equation}
Moreover, integrating the differential inequality following from
\eqref{bu5} over $[\tau,t]$, we obtain
\begin{align}\label{bu9}
&\mathbb{E}\int_\tau^t\|A_\alpha u^0(\theta,\tau,\xi_1)\|_H^2\mathrm{d}\theta\nonumber\\
\leq&\mathbb{E}\|\xi_1\|_{\mathbb{H}^{\alpha}}^2+C\int_\tau^t\mathbb{E}\|A_{\alpha}^{1/2}u^0(\theta,\tau,\xi_1)\|_H^2\mathrm{d}\theta
+C(t-\tau)\left(1+\|A_{\alpha}^{1/2}\psi_4\|_H^2\right)+C\int_\tau^t\|g(\theta)\|_H^2\mathrm{d}\theta.
\end{align}
Hence, by \eqref{bu7}-\eqref{bu8} and $\mathbb{E}\|\xi_1\|_{\mathbb{H}^{\alpha}}^2\leq R$, we have
\begin{equation}\label{bu10}
\sup_{\substack{\xi_1\in L_{\mathcal{F}_{\tau}}^2(\Omega;\mathbb{H}^{\alpha})
\mathbb{E}\|\xi_1\|_{\mathbb{H}^{\alpha}}^2\leq R}}\mathbb{E}\int_\tau^t\|A_\alpha
u^0(\theta,\tau,\xi_1)\|_H^2\mathrm{d}\theta\leq C_{\tau,t,R}.
\end{equation}
Combining \eqref{bu8} and \eqref{bu10}, we obtain \eqref{bu1}, which completes the proof.
\end{proof}
\begin{lem}\label{buchong2}
Assume that $(P0)$-$(P3)$, $(Q0)$-$(Q2)$, \eqref{hong}, \eqref{19} and \eqref{kai2} hold. Let $\tau<t$ and $R>0$. For each
$\varepsilon_1\in(0,1]$, let $\xi=(\xi_1,\xi_2)\in L_{\mathcal{F}_{\tau}}^2\bigl(\Omega;\mathcal{H}_{\mu_{\varepsilon_1}}^\alpha\bigr)$
satisfy
$\mathbb{E}\|\xi_1\|_{\mathbb{H}^{\alpha}}^2+\mathbb{E}\|\xi_2\|_{M_{\mu_{\varepsilon_1}}^\alpha}^2\leq R.$
Let $U^{\varepsilon_1}(r,\tau,\xi)=\bigl(u^{\varepsilon_1}(r,\tau,\xi_1),\eta^{\varepsilon_1}(r,\tau,\xi_2)\bigr)$
be the solution of the short-memory system \eqref{kai4}. Then there exists
a constant $C_{\tau,t,R}>0$, independent of
$\varepsilon_1\in(0,1]$, such that
\begin{align}\label{9.11}
&\sup_{0<\varepsilon_1\leq1}\sup_{\substack{
\xi\in L_{\mathcal{F}_{\tau}}^2(\Omega;\mathcal{H}_{\mu_{\varepsilon_1}}^\alpha)\\
\mathbb{E}\|\xi_1\|_{\mathbb{H}^{\alpha}}^2+
\mathbb{E}\|\xi_2\|_{M_{\mu_{\varepsilon_1}}^\alpha}^2\leq R}}
\Bigg[\sup_{r\in[\tau,t]}\mathbb{E}\|A_{\alpha}^{1/2}u^{\varepsilon_1}(r,\tau,\xi_1)\|_H^2\nonumber\\
&+\sup_{r\in[\tau,t]}\mathbb{E}\|\eta^{\varepsilon_1}(r,\tau,\xi_2)\|_{M_{\mu_{\varepsilon_1}}^\alpha}^2
+\mathbb{E}\int_\tau^t\|A_{\alpha} u^{\varepsilon_1}(r,\tau,\xi_1)\|_H^2\mathrm{d}r\Bigg]\leq C_{\tau,t,R}.
\end{align}
\end{lem}
\begin{proof}
For simplicity, write $u^{\varepsilon_1}(r)=u^{\varepsilon_1}(r,\tau,\xi_1),~\eta^{\varepsilon_1}(r)=\eta^{\varepsilon_1}(r,\tau,\xi_2).$
Define
\[\Phi^{\varepsilon_1}(r)=\frac12\|A_{\alpha}^{1/2}u^{\varepsilon_1}(r)\|_H^2+
\frac{1-\kappa}{2}\|\eta^{\varepsilon_1}(r)\|_{M_{\mu_{\varepsilon_1}}^\alpha}^2.\]
Applying It\^o's formula to \eqref{kai4},  we obtain
\begin{align}\label{9.12}
&\mathrm{d}\Phi^{\varepsilon_1}(r)+\kappa\|A_\alpha u^{\varepsilon_1}(r)\|_H^2\mathrm{d}r+\lambda\|A_{\alpha}^{1/2}u^{\varepsilon_1}(r)\|_H^2\mathrm{d}r
-(1-\kappa)\left\langle\mathcal{T}_{\mu_{\varepsilon_1}}\eta^{\varepsilon_1}(r),
\eta^{\varepsilon_1}(r)\right\rangle_{M_{\mu_{\varepsilon_1}}^\alpha}\mathrm{d}r\nonumber\\
=&-\left\langle f(x,u^{\varepsilon_1}(r)),A_\alpha u^{\varepsilon_1}(r)\right\rangle_{H}\mathrm{d}r
+\left\langle g(r,\cdot),A_\alpha u^{\varepsilon_1}(r)\right\rangle_H\mathrm{d}r\nonumber\\
&+\frac{\varepsilon^2}{2}\|A_{\alpha}^{1/2}\sigma(u^{\varepsilon_1}(r))\|_{\mathcal{L}_2(U,H)}^2\mathrm{d}r
+\varepsilon\left\langle A_{\alpha}^{1/2}u^{\varepsilon_1}(r),A_{\alpha}^{1/2}\sigma(u^{\varepsilon_1}(r))\mathrm{d}W(r)\right\rangle_H.
\end{align}
By \eqref{yaot}, we obtain
\begin{equation}\label{9.13}
\left\langle\mathcal{T}_{\mu_{\varepsilon_1}}\eta^{\varepsilon_1},\eta^{\varepsilon_1}\right\rangle_{M_{\mu_{\varepsilon_1}}^\alpha}
\leq-\frac{\delta}{2\varepsilon_1}\|\eta^{\varepsilon_1}\|_{M_{\mu_{\varepsilon_1}}^\alpha}^2.
\end{equation}
As in the proof of Lemma \ref{Lec2}, by $(P2)$ and $(P3)$, we have
\begin{align}\label{9.14}
&-\left\langle
f(x,u^{\varepsilon_1}(r)),
A_\alpha u^{\varepsilon_1}(r)
\right\rangle_{\langle L^q(\mathcal O),L^p(\mathcal O)\rangle}\nonumber\\
\leq & (\alpha_{3}+\epsilon)\|A_{\alpha}^{1/2}u^{\varepsilon_1}(r)\|_H^2+\frac{\kappa}{4}\|A_{\alpha}u^{\varepsilon_1}(r)\|_H^2+\left(\frac{1}{\epsilon}+\frac{\kappa}{\lambda_{1}}\right)\|A_{\alpha}^{1/2}\psi_{4}\|_{H}^{2}.
\end{align}
Moreover, by Young's inequality, we know
\begin{equation}\label{9.15}
\left\langle g(r,\cdot),A_\alpha u^{\varepsilon_1}(r)\right\rangle_H\leq\frac{\kappa}{4}\|(-\Delta)^\alpha u^{\varepsilon_1}(r)\|_H^2+C\|g(r,\cdot)\|_H^2,
\end{equation}
and by $(Q2)$, we have
\begin{equation}\label{9.16}
\frac{\varepsilon^2}{2}
\|A_{\alpha}^{1/2}
\sigma(u^{\varepsilon_1}(r))\|_{\mathcal{L}_2(U,H)}^2\leq C_{r}^{2}\left(1+\|A_{\alpha}^{1/2}u^{\varepsilon_1}(r)\|_H^2\right).
\end{equation}
Combining \eqref{9.12}-\eqref{9.16} and taking expectations, we obtain
\begin{align}\label{9.17}
&\frac{\mathrm{d}}{\mathrm{d}r}\mathbb{E}\Phi^{\varepsilon_1}(r)+
\frac{\kappa}{2}\mathbb{E}\|A_\alpha u^{\varepsilon_1}(r)\|_H^2+
\frac{\delta(1-\kappa)}{2\varepsilon_1}\mathbb{E}\|\eta^{\varepsilon_1}(r)\|_{M_{\mu_{\varepsilon_1}}^\alpha}^2\nonumber\\
\leq&C\mathbb{E}\Phi^{\varepsilon_1}(r)+C\left(1+\|A_{\alpha}^{1/2}\psi_{4}\|_{H}^{2}+\|g(r,\cdot)\|_H^2\right).
\end{align}
Since $\mathbb{E}\Phi^{\varepsilon_1}(\tau)\leq C\left(\mathbb{E}\|\xi_1\|_{\mathbb{H}^{\alpha}}^2+\mathbb{E}\|\xi_2\|_{M_{\mu_{\varepsilon_1}}^\alpha}^2\right)\leq CR,$
then Gronwall's inequality and \eqref{19} yield
\begin{equation}\label{9.18}
\sup_{0<\varepsilon_1\leq1}\sup_{\substack{\xi\in L_{\mathcal{F}_{\tau}}^2(\Omega;\mathcal{H}_{\mu_{\varepsilon_1}}^\alpha)\\
\mathbb{E}\|\xi_1\|_{\mathbb{H}^{\alpha}}^2+\mathbb{E}\|\xi_2\|_{M_{\mu_{\varepsilon_1}}^\alpha}^2\leq R}}
\sup_{r\in[\tau,t]}\mathbb{E}\Phi^{\varepsilon_1}(r)\leq C_{\tau,t,R}.
\end{equation}
Finally, integrating \eqref{9.17} over $[\tau,t]$ and using \eqref{9.18}, we obtain
\begin{equation}\label{9.19}
\sup_{0<\varepsilon_1\leq1}
\sup_{\substack{
\xi\in L_{\mathcal{F}_{\tau}}^2(\Omega;\mathcal{H}_{\mu_{\varepsilon_1}}^\alpha)\\
\mathbb{E}\|\xi_1\|_{\mathbb{H}^{\alpha}}^2+
\mathbb{E}\|\xi_2\|_{M_{\mu_{\varepsilon_1}}^\alpha}^2\leq R}}
\mathbb{E}\int_\tau^t\|A_\alpha u^{\varepsilon_1}(r)\|_H^2\mathrm{d}r\leq C_{\tau,t,R}.
\end{equation}
Combining \eqref{9.18} and \eqref{9.19} proves \eqref{9.11}.
\end{proof}
\begin{lem}\label{buchong3}
Assume that $(P0)$-$(P3)$, $(Q0)$-$(Q2)$, \eqref{hong} and \eqref{19} hold.
For each $\xi_1\in L_{\mathcal{F}_{\tau}}^2(\Omega;\mathbb{H}^{\alpha})$, let $u^0(\cdot,\tau,\xi_1)$ be the solution of \eqref{kai}.
Then, for every $\tau<t$, $R>0$, and $0<h\leq t-\tau$,
there exists a constant $C_{\tau,t,R}>0$ such that
\begin{equation}\label{09.20}
\sup_{\substack{\xi_1\in L_{\mathcal{F}_{\tau}}^2(\Omega;\mathbb{H}^{\alpha})\\
\mathbb{E}\|\xi_1\|_{\mathbb{H}^{\alpha}}^2\leq R}}
\mathbb{E}\int_{\tau+h}^{t}
\left\|u^0(r-h,\tau,\xi_1)-u^0(r,\tau,\xi_1)\right\|_H^2\mathrm{d}r\leq C_{\tau,t,R}h.
\end{equation}
\end{lem}
\begin{proof}
For simplicity, we write $u^0(r)=u^0(r,\tau,\xi_1).$ By an energy estimate similar to that used in the proof of Lemma \ref{buchong1}, we have
\begin{align}\label{09.21}
\sup_{\substack{\xi_1\in L_{\mathcal{F}_{\tau}}^2(\Omega;\mathbb{H}^{\alpha})\\
\mathbb{E}\|\xi_1\|_{\mathbb{H}^{\alpha}}^2\leq R}}
\Bigg[\sup_{r\in[\tau,t]}\mathbb{E}\|u^0(r)\|_H^2+\mathbb{E}\int_\tau^t\|A_{\alpha}^{1/2}u^0(r)\|_H^2\mathrm{d}r+
\mathbb{E}\int_\tau^t\|u^0(r)\|_{L^p(\mathcal O)}^p\mathrm{d}r\Bigg]
\leq C_{\tau,t,R}.
\end{align}
Fix $0<h\leq t-\tau$. For every $a\in[\tau,t-h]$, set
$v_a(s):=u^0(s)-u^0(a),~ s\in[a,a+h].$
Applying It\^o's formula to $\|v_a(s)\|_H^2$, we obtain
\begin{align}\label{09.22}
\mathrm{d}\|v_a(s)\|_H^2=&-2\left\langle
A_\alpha u^0(s),v_a(s)\right\rangle_{H} \mathrm{d}s-2\left\langle
f(\cdot,u^0(s)),v_a(s)\right\rangle_{\langle L^q(\mathcal O),L^p(\mathcal O)\rangle}\mathrm{d}s\nonumber\\
&-2\lambda\langle u^0(s),v_a(s)\rangle_H\mathrm{d}s+2\langle g(s),v_a(s)\rangle_H\mathrm{d}s
+\varepsilon^2\|\sigma(u^0(s))\|_{\mathcal{L}_2(U,H)}^2\mathrm{d}s\nonumber\\
&+2\varepsilon\langle v_a(s),\sigma(u^0(s))\mathrm{d}W(s)\rangle_H.
\end{align}
Next, we estimate each term in \eqref{09.22}. For the first term, we have
\begin{align}\label{09.23}
-2\left\langle A_\alpha u^0(s),v_a(s)\right\rangle
&=-2\|A_{\alpha}^{1/2}u^0(s)\|_H^2+2\langle A_{\alpha}^{1/2}u^0(s),A_{\alpha}^{1/2}u^0(a)\rangle_H\nonumber\\
&\leq\|A_{\alpha}^{1/2}u^0(a)\|_H^2.
\end{align}
Similarly,
\begin{equation}\label{09.24}
-2\lambda\langle u^0(s),v_a(s)\rangle_H\leq\lambda\|u^0(a)\|_H^2.
\end{equation}
For the second term, by $(P0)$ we have
\begin{align}\label{09.25}
-2\langle f(\cdot,u^0(s)),v_a(s)\rangle
=&-2\langle f(\cdot,u^0(s)),u^0(s)\rangle+2\langle f(\cdot,u^0(s)),u^0(a)\rangle\nonumber\\
\leq&-2\alpha_1\|u^0(s)\|_{L^p(\mathcal O)}^p+2\|\varphi_2\|_{L^1(\mathcal O)}\nonumber\\
&+2\langle f(\cdot,u^0(s)),u^0(a)\rangle.
\end{align}
By $(P1)$ and H\"older's inequality, we have
\begin{align}\label{09.26}
2\langle f(\cdot,u^0(s)),u^0(a)\rangle
\leq2\alpha_2\|u^0(s)\|_{L^p(\mathcal O)}^{p-1}\|u^0(a)\|_{L^p(\mathcal O)}
+2\|\psi_3\|_{L^q(\mathcal O)}\|u^0(a)\|_{L^p(\mathcal O)}.
\end{align}
Hence, by Young's inequality, \eqref{09.25} and \eqref{09.26}, we have
\begin{equation}\label{09.27}
-2\langle f(\cdot,u^0(s)),v_a(s)\rangle\leq-\alpha_1\|u^0(s)\|_{L^p(\mathcal O)}^p+
C\left(1+\|u^0(a)\|_{L^p(\mathcal O)}^p\right).
\end{equation}
Moreover,
\begin{equation}\label{09.28}
2\langle g(s),v_a(s)\rangle_H\leq\|g(s)\|_H^2+\|v_a(s)\|_H^2.
\end{equation}
For the fifth term, by $(Q1)$ and $0<\varepsilon\leq1$,
\begin{equation}\label{09.29}
\varepsilon^2\|\sigma(u^0(s))\|_{\mathcal{L}_2(U,H)}^2
\leq 2C_{\sigma}^{2}\left(1+\|u^0(s)\|_H^2\right).
\end{equation}
Taking expectations in \eqref{09.22} and integrating over $s\in[a,r]$,
using \eqref{09.23}-\eqref{09.29}, we obtain
\begin{align}\label{wu5}
\mathbb E\|v_a(r)\|_H^2\leq& C\int_a^r\mathbb E\|v_a(s)\|_H^2\mathrm{d}s
+C\int_a^r\left(1+\mathbb E\|A_\alpha^{1/2}u^0(a)\|_H^2+\mathbb E\|u^0(a)\|_{L^p(\mathcal O)}^p\right)\mathrm{d}s\nonumber\\
&+C\int_a^r\left(\mathbb E\|u^0(s)\|_H^2+\|g(s)\|_H^2\right)\mathrm{d}s.
\end{align}
Applying Gronwall's inequality, we deduce
\begin{align}\label{wu6}
\mathbb E\|v_a(r)\|_H^2\leq&C\int_a^r e^{C(r-s)}\left(1+\mathbb E\|A_\alpha^{1/2}u^0(a)\|_H^2+\mathbb E\|u^0(a)\|_{L^p(\mathcal O)}^p\right)\mathrm{d}s\nonumber\\
&+C\int_a^r e^{C(r-s)}\left(\mathbb E\|u^0(s)\|_H^2+\|g(s)\|_H^2\right)\mathrm{d}s.
\end{align}
Moreover, taking $r=a+h$, we have
\begin{align}\label{wu7}
\mathbb E\|v_a(a+h)\|_H^2\leq&C\int_a^{a+h} e^{C(a+h-s)}\left(1+\mathbb E\|A_\alpha^{1/2}u^0(a)\|_H^2+\mathbb E\|u^0(a)\|_{L^p(\mathcal O)}^p\right)\mathrm{d}s\nonumber\\
&+C\int_a^{a+h} e^{C(a+h-s)}\left(\mathbb E\|u^0(s)\|_H^2+\|g(s)\|_H^2\right)\mathrm{d}s.
\end{align}
Since $\tau\leq a\leq s\leq a+h\leq t$, we have
$0\leq a+h-s\leq t-\tau$
and $e^{C(a+h-s)}\leq e^{C(t-\tau)}.$

Consequently,
\begin{align*}
\mathbb E\|v_a(a+h)\|_H^2
\leq&Ce^{C(t-\tau)}\int_a^{a+h}\left(1+\mathbb E\|A_\alpha^{1/2}u^0(a)\|_H^2+\mathbb E\|u^0(a)\|_{L^p(\mathcal O)}^p\right)\mathrm{d}s\nonumber\\
&+Ce^{C(t-\tau)}\int_a^{a+h}\left(\mathbb E\|u^0(s)\|_H^2+\|g(s)\|_H^2\right)\mathrm{d}s\nonumber\\
=&Ce^{C(t-\tau)}h\left(1+\mathbb E\|A_\alpha^{1/2}u^0(a)\|_H^2+\mathbb E\|u^0(a)\|_{L^p(\mathcal O)}^p\right)\nonumber\\
&+Ce^{C(t-\tau)}\int_a^{a+h}\left(\mathbb E\|u^0(s)\|_H^2+\|g(s)\|_H^2\right)\mathrm{d}s.
\end{align*}
Noting that $v_a(a+h)=u^0(a+h)-u^0(a)$, we obtain
\begin{align}\label{wu8}
\mathbb E\|u^0(a+h)-u^0(a)\|_H^2
&\leq C_{\tau,t}h\left(1+\mathbb E\|A_{\alpha}^{1/2}u^0(a)\|_H^2+\mathbb E\|u^0(a)\|_{L^p(\mathcal O)}^p\right)\nonumber\\
&+C_{\tau,t}\int_a^{a+h}
\left(\mathbb E\|u^0(s)\|_H^2+\|g(s)\|_H^2\right)\mathrm{d}s.
\end{align}
Integrating \eqref{wu8} with respect to $a\in[\tau,t-h]$ and using \eqref{09.21}, we know
\begin{align}\label{09.31}
&\int_\tau^{t-h}\mathbb{E}\|u^0(a+h)-u^0(a)\|_H^2\mathrm{d}a\nonumber\\
\leq&C_{\tau,t,R}h+C_{\tau,t}\int_\tau^{t-h}\int_a^{a+h}\left(\mathbb{E}\|u^0(s)\|_H^2+\|g(s)\|_H^2\right)\mathrm{d}s\mathrm{d}a.
\end{align}
By Fubini's theorem and \eqref{19}, we have
\begin{align}\label{09.32}
\int_\tau^{t-h}\int_a^{a+h}\left(\mathbb{E}\|u^0(s)\|_H^2+\|g(s)\|_H^2\right)\mathrm{d}s\mathrm{d}a
\leq h\int_\tau^t\left(\mathbb{E}\|u^0(s)\|_H^2+\|g(s)\|_H^2\right)\mathrm{d}s
\leq C_{\tau,t,R}h.
\end{align}
Combining \eqref{09.31} and \eqref{09.32}, we obtain
\begin{equation}\label{09.33}
\sup_{\substack{\xi_1\in L_{\mathcal{F}_{\tau}}^2(\Omega;\mathbb{H}^{\alpha})\\
\mathbb{E}\|\xi_1\|_{\mathbb{H}^{\alpha}}^2\leq R}}
\int_\tau^{t-h}\mathbb{E}\|u^0(a+h)-u^0(a)\|_H^2\mathrm{d}a\leq  C_{\tau,t,R}h.
\end{equation}
Finally, making the change of variable $r=a+h,$
we obtain
\[\sup_{\substack{\xi_1\in L_{\mathcal{F}_{\tau}}^2(\Omega;\mathbb{H}^{\alpha})\\
\mathbb{E}\|\xi_1\|_{\mathbb{H}^{\alpha}}^2\leq R}}\mathbb{E}\int_{\tau+h}^{t}
\left\|u^0(r-h,\tau,\xi_1)-u^0(r,\tau,\xi_1)\right\|_H^2\mathrm{d}r\leq C_{\tau,t,R}h,\]
which completes the proof.
\end{proof}


\begin{thebibliography}{99}




\bibitem{li1}
P.W. Bates, K. Lu, B. Wang,
\newblock Random attractors for stochastic reaction--diffusion equations on unbounded domains,
\newblock {\em Journal of Differential Equations}, 246:845--869, 2009.

\bibitem{li2}
W.J. Beyn, B. Gess, P. Lescot, M. R{\"o}ckner,
\newblock The global random attractor for a class of stochastic porous media equations,
\newblock {\em Communications in Partial Differential Equations}, 36:446--469, 2011.






\bibitem{li3}
T. Caraballo, J.A. Langa, V.S. Melnik, J. Valero,
\newblock Pullback attractors for nonautonomous and stochastic multivalued dynamical systems,
\newblock {\em Set-Valued Analysis}, 11:153--201, 2003.


\bibitem{l1}
T. Caraballo, Z. Chen, L. Li,
\newblock Convergence and approximation of invariant measures for neural field lattice models under noise perturbation,
\newblock {\em SIAM Journal on Applied Dynamical Systems}, 23:358--382, 2024.

\bibitem{l7}
T. Caraballo, M.J. Garrido-Atienza, B. Schmalfu{\ss}, J. Valero,
\newblock Global attractor for a non-autonomous integro-differential equation in materials with memory,
\newblock {\em Nonlinear Analysis}, 73:183--201, 2010.
\bibitem{l10}
T. Caraballo, I.D. Chueshov, P. Mar{\'i}n-Rubio, J. Real,
\newblock Existence and asymptotic behaviour for stochastic heat equations with multiplicative noise in materials with memory,
\newblock {\em Discrete and Continuous Dynamical Systems, Series A}, 18:253--270, 2007.

\bibitem{l11}
T. Caraballo, J. Real, I.D. Chueshov,
\newblock Pullback attractors for stochastic heat equations in materials with memory,
\newblock {\em Discrete and Continuous Dynamical Systems, Series B}, 9:525--539, 2008.



\bibitem{1}
M. Conti, V. Pata, M. Squassina,
\newblock Singular limit of differential systems with memory.
\newblock {\em   Indiana University mathematics journal},   169-215, 2006.
\bibitem{l8}
M. Conti, V. Pata, M. Squassina,
\newblock Singular limit of dissipative hyperbolic equations with memory,
\newblock {\em Discrete and Continuous Dynamical Systems}, 200--208, 2005.



\bibitem{2}
C.M. Dafermos,
\newblock Asymptotic stability in viscoelasticity.
\newblock {\em  Archive for rational mechanics and analysis}, 37:297-308, 1970.

\bibitem{3}
S. Gatti, M. Grasselli, A. Miranville, V. Pata,
\newblock Memory relaxation of first order evolution
equations.
\newblock {\em Nonlinearity}, 18:1859-1883, 2005.
\bibitem{l9}
S. Gatti, M. Grasselli, V. Pata,
\newblock Exponential attractors for a phase-field model with memory and quadratic nonlinearities,
\newblock {\em Indiana University Mathematics Journal}, 53:719--753, 2004.


\bibitem{gpm}
C. Giorgi, V. Pata, A. Marzocchi,
\newblock Asymptotic behavior of a semilinear problem in heat conduction with memory,
\newblock {\em Nonlinear Differential Equations and Applications NoDEA,}  5:333-354, 1998.


\bibitem{r10}
N.E. Glatt-Holtz, V.R. Martinez, and H.D. Nguyen,
\newblock Existence and higher regularity of statistically steady states for the
stochastic Coleman--Gurtin equation,
\newblock {\em preprint.}

\bibitem{r11}
N.E. Glatt-Holtz, V.R. Martinez, and H.D. Nguyen,
\newblock The short memory limit for long-time statistics in a stochastic
Coleman--Gurtin model of heat conduction,
\newblock {\em arXiv preprint arXiv:2212.05646}.

\bibitem{4}
M. Grasselli, V. Pata,
\newblock Uniform attractors of nonautonomous dynamical systems with memory.
\newblock {\em Evolution Equations, Semigroups and Functional Analysis: In Memory of Brunello Terreni. Basel: Birkh\"{a}user Basel}, 155-178, 2002.

\bibitem{li8}
A. Gu, D. Li, B. Wang, H. Yang,
\newblock Regularity of random attractors for fractional stochastic reaction--diffusion equations on $\mathbb{R}^{n}$,
\newblock {\em Journal of Differential Equations}, 264:7094--7137, 2018.


\bibitem{li6}
A. Huang, W. Huo, M. Jolly,
\newblock Finite-dimensionality and determining modes of the global attractor for 2D Boussinesq equations with fractional Laplacian,
\newblock {\em Advances in Nonlinear Studies}, 18:501--515, 2018.

\bibitem{li7}
W. Huo, A. Huang,
\newblock The global attractor of the 2D Boussinesq equations with fractional Laplacian in subcritical case,
\newblock {\em Discrete and Continuous Dynamical Systems, Series B}, 21:2531--2550, 2016.

\bibitem{kloeden1}
P.E. Kloeden, M. Rasmussen,
\newblock {\em Nonautonomous Dynamical Systems},
\newblock Mathematical Surveys and Monographs, vol.~176, Amer. Math. Soc., Providence, RI, 2011.


\bibitem{new2}
G.S. Kuksin, A. Shirikyan,
\newblock Mathematics of Two-Dimensional Turbulence. 2012.

\bibitem{wu}
T. Kato,
\newblock Perturbation Theoryfor Linear Operators. Springer-VerlagBerlin Heidelberg New York. 1980.

\bibitem{new}
D. Li, B. Wang,
\newblock Pullback measure attractors for non-autonomous
stochastic reaction-diffusion equations on thin domains.
\newblock {\em Journal of Differential Equations}, 397:232-261, 2024.

\bibitem{pao1}
R. Li, J. Xu, D. Li, T. Caraballo,
\newblock Regularity of invariant measures of solutions for fractional stochastic partial differential equations with memory and nonlinear noise,
\newblock {\em arXiv:submit/8409236}.

\bibitem{lii}
R. Li, Peter E. Kloeden, D. Li,
\newblock Measure attractors of asymptotic autonomy fractional
stochastic reaction-diffusion equations on unbounded
domains.
\newblock {\em Fractional Calculus and Applied Analysis}, 28:2421-2437, 2025.

\bibitem{r3}
C. Marek and N. J. Cutland,
\newblock Measure attractors for stochastic Navier--Stokes equations,
\newblock {\em Electronic Journal of Probability}, 3:1--15, 1998.

\bibitem{r6}
S. Mi, R. Li, and D. Li,
\newblock Pullback measure attractors for non-autonomous fractional stochastic
reaction--diffusion equations on unbounded domains,
\newblock {\em Applied Mathematics and Optimization}, 90(3):55, 2024.

\bibitem{new1}
S. Mi, D. Li, T. Zeng,
\newblock Pullback measure attractors for non-autonomous
stochastic lattice systems.
\newblock {\em Proceedings of the Royal Society of Edinburgh: Section A Mathematics}, 1-20, 2024.

\bibitem{r2}
H. Morimoto,
\newblock Attractors of probability measures for semilinear stochastic evolution equations,
\newblock {\em Stochastic Analysis and Applications}, 10:205--212, 1992.

\bibitem{pao}
E. Di Nezza, G. Palatucci, E. Valdinoci,
\newblock Hitchhiker's guide to the fractional Sobolev spaces,
\newblock {\em Bulletin des Sciences Math\'{e}matiques}, 136:521--573, 2012.

\bibitem{pata1}
V. Pata,
\newblock Exponential stability in linear viscoelasticity with almost flat memory kernels,
\newblock {\em Communications on Pure and Applied Analysis,}  9:721--730, 2010.

\bibitem{5}
V. Pata, A. Zucchi,
\newblock Attractors for a damped hyperbolic equation with linear memory.
\newblock {\em Universit\`{a} Cattolica del Sacro Cuore/Universit\`{a} di Brescia}, 1998.

\bibitem{r1}
B. Schmalfu\ss,
\newblock Long-time behaviour of the stochastic Navier--Stokes equation,
\newblock {\em Mathematische Nachrichten}, 152:7--20, 1991.

\bibitem{r4}
B. Schmalfu\ss,
\newblock Qualitative properties for the stochastic Navier--Stokes equation,
\newblock {\em Nonlinear Analysis}, 28:1545--1563, 1997.

\bibitem{l2}
A. Tuan Nguyen, T. Caraballo, N.H. Tuan,
\newblock On the initial value problem for a class of nonlinear biharmonic equations with time-fractional derivative,
\newblock {\em Proceedings of the Royal Society of Edinburgh Section A: Mathematics}, 152:989--1031, 2022.

\bibitem{new3}
B. Wang,
\newblock Sufficient and necessary criteria for existence of pullback attractors for non-compact random dynamical
systems.
\newblock {\em Journal of Differential Equations}, 253:1544-1583, 2012.




\bibitem{li5}
B. Wang,
\newblock Pullback attractors for non-autonomous reaction--diffusion equations on $\mathbb{R}^{n}$,
\newblock {\em Frontiers of Mathematics in China}, 4:563--583, 2009.


\bibitem{li9}
B. Wang,
\newblock Asymptotic behavior of non-autonomous fractional stochastic reaction--diffusion equations,
\newblock {\em Nonlinear Analysis}, 158:60--82, 2017.

\bibitem{li10}
R. Wang, Y. Li, B. Wang,
\newblock Random dynamics of fractional nonclassical diffusion equations driven by colored noise,
\newblock {\em Discrete and Continuous Dynamical Systems}, 39:4091--4126, 2019.

\bibitem{l3}
R. Wang, T. Caraballo, N. Tuan,
\newblock Asymptotic stability of evolution systems of probability measures for nonautonomous stochastic systems: Theoretical results and applications,
\newblock {\em Proceedings of the American Mathematical Society}, 151:2449--2458, 2023.
\bibitem{l5}
B. Wang,
\newblock Dynamics of fractional stochastic reaction--diffusion equations on unbounded domains driven by nonlinear noise,
\newblock {\em Journal of Differential Equations}, 268:1--59, 2019.

\bibitem{l6}
J. Xu, T. Caraballo, J. Valero,
\newblock Dynamics and large deviations for fractional stochastic partial differential equations with L{\'e}vy noise,
\newblock {\em SIAM Journal on Mathematical Analysis}, 56:1016--1067, 2024.

\bibitem{you}
J. Xu, T. Caraballo, J. Valero,
\newblock Dynamics and Wong-Zakai approximations of stochastic nonlocal PDEs with long time memory,
\newblock {\em Qualitative Theory of Dynamical Systems}, 23:  228, 2024.


\bibitem{l4}
C. Zhao, Y. Li, T. Caraballo,
\newblock Trajectory statistical solutions and Liouville type equations for evolution equations: Abstract results and applications,
\newblock {\em Journal of Differential Equations}, 269:467--494, 2020.





\end{thebibliography}
\end{document}